\documentclass[11pt]{amsart}
\usepackage{amsmath,amssymb,mathtools}
\usepackage[hmargin=1.1in,vmargin=1.05in]{geometry}
\usepackage{microtype}
\usepackage{needspace}
\usepackage{refcount}
\usepackage[hidelinks]{hyperref}
\newcommand{\proofmark}[2]{%
  \Needspace{6\baselineskip}%
  \pdfbookmark[2]{Proof of #1 \getrefnumber{#2}}{proof.#2}}
\allowdisplaybreaks[2]
\hypersetup{
  pdftitle={Two-sided Pimsner--Popa bases, extremality and index},
  pdfauthor={Keshab Chandra Bakshi and B. V. Rajarama Bhat},
  pdfkeywords={Pimsner--Popa basis, subfactor, minimal index, relative entropy}
}

\newtheorem{theorem}{Theorem}[section]
\newtheorem{proposition}[theorem]{Proposition}
\newtheorem{lemma}[theorem]{Lemma}
\newtheorem*{ppauxlemma}{Lemma}
\newtheorem*{reverseproposition}{Proposition}
\newtheorem*{pavingcorollary}{Corollary}

\newtheorem{corollary}[theorem]{Corollary}
\theoremstyle{definition}
\newtheorem{definition}[theorem]{Definition}
\newtheorem{example}[theorem]{Example}
\theoremstyle{remark}
\newtheorem{remark}[theorem]{Remark}

\DeclareMathOperator{\Tr}{Tr}
\DeclareMathOperator{\End}{End}
\DeclareMathOperator{\Ind}{Ind}

\newcommand{\C}{\mathbb C}
\newcommand{\U}{\mathcal U}
\newcommand{\R}{\mathcal R}
\newcommand{\Lop}{\mathcal L}
\newcommand{\defect}{\mathfrak d}
\newcommand{\id}{\mathrm{id}}
\newcommand{\trr}{\mathfrak t_r}
\newcommand{\trl}{\mathfrak t_l}
\numberwithin{equation}{section}

\title[Two-sided Pimsner--Popa bases]
  {Two-sided Pimsner--Popa bases, extremality and index}

\author[K. C. Bakshi]{Keshab Chandra Bakshi}
\address[K. C. Bakshi]{Department of Mathematics and Statistics,
  Indian Institute of Technology Kanpur, Kanpur 208016, India}
\email{keshab@iitk.ac.in, bakshi209@gmail.com}

\author[B. V. R. Bhat]{B. V. Rajarama Bhat}
\address[B. V. R. Bhat]{Statistics and Mathematics Unit,
  Indian Statistical Institute, R. V. College Post,
  Bangalore 560059, India}
\email{bhat@isibang.ac.in}
\date{29 December 2026}
\dedicatory{Dedicated to the memory of Vaughan F. R. Jones}
\subjclass[2020]{46L37, 46L05, 46L10}
\keywords{Pimsner--Popa basis, Watatani index, extremal subfactor,
  relative Dixmier property, minimal index, relative entropy}
\begin{document}

\begin{abstract}
We answer a longstanding question of Vaughan Jones by proving
that a finite-index inclusion of $\mathrm{II}_1$ factors admits
a two-sided Pimsner--Popa basis if and only if it is extremal,
or equivalently, if its Jones index coincides with its minimal
index. The basis can be chosen to
consist of self-adjoint elements and to contain the identity.
We also characterize two-sided bases for trace-preserving
expectations between finite-dimensional $C^*$-algebras. For a connected
inclusion, such a basis exists if and only if the trace restricts to
the normalized regular trace of the smaller algebra. For the Markov
trace this is equivalent to super-extremality. In both settings, a two-sided basis
for $P\subseteq Q$ exists precisely when the left and right module
traces agree on $P'\cap Q_1$, the algebra of $P$--$P$ bimodule
endomorphisms of $L^2(Q)$. In the subfactor case, a perturbation
argument allows us to pass from approximate to exact two-sided
reconstruction.
\end{abstract}
\maketitle
\setcounter{tocdepth}{1}
\tableofcontents
\section{Introduction}

Let $N\subseteq M$ be a finite-index inclusion of $\mathrm{II}_1$
factors, and let $E_N\colon M\to N$ be the trace-preserving
conditional expectation. Pimsner and Popa
\cite[Proposition~1.3]{PP} showed that there exists a finite
family $(x_i)$ in $M$ such that
\[
    x=\sum_i x_i E_N(x_i^*x)\qquad (x\in M).
\]
Such a family is called a \emph{right Pimsner--Popa basis}
for $M$ over $N$. A \emph{left Pimsner--Popa basis} is a
finite family $(x_i)$ satisfying
\[
    x=\sum_i E_N(xx_i^*)x_i\qquad (x\in M).
\]
Passing to adjoints turns a right basis $(x_i)$ into a left
basis $(x_i^*)$. When can one use the same family on both sides?

For subgroup subfactors, the answer comes from a classical
result on coset representatives. Let a discrete group $G$ act
outerly on a $\mathrm{II}_1$ factor $P$, let $H\leq G$ have
finite index $n$, and consider
\[
       N=P\rtimes H\subseteq P\rtimes G=M.
\]
Writing $(u_g)_{g\in G}$ for the canonical implementing
unitaries, we have
\[
\begin{aligned}
 G=\bigsqcup_{i=1}^n g_iH
 &\quad\Longrightarrow\quad M=\bigoplus_{i=1}^n u_{g_i}N,\\
 G=\bigsqcup_{i=1}^n Hh_i
 &\quad\Longrightarrow\quad M=\bigoplus_{i=1}^n Nu_{h_i}.
\end{aligned}
\]
Thus left coset representatives give a right orthonormal
basis, and right coset representatives give a left orthonormal
basis. A consequence of Hall's marriage theorem is that $H$ admits
a common transversal for its left and right cosets. The
corresponding unitaries then form an orthonormal basis on
both sides (see also \cite[Example~3.2]{BG22}).

Vaughan Jones asked whether every extremal finite-index
inclusion of $\mathrm{II}_1$ factors admits a common left and
right Pimsner--Popa basis.\footnote{An early public record of
this question appears in a 2009 MathOverflow post by David
Penneys \cite{PenneysMO}. Jones also raised the question during
Masaki Izumi's second lecture in Chennai in 2012
\cite[51:30 onward]{IzumiChennai}.}
See \cite[pp.~817--818]{BG20} and \cite[Question~3.1]{BG22}.
In this form, the question asks only for simultaneous
reconstruction. More precisely, given an inclusion $P\subseteq Q$
and a conditional expectation $E\colon Q\to P$, we call a
finite family $X=(x_i)$ in $Q$ a \emph{two-sided Pimsner--Popa
basis} for $E$ if
\begin{equation}\label{eq:recon}
    x=\sum_i x_iE(x_i^*x)=\sum_i E(xx_i^*)x_i
    \qquad (x\in Q).
\end{equation}
We impose no orthogonality or linear independence condition.

Our main result answers Jones's question in the affirmative.

\begin{theorem}[Jones's question]\label{cor:jones}
Let $N\subseteq M$ be a finite-index inclusion of $\mathrm{II}_1$
factors. The following conditions are equivalent.
\begin{enumerate}
\item $M$ admits a two-sided Pimsner--Popa basis over $N$ for $E_N$.
\item The inclusion $N\subseteq M$ is extremal.
\item The Jones index $[M:N]$ equals the minimal index $[M:N]_0$.
\end{enumerate}
When these conditions hold, the basis may be chosen to consist
of $1$ and self-adjoint elements of $\ker E_N$.
\end{theorem}

Here extremality means that the two canonical traces on
$N'\cap M$ agree, and $[M:N]_0$ denotes the least index of
a faithful normal conditional expectation from $M$ onto $N$.
Since finite depth implies extremality, every finite-depth
subfactor admits such a basis.

Penneys observed that a two-sided basis forces extremality
in the more general setting of Hilbert bimodules
\cite[Remark~4.5]{Penneys}. For subfactors, Bakshi and Gupta
proved \textup{(1)}$\Rightarrow$\textup{(2)} and established
the converse for regular subfactors and for depth-two
subfactors with simple first relative commutant
\cite{BG20,BG22}. The new implication in
Theorem~\ref{cor:jones} is \textup{(2)}$\Rightarrow$\textup{(1)}
in full generality. We also recover the classical equivalence
of \textup{(2)} and \textup{(3)} directly from a right basis.

A two-sided basis for the lower inclusion of a nondegenerate
commuting square is also a two-sided basis for the upper
inclusion. One can therefore construct bases for certain
subfactors by first solving the problem in finite dimensions.
For a unital inclusion of finite-dimensional $C^*$-algebras
equipped with a faithful tracial state, the existence of a
right basis for the trace-preserving expectation
is well known (see Evans and Kawahigashi \cite{EK}, Jones and
Sunder \cite{JS}, and Watatani \cite{Wat}). We show that the
existence of a two-sided basis is determined entirely by the
restriction of the trace to the smaller algebra.

Let $\mathcal{B}\subseteq\mathcal{A}$ be such an inclusion.
Write
\[
 \mathcal{B}=\bigoplus_j M_{m_j}(\C),\qquad
 \mathcal{A}=\bigoplus_i M_{n_i}(\C),\qquad
 \varphi=\sum_i p_i\Tr_{n_i},
\]
where $\varphi$ is the given tracial state on $\mathcal{A}$
and the matrix traces are unnormalized. Let $\Lambda=(a_{ij})$
be the inclusion matrix, with $a_{ij}$ the multiplicity of
the $j$th summand of $\mathcal{B}$ in the $i$th summand of
$\mathcal{A}$. Put $m=(m_j)_j$ and
$D_{\mathcal{B}}=\dim_{\C}\mathcal{B}=\sum_j m_j^2$.
The restricted trace $\psi=\varphi|_{\mathcal{B}}$ and the
normalized trace $\tau_{\rm reg}$ of the left regular
representation of $\mathcal{B}$ are given by
\[
 \psi=\sum_j s_j\Tr_{m_j},\qquad s_j=\sum_i p_i a_{ij},
 \qquad
 \tau_{\rm reg}=\frac{1}{D_{\mathcal{B}}}\sum_j m_j\Tr_{m_j}.
\]
The inclusion is \emph{connected} if
$Z(\mathcal{B})\cap Z(\mathcal{A})=\C1$.
For a faithful state $\omega$ on $\mathcal{B}$, we write
$\Ind(\omega)$ for the Watatani index of the scalar
expectation $b\mapsto\omega(b)1_{\mathcal{B}}$.

\begin{theorem}[Two-sidedness for finite-dimensional inclusions]
\label{thm:finite-intro}
Suppose that $\mathcal{B}\subseteq\mathcal{A}$ is connected
and let $E\colon\mathcal{A}\to\mathcal{B}$ be the
$\varphi$-preserving conditional expectation.
The following conditions are equivalent.
\begin{enumerate}
\item $E$ admits a two-sided Pimsner--Popa basis.
\item The ratio $m_j/s_j$ is independent of $j$.
\item $\psi=\tau_{\rm reg}$.
\item $\psi$ minimizes $\|\Ind(\omega)\|$ among all faithful
states $\omega$ on $\mathcal{B}$.
\end{enumerate}
The common ratio in \textup{(2)} is $D_{\mathcal{B}}$.
When these conditions hold, every orthonormal basis $(u_k)$
of $L^2(\mathcal{A},\varphi)$ gives a two-sided Pimsner--Popa
basis for $E$ by the rescaling
\[
     \left(\frac{u_k}{\sqrt{D_{\mathcal{B}}}}\right)_{
       k=1}^{\dim_{\C}\mathcal{A}}.
\]
\end{theorem}

The key observation is that $E$ admits a two-sided basis
precisely when $c_{\mathcal{B}}=\Ind(\psi)$ belongs to
$Z(\mathcal{A})$. Since $c_{\mathcal{B}}\in Z(\mathcal{B})$,
connectedness forces it to be scalar, in which case
$c_{\mathcal{B}}=D_{\mathcal{B}}1$ by Lemma~\ref{lem:casimir}.
Proposition~\ref{prop:composition} gives the construction in
the theorem. For a disconnected inclusion the criterion applies
on each connected component after normalizing the trace
(Corollary~\ref{cor:disconnected}).

The minimality conditions in Theorems~\ref{cor:jones}
and~\ref{thm:finite-intro} concern different expectations.
In the subfactor case we minimize
the index over expectations from $M$ onto $N$. In the
finite-dimensional case we minimize the norm of the index
over scalar expectations on $\mathcal{B}$
(Lemma~\ref{lem:minscalar}). Minimality of
$E\colon\mathcal{A}\to\mathcal{B}$ alone does not suffice,
as Example~\ref{ex:compression} shows.

For a connected inclusion equipped with its Markov trace,
$s=(s_j)_j$ is a Perron--Frobenius eigenvector of
$\Lambda^t\Lambda$. The condition that $m$ be proportional
to $s$ therefore has a spectral interpretation. In earlier
work \cite{BB}, we obtained the spectral condition below as
a necessary condition for the existence of a unitary
orthonormal basis. It turns out to characterize exactly the
existence of a two-sided basis for the Markov expectation.
We use the Euclidean operator norm on matrices.

\Needspace{10\baselineskip}
\begin{theorem}[Characterization of the spectral condition]
\label{thm:spectral-intro}
Let $\mathcal{B}\subseteq\mathcal{A}$ be a connected inclusion
of finite-dimensional $C^*$-algebras and let
$E\colon\mathcal{A}\to\mathcal{B}$ be the conditional expectation
preserving the Markov trace. The following conditions are equivalent.
\begin{enumerate}
\item $E$ admits a two-sided Pimsner--Popa basis.
\item The inclusion matrix satisfies the spectral condition
\begin{equation}\label{eq:spectral-intro}
       \Lambda^t\Lambda m=\|\Lambda\|^2m.
\end{equation}
\item The inclusion $\mathcal{B}\subseteq\mathcal{A}$ is
super-extremal in the sense of Giorgetti and Longo
\cite[Proposition~3.4]{GL}.
\item One has
\[
       \|\Lambda\|^2
       =\frac{\dim_{\C}\mathcal{A}}{\dim_{\C}\mathcal{B}}.
\]
\end{enumerate}
Under these conditions $\|\Lambda\|^2$ is an integer.
\end{theorem}

The spectral condition also determines when a basis can be
chosen in a prescribed finite-dimensional algebra. Suppose
that a subfactor $R_0\subseteq R$ arises by horizontal iteration
of a nondegenerate commuting square with connected edges and
compatible Markov traces. By Theorem~\ref{prop:commuting},
$R$ admits a two-sided basis over $R_0$ contained in
$\mathcal{A}_{10}$ if and only if the initial vertical inclusion
$\mathcal{A}_{00}\subseteq\mathcal{A}_{10}$ satisfies
\eqref{eq:spectral-intro}. When this condition fails, we compute
the least possible left reconstruction error among all right
bases contained in $\mathcal{A}_{10}$.

For a depth-two subfactor $N\subseteq M$, let $M_1$ be the
basic construction. If $N'\cap M\subseteq N'\cap M_1$
satisfies \eqref{eq:spectral-intro}, a two-sided basis for
$M$ over $N$ can be chosen in $N_{-2}'\cap M$ for a two-step
tunnel $N_{-2}\subseteq N_{-1}\subseteq N\subseteq M$
(Corollary~\ref{prop:depth}).

We now give a common index criterion for the existence of
two-sided bases in the two settings. Write $P\subseteq Q$
for either inclusion, let $E\colon Q\to P$ preserve the given
trace $\varphi$, and fix a right basis $X=(x_i)$. The sum
$\sum_i x_ix_i^*$ is the Watatani index of $E$. Reversing the
order of the factors gives the same sum if $X$ is also a left
basis, since $(x_i^*)$ is then a right basis. In general, the
reversed sum may depend on $X$, but its expectation onto
$P'\cap Q$ is independent of this choice. Put
\begin{equation}\label{eq:IK}
 I_E=\Ind(E)=\sum_i x_i x_i^*,\qquad
 K_E=E_{P'\cap Q}\Big(\sum_i x_i^*x_i\Big),
\end{equation}
where $E_{P'\cap Q}$ preserves $\varphi$. These two elements
record the right and left module dimensions, respectively.
Indeed, for a projection $p\in P'\cap Q$ and $\psi=\varphi|_P$,
\[
 \varphi(I_Ep)=\dim_\psi((pL^2(Q))_P),\qquad
 \varphi(K_Ep)=\dim_\psi({}_P(pL^2(Q))).
\]

\begin{theorem}[Index criterion]\label{thm:index}
In either setting the following conditions are equivalent.
\begin{enumerate}
\item $E$ admits a two-sided Pimsner--Popa basis.
\item There is a right basis $(y_j)$ satisfying
$\sum_j y_j^*y_j=I_E$.
\item $K_E=I_E$.
\item For every right basis $X=(x_i)$, the map
$a\mapsto I_E^{-1}\sum_i x_i a x_i^*$ on $P'\cap Q$
preserves $\varphi$.
\end{enumerate}
\end{theorem}

The map in \textup{(4)} is a conditional expectation onto
$Z(Q)$. Condition \textup{(3)} can be tested using any right
basis. A particular basis satisfying \textup{(2)}, however,
may fail to give left reconstruction (Example~\ref{ex:sumonly}).

In finite dimensions the identity
$\Ind(\varphi)=\Ind(\psi)K_E$ connects this criterion with
Theorem~\ref{thm:finite-intro}. For a subfactor $N\subseteq M$,
put $K=K_{E_N}$. Then $I_{E_N}=[M:N]1$, and $K/[M:N]$
is the density of the second canonical trace on $N'\cap M$
relative to the first. The same element $K$ determines three
classical invariants. Writing $\tau$ for the normalized trace
on $M$, we obtain
\[
 [M:N]=\tau(K),\qquad
 [M:N]_0=\tau(K^{1/2})^2,\qquad
 H(M\mid N)=\tau(\log K).
\]
This gives a direct proof of the relative entropy formula of
Pimsner and Popa \cite[Theorem~4.4]{PP}. The inequalities
$H(M\mid N)\leq\log[M:N]_0\leq\log[M:N]$ and their equality
cases then follow from strict concavity of the logarithm and
the Cauchy--Schwarz inequality
(Corollaries~\ref{thm:basis-entropy}
and~\ref{cor:basis-extremality-entropy}).

The comparison of the two module traces extends to individual
$P$--$P$ subbimodules of $L^2(Q)$. By Theorem~\ref{thm:main},
such a subbimodule admits a common left and right basis if and
only if the two module dimensions agree on each irreducible
summand. Theorem~\ref{thm:optimal} gives a quantitative
refinement. If $f$ is the orthogonal projection onto the
subbimodule, we determine the minimum distance in operator
norm from the left reconstruction operator to $f$ among all
finite families whose right reconstruction operator is $f$.
We also construct a family attaining this minimum.

We outline the proof of Theorem~\ref{cor:jones}.
The main difficulty is to pass from
equality of the two module traces to a finite family satisfying
both reconstruction identities. Let $e_N$ be the Jones projection
and, for a finite family $X=(x_i)$ in $M$, put
\[
 R(X)=\sum_i x_i e_N x_i^*,\qquad
 L(X)=\sum_i x_i^* e_N x_i.
\]
The two identities in \eqref{eq:recon} are equivalent to
$R(X)=L(X)=1$. Suppose that the inclusion is extremal and
$R(X)=1$. By Lemma~\ref{lem:pairing} and Corollary~\ref{lem:ext},
$E_{N'\cap M_1}(L(X))=1$. For $u\in\U(N)$, right multiplication
of each entry of $X$ by $u^*$ gives
\[
 R(Xu^*)=R(X),\qquad L(Xu^*)=uL(X)u^*.
\]
By concatenating suitably scaled copies of these families,
we can therefore realize any finite convex combination of
the conjugates $uL(X)u^*$ while keeping $R(X)$ fixed.
Popa's relative Dixmier property \cite{Popa} allows us to
make the second operator arbitrarily close to $1$ in norm
(Theorem~\ref{cor:approx}).

To obtain exact reconstruction, we use the local correction
lemma (Lemma~\ref{lem:local}). For each projection
$f\in N'\cap M_1$ there is a fixed positive operator $D_f$
such that, for every sufficiently small self-adjoint
$H\in fM_1f$ with $E_{N'\cap M_1}(H)=0$, one can find a
finite family $X$ in $M$ satisfying
\[
                R(X)=f+H,\qquad L(X)=D_f.
\]
The trace pairing forces the condition on $H$. To prove the
lemma, we first decompose $H$ into a bounded number of
differences $A-uAu^*$ with $A\geq0$ and $u\in\U(N)$
(Lemma~\ref{lem:difference}). For this we combine the uniform
averaging estimate of Lemma~\ref{lem:uniform-average} with
Huang's successive compression argument \cite[Section~3]{Huang}.

The crucial point is that $D_f$ is independent of $H$.
Take $f=1-e_N$. Extremality gives $E_{N'\cap M_1}(D_f)=f$.
We can thus first average $D_f$ to $f+T$ with $\|T\|$
sufficiently small. The error $T$ lies in $fM_1f$ and has
zero expectation onto $N'\cap M_1$. We now take $H=-T$
in the lemma and apply the same average to the resulting
family. This gives a family $Y$ in $\ker E_N$ with
\[
                 R(Y)=f-T,\qquad L(Y)=f+T.
\]
Taking the real and imaginary parts of the entries of $Y$
replaces both operators by their arithmetic mean $f$.
Adjoining $1$ completes the desired self-adjoint basis.

Section~\ref{sec:systems} develops the trace pairing and the
index criterion and characterizes the possible common supports.
Section~\ref{sec:finite} treats finite-dimensional inclusions.
Section~\ref{sec:factor} contains the proof of
Theorem~\ref{cor:jones}. Section~\ref{sec:optimal} determines
the optimal reconstruction error, and Section~\ref{sec:completion}
relates two-sided bases to orthonormality, index and relative
entropy. Sections~\ref{sec:examples} and~\ref{sec:nico} apply
the finite-dimensional criterion to commuting squares and
depth-two subfactors.

\bigskip

\subsection*{Notation}

We write $\mathcal{B}\subseteq\mathcal{A}$ for a unital inclusion of
finite-dimensional $C^*$-algebras and $N\subseteq M$ for a finite-index
inclusion of $\mathrm{II}_1$ factors. In statements common to both
settings we use $P\subseteq Q$ for either inclusion.

\begin{center}
\begingroup
\renewcommand{\arraystretch}{1.35}
\setlength{\tabcolsep}{6pt}
\begin{tabular}{@{}p{0.23\textwidth}p{0.71\textwidth}@{}}
\hline
\textbf{Notation} & \textbf{Meaning} \\
\hline
$\varphi,\ \psi$
& A faithful normal tracial state on $Q$ and its restriction
  to $P$, respectively. \\

$E\colon Q\to P$
& The $\varphi$-preserving conditional expectation. \\

$H,\ K$
& The Hilbert spaces $L^2(Q,\varphi)$ and $L^2(P,\psi)$,
  respectively. \\

$J$
& The modular conjugation on $H$, given by
  $J\widehat{x}=\widehat{x^*}$. \\

$e,\ Q_1$
& The Jones projection of $H$ onto $K$ and the basic
  construction $\langle Q,e\rangle$, respectively. \\

$\theta$
& The $*$-anti-isomorphism $T\mapsto JT^*J$. \\

$\bar f$
& The conjugate projection $JfJ$ of a projection
  $f\in P'\cap Q_1$. \\

$Q_f$
& The $P$-$P$ subbimodule
  $\{x\in Q:\widehat{x}\in fH\}$, for a projection
  $f\in P'\cap Q_1$. \\

\hline
$I_E$
& The Watatani index $\operatorname{Ind}(E)$. \\

$K_E$
& The central element of $P'\cap Q$ given by
  $E_{P'\cap Q}\bigl(\sum_i x_i^*x_i\bigr)$,
  where $(x_i)$ is any right basis for $E$. \\

$h$
& The positive invertible element $I_E^{-1}K_E$. \\

$\trr,\ \trl$
& The right and left module traces on $Q_1$ and
  $JQ_1J$, respectively. \\

$\Delta$
& The Radon--Nikodym density of $\trl$ relative to $\trr$
  on $P'\cap Q_1$, given by
  $\Delta=h\theta(h^{-1})$. \\

\hline
$X,\ X^*$
& A finite family $(x_i)$ in $Q$ and its adjoint family
  $(x_i^*)$, respectively. \\

$R(X),\ L(X)$
& The operators $\sum_i x_i e x_i^*$ and
  $\sum_i x_i^* e x_i$, respectively, in $Q_1$. \\

$\R_X,\ \Lop_X$
& The right and left reconstruction operators
  $R(X)$ and $JL(X)J$, respectively. \\

$\defect_E(f)$
& The optimal left reconstruction error among finite
  families $X$ satisfying $\R_X=f$. \\

\hline
$[M:N]$
& The Jones index of $N\subseteq M$. \\

$[M:N]_0$
& The minimal index of $N\subseteq M$. \\

$\tau,\ \tau_1$
& The normalized traces on $M$ and its basic
  construction $M_1$, respectively. \\
\hline
\end{tabular}
\endgroup
\end{center}

\section{The two module traces and the index}\label{sec:systems}

Let $P\subseteq Q$ be a unital inclusion of finite-dimensional
$C^*$-algebras or a finite-index inclusion of $\mathrm{II}_1$ factors.
Fix a faithful normal tracial state $\varphi$ on $Q$, put
$\psi=\varphi|_P$ and let $E\colon Q\to P$ preserve $\varphi$. Unless
specified otherwise, expectations onto subalgebras of $Q$ preserve
$\varphi$. The relative commutant $P'\cap Q$ is finite dimensional
in both settings. In the subfactor case, write $P=N$ and $Q=M$. For a nonzero
projection $p\in N'\cap M$ we have $E_N(p)=\varphi(p)1$, so the index
inequality gives $\varphi(p)\geq [M:N]^{-1}$.

Fix a right basis $X=(x_i)$ for $E$. Such bases exist by
\cite[Proposition~1.3]{PP} for subfactors and by \cite{Wat,JS} in finite dimensions. Taking
adjoints in the reconstruction formula gives
$y=\sum_i E(yx_i)x_i^*$. Thus $(x_i,x_i^*)_i$ is a quasi-basis in
the sense of Watatani \cite{Wat}. If $X$ is also a left basis, the
adjoint family is a right basis. Computing the index with this latter
family gives
\[
                 Q_X:=\sum_i x_i^*x_i=I_E .
\]
For a general right basis, $Q_X$ can change with $X$, as
Example~\ref{ex:sumonly} illustrates. To see which part of it is
intrinsic, consider a projection $p\in P'\cap Q$. The number
\[
       \varphi(pQ_X)=\sum_i\varphi(px_i^*x_i p)
                    =\sum_i\|x_i p\|_2^2
\]
measures the contribution of the right multiples $x_i p$. We shall
see that it is the right module dimension of $L^2(Q,\varphi)p$.
Since the projections span $P'\cap Q$, these numbers determine
$K_E=E_{P'\cap Q}(Q_X)$ uniquely. Indeed, $E_{P'\cap Q}$ is the
orthogonal projection onto $P'\cap Q$ for the scalar product of
$L^2(Q,\varphi)$. We give a direct proof of basis independence.

\Needspace{7\baselineskip}
\pdfbookmark[2]{The two index elements}{node.lem:transfer}

\begin{lemma}\label{lem:transfer}
Let $Q$ act faithfully and unitally on a Hilbert space $H$, and take
commutants in $\mathrm{B}(H)$. For any right basis $X=(x_i)$ for $E$,
the formula
\[
    \Phi(T)=\sum_i x_i T x_i^*
    \qquad (T\in\mathrm{B}(H),\ Tb=bT\ \text{for all } b\in P)
\]
defines a map $\Phi\colon P'\to Q'$ independent of $X$.

The elements $I_E=\Phi(1)$ and $K_E=E_{P'\cap Q}(Q_X)$ are positive and
invertible in $Z(Q)$ and $Z(P'\cap Q)$, respectively. The map
$\Psi\colon P'\cap Q\to Z(Q)$ given by $\Psi(a)=I_E^{-1}\Phi(a)$ is a
faithful conditional expectation. For $h=I_E^{-1}K_E$ we have
\begin{equation}\label{eq:dual}
    \varphi(\Phi(a))=\varphi(K_Ea),\qquad
    \varphi(\Psi(a))=\varphi(ha)
    \qquad (a\in P'\cap Q).
\end{equation}
In particular, $K_E$ and $h$ are independent of $X$.
\end{lemma}

\begin{proof}
Let $(y_j)$ be another right basis. Fix $T\in P'$ and $z\in Q$.
Expanding each $zx_i$ in the basis $(y_j)$ and using the fact that
$T$ commutes with the coefficients of this expansion, we obtain
\[
\begin{aligned}
    z\sum_i x_i T x_i^*
    &=\sum_{i,j} y_j E(y_j^*zx_i) T x_i^* \\
    &=\sum_j y_j T\left(\sum_i E(y_j^*zx_i)x_i^*\right) \\
    &=\left(\sum_j y_j T y_j^*\right)z.
\end{aligned}
\]
The last equality follows by taking adjoints in the reconstruction
of $z^*y_j$ in the basis $(x_i)$. Taking $z=1$ proves independence
of the basis. Taking the two bases equal gives $\Phi(T)\in Q'$.

For $a\in P'\cap Q$ we thus have $\Phi(a)\in Q'\cap Q=Z(Q)$.
In particular, $I_E\in Z(Q)$. Reconstructing $1$ and then applying
$E$ gives
\[
    \sum_i x_iE(x_i^*)=1=\sum_i E(x_i)E(x_i^*).
\]
Consequently,
\[
    I_E-1=\sum_i\bigl(x_i-E(x_i)\bigr)\bigl(x_i-E(x_i)\bigr)^*
    \geq 0.
\]
It follows that $\Psi$ is well defined. It is positive, unital and
$Z(Q)$-bimodular, hence a conditional expectation onto $Z(Q)$.
If $\Psi(aa^*)=0$, then $\sum_i(x_i a)(x_i a)^*=0$, so $x_i a=0$
for every $i$. Since $a$ commutes with $P$, we obtain
\[
    a=\sum_i x_i E(x_i^*)a=\sum_i x_i a E(x_i^*)=0.
\]
Thus $\Psi$ is faithful.

For $a\in P'\cap Q$, traciality and the defining property of $E_{P'\cap Q}$ give
\[
    \varphi(\Phi(a))
    =\sum_i\varphi(x_i^*x_i a)
    =\varphi(Q_Xa)
    =\varphi(K_Ea).
\]
Since the trace pairing on $P'\cap Q$ is nondegenerate, this identity
determines $K_E$ independently of $X$. Replacing $a$ by $I_E^{-1}a$
gives the second identity in~\eqref{eq:dual}.

To prove centrality, let $u\in P'\cap Q$ be unitary. For $y\in Q$ and
$b\in P$ we have $\varphi(bu^*y)=\varphi(byu^*)$, whence
$E(u^*y)=E(yu^*)$. It follows that $(x_i u)$ is again a right basis,
since
\[
    \sum_i x_i u E(u^*x_i^*y)
    =\left(\sum_i x_i E(x_i^*yu^*)\right)u
    =y.
\]
Computing $K_E$ with this basis gives
\[
    K_E=E_{P'\cap Q}(u^*Q_Xu)=u^*K_Eu.
\]
Thus $K_E\in Z(P'\cap Q)$. It is positive by definition. If $p\in P'\cap Q$ is
its kernel projection, then $\varphi(\Phi(p))=\varphi(K_Ep)=0$.
Faithfulness of $\varphi$ and $\Psi$ gives $p=0$. Since $P'\cap Q$ is
finite dimensional, $K_E$ is invertible.
\end{proof}

By traciality, $\varphi(K_E)=\varphi(I_E)$. This equality holds
on each central summand of $Q$. To compare the two elements on the
central summands of $P'\cap Q$, let $\mathcal Z$ be the set of its
minimal central projections.

\begin{ppauxlemma}
Let $X=(x_i)$ be a right basis for $Q$ over $P$. Then
\begin{equation}\label{eq:hcenter}
 E_{Z(Q)}(h)=1,\qquad E_{Z(Q)}(K_E)=I_E.
\end{equation}
Moreover,
\begin{equation}\label{eq:K-block}
 K_E=\sum_{z\in\mathcal Z}
       \frac{\sum_i\|x_i z\|_2^2}{\varphi(z)}\,z,\qquad
 I_E=\sum_{z\in\mathcal Z}
       \frac{\sum_i\|z x_i\|_2^2}{\varphi(z)}\,z.
\end{equation}
\end{ppauxlemma}

\begin{proof}
For $a\in Z(Q)$, Lemma~\ref{lem:transfer} gives
\[
 \varphi\bigl(E_{Z(Q)}(h)a\bigr)
 =\varphi(ha)=\varphi(\Psi(a))=\varphi(a),
\]
since $\Psi$ fixes $Z(Q)$ pointwise. Taking $a=E_{Z(Q)}(h)-1$
and using faithfulness gives $E_{Z(Q)}(h)=1$. The second identity
in \eqref{eq:hcenter} follows by $Z(Q)$-bimodularity, since
$K_E=I_Eh$ and $I_E\in Z(Q)$.

Fix $z\in\mathcal Z$. Since $K_E\in Z(P'\cap Q)$ and $Z(P'\cap Q)z=\C z$,
there is a scalar $k_z>0$ such that $K_Ez=k_z z$. Multiplying by
$z$ on the left and taking traces, we obtain
\begin{align*}
 k_z\varphi(z)
 &=\varphi(zK_Ez)
   =\varphi\bigl(E_{P'\cap Q}(zQ_Xz)\bigr)\\
 &=\sum_i\varphi\bigl((x_i z)^*(x_i z)\bigr)
   =\sum_i\|x_i z\|_2^2.
\end{align*}
Here we used $K_E=E_{P'\cap Q}(Q_X)$ and the bimodularity of $E_{P'\cap Q}$.
Likewise, $I_E\in Z(Q)\subseteq Z(P'\cap Q)$, so $I_Ez=\iota_z z$ for
some $\iota_z>0$. By traciality,
\[
 \iota_z\varphi(z)=\varphi(zI_Ez)
 =\sum_i\varphi\bigl((z x_i)(z x_i)^*\bigr)
 =\sum_i\|z x_i\|_2^2.
\]
Since $\sum_{z\in\mathcal Z}z=1$, these two computations give
\eqref{eq:K-block}.
\end{proof}

Thus $K_E=I_E$ if and only if $\sum_i\|x_i z\|_2^2=\sum_i\|z x_i\|_2^2$
for every $z\in\mathcal Z$. More generally,
\[
 hz=\frac{\sum_i\|x_i z\|_2^2}{\sum_i\|z x_i\|_2^2}\,z
 \qquad(z\in\mathcal Z).
\]
We shall see after Lemma~\ref{lem:pairing} that the numerator and
denominator are the left and right dimensions, respectively, of
the $P$--$P$ bimodule $zL^2(Q,\varphi)$.

Put $H=L^2(Q,\varphi)$ and write $\widehat x$ for the vector
associated with $x\in Q$. Our scalar products are linear in the
first variable. For $a\in Q$ let
\[
 \lambda(a)\widehat x=\widehat{ax},\qquad
 \rho(a)\widehat x=\widehat{xa},\qquad
 J\widehat x=\widehat{x^*}.
\]
We identify $Q$ with $\lambda(Q)$. The linear $*$-antiautomorphism
$\theta(T)=JT^*J$ of $\mathrm{B}(H)$ interchanges $\lambda(a)$
and $\rho(a)$. Let $e=e_P$ be the Jones projection onto $L^2(P,\psi)$.
Then
\[
 Q_1=\langle Q,e\rangle=\rho(P)',\qquad
 P'\cap Q_1=\lambda(P)'\cap\rho(P)'.
\]
Thus $P'\cap Q_1$ is the algebra of $P$--$P$ bimodule endomorphisms
of $H$. It contains both $\lambda(P'\cap Q)$ and $\rho(P'\cap Q)$.
For a projection $f\in Q_1$ write $Q_f=\{x\in Q:f\widehat x=\widehat x\}$.

Following Bakshi and Gupta \cite[Definition~2.1 and Remark~2.2(1)]{BG20},
we call a finite family $Y=(y_1,\ldots,y_n)$ in $Q$ a \emph{right
Pimsner--Popa system} for $Q$ over $P$ with respect to $E$ if
\[
 G_Y=\bigl[E(y_i^*y_j)\bigr]_{i,j=1}^n
\]
is a projection in $M_n(P)$. It is a \emph{left} system if
$Y^*=(y_1^*,\ldots,y_n^*)$ is a right system, and a \emph{two-sided}
system if it is both a right and a left system.

For an arbitrary finite family $Y$ put
\begin{equation}\label{eq:frames}
 R(Y)=\sum_i y_i e y_i^*,\qquad L(Y)=\sum_i y_i^*e y_i=R(Y^*).
\end{equation}
Both operators belong to $Q_1$. Identifying $Q$ with its image
in $H$ and using $e\widehat x=\widehat{E(x)}$, we obtain, for $x\in Q$,
\begin{align*}
 R(Y)x&=\sum_i y_i E(y_i^*x),\\
 JL(Y)Jx&=\Big(\sum_i y_i^*E(y_i x^*)\Big)^*
          =\sum_i E(xy_i^*)y_i.
\end{align*}
Thus the right and left reconstruction operators are, respectively,
\begin{equation}\label{eq:actual}
 \R_Y=R(Y),\qquad \Lop_Y=JL(Y)J.
\end{equation}

Bakshi and Gupta \cite[Lemma~2.3 and Definition~2.4]{BG20} showed
that $R(Y)$ is a projection for every right system $Y$ and called
it the \emph{support} of $Y$. Their proof also gives the converse
without the additional hypotheses of \cite[Proposition~2.7]{BG20}.

\begin{ppauxlemma}
A finite family $Y=(y_i)_{i=1}^n$ in $Q$ is a right Pimsner--Popa
system if and only if $R(Y)$ is a projection. If $f=R(Y)$ is its support, then
\[
 Q_f=\sum_{i=1}^n y_iP,\qquad
 x=\sum_{i=1}^n y_i E(y_i^*x)\quad(x\in Q_f).
\]
\end{ppauxlemma}

\begin{proof}
Consider the row $V=(y_1e,\ldots,y_ne)\in M_{1,n}(Q_1)$. Then
\[
 VV^*=R(Y),\qquad
 V^*V=\bigl[ey_i^*y_j e\bigr]_{i,j}
      =\bigl[E(y_i^*y_j)e\bigr]_{i,j}.
\]
The representation $b\mapsto be$ of $P$ is faithful. Thus $G_Y$
is a projection if and only if $V^*V$ is a projection. This is
equivalent to $V$ being a partial isometry and hence to $VV^*$
being a projection.

If $f=R(Y)$ is a projection, then $fV=VV^*V=V$, so $fy_i e=y_i e$ for each $i$. Applying this
identity to $\widehat b$, $b\in P$, gives $y_iP\subseteq Q_f$.
For $x\in Q_f$ we have $x=R(Y)x=\sum_i y_iE(y_i^*x)$, which also
proves the reverse inclusion.
\end{proof}

In particular, a right system is a right basis precisely when its
support is $1$ \cite[Lemma~2.6]{BG20}. For a two-sided system the
two reconstruction projections need not coincide. Indeed, every
unitary $u\in Q$ gives a two-sided system $(u)$. The ranges of
$\R_{(u)}$ and $\Lop_{(u)}$ are $uL^2(P)$ and $L^2(P)u$, respectively.
Since $Q\cap L^2(P)=P$, these ranges coincide if and only if
$uPu^*=P$.

For a projection $f\in P'\cap Q_1$ put $\bar f=JfJ$. Since $J$ interchanges
the two actions of $P$, we have $\bar f\in P'\cap Q_1$ and $Q_{\bar f}=Q_f^*$.
We say that $Y$ has \emph{common support} $f$ if $\R_Y=\Lop_Y=f$,
or, equivalently, if $R(Y)=f$ and $L(Y)=\bar f$.

\begin{ppauxlemma}
Let $Y$ be a right Pimsner--Popa system with support $f\in P'\cap Q_1$.
Then $L(Y)\in\bar f Q_1\bar f$. A two-sided system
$Y$ has common support if and only if both $R(Y)$ and $L(Y)$ belong
to $P'\cap Q_1$.
\end{ppauxlemma}

\begin{proof}
Since $y_i\in Q_f$, we have $y_i^*\in Q_{\bar f}$. As $\bar f$
commutes with the right action of $P$, it fixes $y_i^*L^2(P)$
pointwise. Thus $\bar f y_i^*e=y_i^*e$ and
\[
 L(Y)=\sum_i(y_i^*e)(y_i^*e)^*=\bar f L(Y)\bar f.
\]

Suppose that $Y$ is a two-sided system and that $f=R(Y)$ and
$g=L(Y)$ both belong to $P'\cap Q_1$. The preceding assertion gives
$g\leq\bar f$. Applying it to $Y^*$ gives $f\leq\bar g$.
Hence $g=\bar f$. Conversely, if $\R_Y=\Lop_Y=f$, then
$f\in Q_1\cap JQ_1J=P'\cap Q_1$ and $L(Y)=\bar f\in P'\cap Q_1$.
\end{proof}

We shall compare the two reconstruction operators by means of the
module traces. All dimensions are taken with respect to $\psi$.
For a projection $b\in P$, the right module $bL^2(P,\psi)$ has
dimension $\psi(b)$. The left dimension of a module is the right
dimension of its conjugate. The right and left module traces
$\trr$ on $Q_1$ and $\trl$ on $JQ_1J$ are characterized by
\[
 \trr(p)=\dim_\psi((pH)_P),\qquad
 \trl(q)=\dim_\psi({}_P(qH))
\]
for projections $p\in Q_1$ and $q\in JQ_1J$, respectively.
The following trace identity holds for every finite family
$Y=(y_i)$ in $Q$.

\Needspace{7\baselineskip}
\pdfbookmark[2]{The trace pairing}{node.lem:pairing}
\begin{lemma}[Trace pairing]\label{lem:pairing}
The module dimensions above determine faithful normal finite traces,
and $\trl(S)=\trr(\theta(S))$ for $S\in JQ_1J$. For $T\in P'\cap Q_1$ one has
\begin{equation}\label{eq:pair-arbitrary}
 \trr(T\R_Y)=\sum_i\langle T\widehat{y_i},\widehat{y_i}\rangle
              =\trl(T\Lop_Y).
\end{equation}
In particular, for every projection $p\in P'\cap Q_1$,
\begin{equation}\label{eq:pairing}
 \trr(p\R_Y)=\sum_i\|p\widehat{y_i}\|_2^2
 =\trl(p\Lop_Y)=\trr(\bar pL(Y)).
\end{equation}
\end{lemma}
\begin{proof}
Put $K=L^2(P,\psi)$. For every projection $F\in M_n(P)$ we have
\[
 \dim_\psi\big((F K^{\oplus n})_P\big)
 =(\Tr_n\otimes\psi)(F)=\sum_{i=1}^n\psi(F_{ii}),
\]
where $\Tr_n$ is the unnormalized matrix trace.
We argue by induction on $n$. For $n=1$ this is the normalization
$\dim_\psi((bK)_P)=\psi(b)$ for projections $b\in P$.
For $n>1$, let $r$ be the first coordinate projection and let
$Fr=v|Fr|$ be the polar decomposition in $M_n(P)$.
Then $v^*v\leq r$ and $vv^*\leq F$.
The projection $F_0=F-vv^*$ satisfies $F_0r=F_0Fr=0$ and hence
belongs to the lower $(n-1)\times(n-1)$ corner. The partial isometry $v$
therefore gives a right $P$-module decomposition
\[
 F K^{\oplus n}\simeq (v^*v)K^{\oplus n}\oplus F_0K^{\oplus n}.
\]
By additivity of dimension, the induction hypothesis and traciality,
\begin{align*}
 \dim_\psi\big((F K^{\oplus n})_P\big)
 &= (\Tr_n\otimes\psi)(v^*v)+(\Tr_n\otimes\psi)(F_0)\\
 &= (\Tr_n\otimes\psi)(F).
\end{align*}

Fix a right basis $(u_i)_{i=1}^n$. The right $P$-module map
\[
 V\colon H\longrightarrow K^{\oplus n},\qquad
 V\xi=(eu_i^*\xi)_i,
\]
is an isometry since $V^*V=\sum_i u_i e u_i^*=1$.
For $T\in Q_1$, the matrix $VTV^*$ belongs to $M_n(P)$, as its
$(i,j)$-entry is the restriction of $eu_i^*Tu_j e$ to $K$.
Thus $T\mapsto VTV^*$ is a faithful normal $*$-homomorphism
of $Q_1$ into $M_n(P)$. For every projection $p\in Q_1$, $V$
identifies $pH$ with $(VpV^*)K^{\oplus n}$ as right $P$-modules.
By the preceding computation, the pullback of $\Tr_n\otimes\psi$
therefore takes the value $\dim_\psi((pH)_P)$ on $p$.
Since a finite trace is determined by its values on projections,
we obtain, independently of the choice of basis,
\[
 \trr(T)=(\Tr_n\otimes\psi)(VTV^*)\qquad(T\in Q_1).
\]

For a projection $q\in JQ_1J$, the map
$\overline{\xi}\mapsto J\xi$ identifies the conjugate of the left
module $qH$ with the right module $(JqJ)H$, since
$J(b^*\xi)=(J\xi)b$ for $b\in P$. Hence
$\dim_\psi({}_P(qH))=\trr(JqJ)$. As $\theta$ is a normal
$*$-anti-isomorphism from $JQ_1J$ onto $Q_1$, the unique trace
with these values is
\[
 \trl(S)=\trr(\theta(S))=\trr(JS^*J)\qquad(S\in JQ_1J).
\]

In particular, $\trr(e)=\trl(e)=1$. For a finite-index subfactor
$N\subseteq M$ we have $\trr=[M:N]\tau_1$, since $M_1$ is a factor
with normalized trace $\tau_1$ and $\trr(1)=\dim_N(L^2(M)_N)=[M:N]$.

We now compute the pairing. For every projection $b\in P$,
$(be)H=bK$, whence $\trr(be)=\psi(b)$. By the spectral theorem
this holds for all $b\in P$. Thus, for $x,y\in Q$,
\begin{equation}\label{eq:moduletrace}
 \trr(xey^*)=\trr(ey^*xe)=\psi(E(y^*x))=\varphi(y^*x).
\end{equation}
For $T\in Q_1$ we have $Te=\sum_i u_i(eu_i^*Te)\in Qe$, so
$Q_1e=Qe$. Inserting $1=\sum_i u_i e u_i^*$ on the right of $T$ also
gives $Q_1=\operatorname{span}QeQ$. Write $Txe=ze$ with $z\in Q$. Then
$T\widehat{x}=\widehat{z}$, and \eqref{eq:moduletrace} gives
\begin{equation}\label{eq:vector}
 \trr(Txey^*)=\varphi(y^*z)=\langle T\widehat{x},\widehat{y}\rangle.
\end{equation}
In particular, for any right basis $X=(x_i)$,
\[
 \trr(T)=\sum_i\langle T\widehat{x_i},\widehat{x_i}\rangle.
\]

Let $Y=(y_i)$ be an arbitrary finite family in $Q$ and
$T\in P'\cap Q_1=Q_1\cap JQ_1J$. Since $\theta(\Lop_Y)=L(Y)$,
traciality and \eqref{eq:vector} give
\begin{align*}
 \trl(T\Lop_Y)
 &=\trr\big(L(Y)\theta(T)\big)=\trr\big(\theta(T)L(Y)\big)\\
 &=\sum_i\langle\theta(T)\widehat{y_i^*},\widehat{y_i^*}\rangle
  =\sum_i\langle JT^*\widehat{y_i},J\widehat{y_i}\rangle\\
 &=\sum_i\langle T\widehat{y_i},\widehat{y_i}\rangle
  =\trr(T\R_Y).
\end{align*}

For $T=p$ a projection the scalar products become squared norms.
Moreover, $\trl(p\Lop_Y)=\trr(L(Y)\bar p)=\trr(\bar p L(Y))$.
This proves \eqref{eq:pairing}.
\end{proof}

The two restrictions of the right module trace explain the roles of
$I_E$ and $K_E$. For a right basis $X=(x_i)$ the formula following
\eqref{eq:vector} yields
\begin{equation}\label{eq:restrictions}
\begin{aligned}
 \trr(\lambda(z))&=\sum_i\varphi(x_i^*zx_i)=\varphi(I_Ez)
                   &&(z\in Q),\\
 \trr(\rho(a))&=\sum_i\varphi(x_i^*x_i a)=\varphi(K_Ea)
                   &&(a\in P'\cap Q).
\end{aligned}
\end{equation}
In particular, for a projection $p\in P'\cap Q$,
\[
 \dim_\psi((pH)_P)=\varphi(I_Ep),\qquad
 \dim_\psi((Hp)_P)=\varphi(K_Ep).
\]
Both $pH$ and $Hp$ are right $P$-modules. The second identity gives
the promised interpretation of the numerator of \eqref{eq:K-block}.
Since $\theta(p)=\rho(p)$, it also gives
$\dim_\psi({}_P(pH))=\varphi(K_Ep)$. Thus $K_E$ records the left
dimensions of precisely those summands whose right dimensions are
recorded by $I_E$. The next proposition extends this comparison from
$P'\cap Q$ to all of $P'\cap Q_1$.

\begin{proposition}\label{prop:density}
On $P'\cap Q_1$ the density of the left module trace with respect
to the right module trace is given by
\begin{equation}\label{eq:delta}
\begin{gathered}
    \Delta=K_E\,\theta(K_E^{-1})=h\,\theta(h^{-1})\in Z(P'\cap Q_1),\\
    \trl(T)=\trr(\Delta T)\qquad(T\in P'\cap Q_1).
\end{gathered}
\end{equation}
In particular, $\theta(\Delta)=\Delta^{-1}$.
\end{proposition}
\begin{proof}
Fix a right basis $X$, let $T\in P'\cap Q_1$ and put $S=\sum_i x_iTx_i^*$.
By Lemma~\ref{lem:transfer}, $S$ belongs to $Q'\cap Q_1$.
In the tracial representation $Q'=\rho(Q)$ and $Q_1=\rho(P)'$,
so $Q'\cap Q_1=\rho(P'\cap Q)$. Write $S=\theta(a)$ with $a\in P'\cap Q$.

The trace pairing for $X$ gives $\trr(pL(X))=\trr(\bar p)$ for
projections $p\in P'\cap Q_1$, on applying \eqref{eq:pairing} to $\bar p$.
By linearity and normality, followed by cyclicity, we obtain
\[
 \trl(T)=\trr(TL(X))
        =\sum_i\trr(Tx_i^*e x_i)=\trr(eS).
\]
On $L^2(P,\psi)$, right multiplication by $a$ agrees with left
multiplication by $a$, since $a$ commutes with $P$. Thus $Se=ae$
and $\trr(eS)=\varphi(a)$ by \eqref{eq:moduletrace}. On the other hand,
the second identity of \eqref{eq:restrictions} gives
\[
 \trr\big(\theta(K_E^{-1})S\big)
   =\trr\big(\theta(aK_E^{-1})\big)
   =\varphi(K_EaK_E^{-1})=\varphi(a).
\]
This is where the inverse of $K_E$ enters the formula.

Put $U=\theta(K_E^{-1})T\in P'\cap Q_1$. Right multiplication commutes
with each $x_i$, so
\[
 \trl(T)=\sum_i\trr(x_i U x_i^*)=\trr(UQ_X).
\]
To replace $Q_X$ by $K_E$, let $F\colon Q_1\to Q$ be the conditional
expectation preserving the finite trace $\trr$. As $U$ commutes with $P$,
bimodularity implies $F(U)\in P'\cap Q$. Hence $I_EF(U)\in P'\cap Q$. Using first
$F$, then \eqref{eq:restrictions}, and finally the defining property
of $E_{P'\cap Q}$, we get
\begin{align*}
 \trr(UQ_X)
 &=\trr(F(U)Q_X)=\varphi(I_EF(U)Q_X)\\
 &=\varphi(I_EF(U)K_E)=\trr(F(U)K_E)\\
 &=\trr(UK_E)=\trr\big(K_E\theta(K_E^{-1})T\big).
\end{align*}

The operator $\Delta=K_E\theta(K_E^{-1})$ is positive and invertible
because its two factors are commuting positive invertible operators.
For $S_0,T\in P'\cap Q_1$ the trace property of $\trl$ gives
\[
 \trr\big((\Delta S_0-S_0\Delta)T\big)
       =\trl(S_0T)-\trl(TS_0)=0.
\]
Choosing $T=(\Delta S_0-S_0\Delta)^*$ proves centrality. Finally
$\theta(I_E)=I_E$ since $I_E\in Z(Q)$, so the factors $I_E$ cancel
in $h\theta(h^{-1})$. Applying $\theta$ reverses the two factors
and gives $\Delta^{-1}$.
\end{proof}

We record a consequence for the existence proof. Let
$\mathbb E_{P'\cap Q_1}\colon Q_1\to P'\cap Q_1$ be the conditional expectation
preserving $\trr$. For any projection $f\in P'\cap Q_1$, a right system of
support $f$ is obtained by compressing a right basis $W=(w_i)$.
Indeed, $Q_1e=Qe$ gives elements $x_i\in Q$ such that $x_i e=fw_i e$,
and then $R(X)=fR(W)f=f$.

Although $L(X)$ can depend on the choice of this system, its
expectation is determined by $f$. For every projection $q\in P'\cap Q_1$,
\eqref{eq:pairing} applied to $\bar q$ gives
\[
 \trr(qL(X))=\trr(\bar q f)=\trl(\bar f q)
                           =\trr(q\Delta\bar f).
\]
The middle equality uses $\theta(\bar f q)=\bar q f$.
By the defining property of $\mathbb E_{P'\cap Q_1}$ and normality,
\begin{equation}\label{eq:fixed}
           R(X)=f\quad\Longrightarrow\quad
           \mathbb E_{P'\cap Q_1}(L(X))=\Delta\bar f .
\end{equation}
Contractivity and conjugation by $J$ give
\begin{equation}\label{eq:lower}
 \|\Lop_X-f\|=\|L(X)-\bar f\|
       \geq\|(\Delta-1)\bar f\|=\|(\Delta^{-1}-1)f\|.
\end{equation}
In the last equality we used $J\Delta J=\theta(\Delta)=\Delta^{-1}$.

For each intermediate von Neumann algebra $P\subseteq D\subseteq Q$,
let $e_D$ denote the orthogonal projection onto $L^2(D,\varphi|_D)$.
Since $h$ is positive and commutes with $P$, the von Neumann algebra
\[
    \{h\}'\cap Q=\{x\in Q:xh=hx\}
\]
is intermediate. On $H$ the operator $\Delta$ acts by
$\widehat x\mapsto\widehat{hxh^{-1}}$. We shall see that the
$P$--$P$ subbimodules admitting simultaneous reconstruction are
precisely those contained in $L^2(\{h\}'\cap Q)$.

\Needspace{7\baselineskip}
\pdfbookmark[2]{Theorem \getrefnumber{thm:main} and its proof}{node.thm:main}
\begin{theorem}[Prescribed support]\label{thm:main}
Let $f$ be a projection in $P'\cap Q_1$. The following conditions are equivalent.
\begin{enumerate}
\item There is a finite family $X$ in $Q$ with $\R_X=\Lop_X=f$.
\item $\trr(p)=\trl(p)$ for every projection $p\in P'\cap Q_1$ with $p\leq f$.
\item $f\leq e_{\{h\}'\cap Q}$.
\end{enumerate}
\end{theorem}
\begin{proof}[Proof of Theorem~\ref{thm:main}]
Suppose first that $\R_X=\Lop_X=f$. If $p\leq f$ is a projection in
$P'\cap Q_1$, then $pf=p$. Applying \eqref{eq:pairing} to this particular
family gives
\[
 \trr(p)=\trr(p\R_X)=\sum_i\|p\widehat{x_i}\|_2^2
             =\trl(p\Lop_X)=\trl(p).
\]
This proves \textup{(1)}$\Rightarrow$\textup{(2)} and explains why one
must test all subprojections of $f$.

We next show that \textup{(2)} is equivalent to $\Delta f=f$. Since
$\Delta$ is central in $P'\cap Q_1$, the self-adjoint operator
$T=(\Delta-1)f$ belongs to $f(P'\cap Q_1)f$. For every projection $p$ in this
corner,
\[
                  \trr(Tp)=\trl(p)-\trr(p).
\]
Under \textup{(2)} the right side vanishes. Taking $p$ successively to be
the positive and negative spectral projections of $T$ gives
$\trr(T_+)=\trr(T_-)=0$. Faithfulness implies $T=0$. Conversely,
$\Delta f=f$ implies $\Delta p=p$ for each $p\leq f$, giving
\textup{(2)} by \eqref{eq:delta}.

To identify the $1$-eigenspace of $\Delta$, write
$h=\sum_j t_jq_j$ with distinct $t_j>0$. The projections $q_j$ belong
to $P'\cap Q$, and the orthogonal decomposition
\[
      H=\bigoplus_{j,k}q_j H q_k,\qquad
      \Delta|_{q_j H q_k}=(t_j/t_k)\,1_{q_j H q_k}
\]
shows that $\ker(\Delta-1)=\bigoplus_j q_jHq_j$. An element of $Q$
commutes with $h$ if and only if it commutes with every $q_j$. Hence
\[
    \{h\}'\cap Q=\bigoplus_j q_j Q q_j,\qquad
    L^2(\{h\}'\cap Q)=\bigoplus_j q_j H q_j=\ker(\Delta-1).
\]
Thus $\Delta f=f$ is equivalent to $f\leq e_{\{h\}'\cap Q}$.
This proves \textup{(2)}$\Leftrightarrow$\textup{(3)}.

It remains to construct the family when $\Delta f=f$. We may assume
$f\ne0$, the empty family sufficing for $f=0$. The two constructions
we use below are proved independently in Sections~\ref{sec:finite}
and~\ref{sec:factor}.

In finite dimensions let $(a_i)$ be an orthonormal basis of $fH$
for the scalar product induced by $\varphi$, and put
$x_i=a_i\Ind(\psi)^{-1/2}$. Proposition~\ref{prop:composition} gives
\[
                     \R_X=f,\qquad \Lop_X=\Delta^{-1}f=f.
\]
Here the second equality uses $\Delta f=f$.

In the subfactor case, write $P=N$ and $Q=M$. We apply Lemma~\ref{lem:local} to the
two projections $f$ and $g=\bar f$. Since $\theta(\Delta)=\Delta^{-1}$, we have
$\Delta g=g$ as well. For each $r=f,g$ the lemma gives a fixed
operator $D_r\in\bar r M_1\bar r$ and realizes the pair
$(R,L)=(r+H_r,D_r)$ for every sufficiently small self-adjoint
$H_r\in rM_1r$ with zero expectation onto $N'\cap M_1$. At $H_r=0$ we have
$\mathbb E_{N'\cap M_1}(D_r)=\bar r$ by \eqref{eq:fixed}, since $\Delta\bar r=\bar r$.

The normalized trace on $M_1$ is proportional to $\trr$, and
\eqref{eq:double-index} gives the index bound $[M:N]^2$ for
$N\subseteq M_1$. Apply \eqref{eq:uniform-average} to $D_f-g$
and $D_g-f$. We obtain finite averages $\mathcal{T},\mathcal{S}$ of
conjugations by unitaries of $N$ such that
\[
        \mathcal{T}(D_f)=g+T,\qquad \mathcal{S}(D_g)=f+S,
\]
where $\|T\|$ and $\|S\|$ are smaller than both correction radii.
Indeed, $f$ and $g$ commute with $N$ and so are fixed by both
averages. The averages also preserve $\mathbb E_{N'\cap M_1}$, since
pairing against any element of $N'\cap M_1$ is unchanged by conjugation.
Thus $T\in gM_1g$ and $S\in fM_1f$ are self-adjoint with zero
expectation. If $f=g$, use the same average twice, so that $S=T$.

Now take $H_f=-S$ and $H_g=-T$. Lemma~\ref{lem:local} realizes
$(f-S,D_f)$ and $(g-T,D_g)$. For any family $W$ and any $u\in\U(N)$,
commutation of $e$ with $u$ gives
\[
            R(Wu^*)=R(W),\qquad L(Wu^*)=uL(W)u^*.
\]
Concatenating the families $Wu_j^*$ after multiplying them by the
square roots of the averaging weights therefore averages the second
coordinate alone. Applying $\mathcal{T}$ to the first pair in this
way and $\mathcal{S}$ to the second, we obtain families $Y,Z$ with
\[
        (R(Y),L(Y))=(f-S,g+T),\qquad
        (R(Z),L(Z))=(g-T,f+S).
\]
Taking adjoints interchanges the coordinates. Hence
$X=2^{-1/2}(Y,Z^*)$ satisfies
\[
 R(X)=\tfrac12(f-S+f+S)=f,\qquad
 L(X)=\tfrac12(g+T+g-T)=g .
\]
Conjugating the latter equality by $J$ gives $\Lop_X=f$, as required.
\end{proof}

We now specialize the support criterion to the whole of $H$.

\proofmark{Theorem}{thm:index}
\begin{proof}[Proof of Theorem~\ref{thm:index}]
If $X$ is a two-sided basis, then $X^*$ is a right basis. Computing
the index with $X^*$ yields $\sum_i x_i^*x_i=I_E$. This proves
\textup{(1)}$\Rightarrow$\textup{(2)}. If a right basis $Y$ satisfies
\textup{(2)}, then $K_E=E_{P'\cap Q}(Q_Y)=E_{P'\cap Q}(I_E)=I_E$ since $I_E\in Z(Q)$.
This gives \textup{(3)}.

By Theorem~\ref{thm:main} with $f=1$, a two-sided basis exists
if and only if $e_{\{h\}'\cap Q}=1$, or equivalently,
$\{h\}'\cap Q=Q$. This means that $h\in Z(Q)$. Since
$E_{Z(Q)}(h)=1$ by \eqref{eq:hcenter}, centrality of $h$ in $Q$
is equivalent to $h=1$, that is, to $K_E=I_E$.
This proves \textup{(3)}$\Rightarrow$\textup{(1)}.

Finally, Lemma~\ref{lem:transfer} gives
\[
   \varphi(\Psi(a))-\varphi(a)=\varphi((h-1)a)\qquad(a\in P'\cap Q).
\]
If $h=1$, this difference vanishes for every $a$. Conversely,
if it vanishes for every $a$, take $a=h-1\in P'\cap Q$ to obtain
$\varphi((h-1)^2)=0$. Faithfulness gives $h=1$. Since $\Psi$ is
independent of the right basis, this proves
\textup{(3)}$\Leftrightarrow$\textup{(4)}.
\end{proof}

\begin{example}\label{ex:sumonly}
For the diagonal expectation $M_2(\C)\to\C^2$ take the two families
\[
 X_\pm=(e_{11}+e_{12},\,e_{21}\pm e_{22}).
\]
Both are right bases. Indeed, in each column the two column vectors
form an orthonormal basis of $\C^2$, and the diagonal entries of
$E(x_i^*y)$ are the corresponding scalar products. However,
\[
 Q_{X_+}=2\begin{pmatrix}1&1\\1&1\end{pmatrix},
 \qquad Q_{X_-}=2\begin{pmatrix}1&0\\0&1\end{pmatrix}.
\]
Here $P'\cap Q$ is the diagonal algebra, so $K_E=2\,1=I_E$ for both choices.
Even $X_-$, for which $Q_{X_-}=I_E$, fails left reconstruction. At
$y=e_{11}$ the left sum is $e_{11}+e_{12}$. On the other hand, the four
matrix units $(e_{ij})_{i,j=1}^2$ give a two-sided basis. Indeed,
$e_{ij}E(e_{ji}y)=y_{ij}e_{ij}$, and the family is closed under adjoints.
\end{example}

Even when $Q$ has no two-sided basis over $P$, one may ask which
intermediate von Neumann algebras do. Theorem~\ref{thm:main} shows
that they form an interval with largest element $\{h\}'\cap Q$.
In the subfactor case this yields a permanence property for extremality
under generation by intermediate subfactors. For each intermediate
von Neumann algebra $D$, let $E_D\colon Q\to D$ denote the
$\varphi$-preserving conditional expectation.

\begin{corollary}\label{cor:largest}
Let $P\subseteq D\subseteq Q$ be an intermediate von Neumann algebra.
Then $D$ admits a two-sided Pimsner--Popa basis over $P$ for $E|_D$
if and only if $D\subseteq\{h\}'\cap Q$. In particular,
$\{h\}'\cap Q$ is the largest intermediate algebra with this property.

Moreover, if $(d_i)_{i=1}^n$ is any two-sided basis for
$\{h\}'\cap Q$ over $P$, then $(E_D(d_i))_{i=1}^n$ is a two-sided
basis for $D$ over $P$ whenever $P\subseteq D\subseteq\{h\}'\cap Q$.
\end{corollary}

\begin{proof}
Suppose that $X=(x_i)$ is a two-sided basis for $D$ over $P$.
Since $E\circ E_D=E$ and $E_D$ is $D$-bimodular, applying the
two reconstruction identities to $E_D(a)$ gives
\[
 \sum_i x_i E(x_i^*a)=E_D(a)=\sum_i E(ax_i^*)x_i
 \qquad(a\in Q).
\]
Thus $\R_X=\Lop_X=e_D$ on $H$. By Theorem~\ref{thm:main},
$e_D\leq e_{\{h\}'\cap Q}$, whence $D\subseteq \{h\}'\cap Q$.

Conversely, apply Theorem~\ref{thm:main} to the projection
$f=e_{\{h\}'\cap Q}\in P'\cap Q_1$. This gives a finite family
$(d_i)$ in $Q$ with common support $f$. Since $\sum_i d_i e d_i^*=f$,
the range of each $d_i e$ lies in $fH$. In particular,
\[
    \widehat{d_i}=f\widehat{d_i}
        =\widehat{E_{\{h\}'\cap Q}(d_i)}.
\]
Thus each $d_i$ belongs to $\{h\}'\cap Q$. Restricting the two
reconstruction identities to this algebra gives a two-sided basis
over $P$.

Now let $(d_i)$ be any such basis, and suppose that
$P\subseteq D\subseteq\{h\}'\cap Q$. Put $y_i=E_D(d_i)$. For $x\in D$
we have
\[
 E(d_i^*x)=E(y_i^*x),\qquad E(xd_i^*)=E(xy_i^*).
\]
Applying $E_D$ to the two expansions of $x$ in terms of $(d_i)$
therefore gives
\[
 x=\sum_i y_i E(y_i^*x)=\sum_i E(xy_i^*)y_i .\qedhere
\]
\end{proof}

\begin{corollary}\label{cor:joins}
Let $(D_i)_{i\in I}$ be a family of intermediate von Neumann
algebras for $P\subseteq Q$ and put $D=\bigvee_{i\in I}D_i$.
Then $D$ admits a two-sided Pimsner--Popa basis over $P$ if and
only if each $D_i$ does.

In particular, let $N\subseteq M$ be a finite-index inclusion of
$\mathrm{II}_1$ factors and let $(P_i)_{i\in I}$ be intermediate
subfactors generating $M$. Then $N\subseteq M$ is extremal if and
only if $N\subseteq P_i$ is extremal for every $i\in I$.
\end{corollary}

\begin{proof}
Since $\{h\}'\cap Q$ is a von Neumann algebra,
\[
 \bigvee_{i\in I}D_i\subseteq \{h\}'\cap Q
 \quad\Longleftrightarrow\quad
 D_i\subseteq \{h\}'\cap Q\quad\text{for every }i\in I.
\]
The first assertion follows from Corollary~\ref{cor:largest}.
For the second, apply the first assertion with $P=N$, $Q=M$ and $D_i=P_i$.
Each inclusion $N\subseteq P_i$ has finite index, and the trace-preserving
expectation onto $N$ is the restriction of $E_N$ to $P_i$.
The conclusion now follows from Theorem~\ref{cor:jones} applied
to $N\subseteq M$ and to each $N\subseteq P_i$.
\end{proof}

\section{Two-sidedness in finite dimensions}\label{sec:finite}
We prove Theorem~\ref{thm:finite-intro} by constructing a right basis
from an ordinary orthonormal basis of $L^2(\mathcal{A},\varphi)$. The index of the
restricted trace determines when this construction also gives left
reconstruction. The same argument applies to a prescribed subbimodule.

In this section $\mathcal{B}\subseteq \mathcal{A}$ is a unital inclusion of finite-dimensional
$C^*$-algebras. We call the inclusion \emph{connected} if $Z(\mathcal{B})\cap Z(\mathcal{A})=\C1$,
equivalently if its bipartite inclusion graph is connected. Throughout this section, $\varphi$ is a faithful
tracial state on $\mathcal{A}$, and $\psi=\varphi|_{\mathcal{B}}$. We denote by
$E\colon \mathcal{A}\to \mathcal{B}$ the $\varphi$-preserving conditional
expectation.
Let $D_{\mathcal{B}}=\dim_{\C} \mathcal{B}$. If $(b_\alpha)_{\alpha=1}^{D_{\mathcal{B}}}$ is any orthonormal basis of
$L^2(\mathcal{B},\psi)$, set
\begin{equation}\label{eq:casimir}
 c_{\mathcal{B}}=\sum_\alpha b_\alpha^*b_\alpha.
\end{equation}
 Let
$\lambda\colon \mathcal{B}\to\mathrm{B}(L^2(\mathcal{B},\psi))$ denote the left
regular representation of $\mathcal{B}$. We have
\[
\Tr_{L^2(\mathcal{B},\psi)}(\lambda(b))
=\sum_\alpha\langle bb_\alpha,b_\alpha\rangle
=\sum_\alpha\psi(b_\alpha^*bb_\alpha),
\qquad b\in \mathcal{B},
\]
where $\Tr_{L^2(\mathcal{B},\psi)}$ denotes the unnormalized operator
trace. 
\begin{lemma}\label{lem:casimir}
The element $c_{\mathcal{B}}$ is independent of the orthonormal basis, belongs to $Z(\mathcal{B})$ and is
positive and invertible. Moreover,
\begin{equation}\label{eq:reg}
 c_{\mathcal{B}}=\sum_\alpha b_\alpha b_\alpha^*,\qquad
 \psi(c_{\mathcal{B}} b)=\Tr_{L^2(\mathcal{B},\psi)}(\lambda(b))\quad(b\in \mathcal{B}).
\end{equation}
In particular, $\psi(c_{\mathcal{B}})=D_{\mathcal{B}}$, and $c_{\mathcal{B}}=D_{\mathcal{B}}1$ if and only if $\psi$ is the normalized
regular representation trace of $\mathcal{B}$.
\end{lemma}
\begin{proof}
Let $(d_\beta)_\beta$ be another orthonormal basis of
$L^2(\mathcal{B},\psi)$. Writing $d_\beta=\sum_\alpha u_{\beta\alpha}b_\alpha$
for a unitary matrix $(u_{\beta\alpha})\in M_{D_{\mathcal{B}}}(\C)$, we obtain
\[
\sum_\beta d_\beta^*d_\beta
=\sum_{\alpha,\gamma}
\Big(\sum_\beta \overline{u_{\beta\alpha}}u_{\beta\gamma}\Big)
b_\alpha^*b_\gamma
=\sum_\alpha b_\alpha^*b_\alpha.
\]
Thus $c_{\mathcal{B}}$ is independent of the choice of orthonormal basis.

For each $u\in\U(\mathcal{B})$, traciality of $\psi$ ensures that
$(ub_\alpha u^*)_\alpha$ is again an orthonormal basis of
$L^2(\mathcal{B},\psi)$. Hence, by basis independence,
\[
c_{\mathcal{B}}=\sum_\alpha(ub_\alpha u^*)^*(ub_\alpha u^*)
=uc_{\mathcal{B}}u^*,
\]
which shows that $c_{\mathcal{B}}\in Z(\mathcal{B})$. Moreover, choosing an
orthonormal basis with $b_1=1$, we see that
\[
c_{\mathcal{B}}=1+\sum_{\alpha=2}^{D_{\mathcal{B}}}b_\alpha^*b_\alpha\geq 1.
\]
In particular, $c_{\mathcal{B}}$ is positive and invertible.

Since $\psi$ is tracial, the adjoint operation is antiunitary
on $L^2(\mathcal{B},\psi)$. Thus $(b_\alpha^*)_\alpha$ is also an
orthonormal basis, and another application of basis independence
gives
\[
c_{\mathcal{B}}=\sum_\alpha b_\alpha b_\alpha^*.
\]
Consequently, for every $b\in \mathcal{B}$,
\[
\begin{aligned}
\Tr_{L^2(\mathcal{B},\psi)}(\lambda(b))
&=\sum_\alpha\langle bb_\alpha,b_\alpha\rangle
 =\sum_\alpha\psi(b_\alpha^*bb_\alpha)\\
&=\psi\Big(b\sum_\alpha b_\alpha b_\alpha^*\Big)
 =\psi(c_{\mathcal{B}}b).
\end{aligned}
\]
Taking $b=1$ yields $\psi(c_{\mathcal{B}})=D_{\mathcal{B}}$.

Finally, the preceding identity gives
\[
\tau_{\mathrm{reg}}(b)
=\frac{1}{D_{\mathcal{B}}}\Tr_{L^2(\mathcal{B},\psi)}(\lambda(b))
=\frac{1}{D_{\mathcal{B}}}\psi(c_{\mathcal{B}}b),\qquad b\in \mathcal{B}.
\]
It follows that $\psi=\tau_{\mathrm{reg}}$ if and only if
\[
\psi\big((c_{\mathcal{B}}-D_{\mathcal{B}}1)b\big)=0,\qquad b\in \mathcal{B},
\]
which, by faithfulness of $\psi$, is equivalent to $c_{\mathcal{B}}=D_{\mathcal{B}}1$.
\end{proof}

Put $H=L^2(\mathcal{A},\varphi)$ and identify $\mathcal{A}$ with $H$ as a vector
space, equipped with the inner product
$\langle x,y\rangle=\varphi(y^*x)$.
For $\xi\in H$, let $\Theta_\xi\in\mathrm{B}(H)$ denote
the positive operator of rank at most one given by
\[
\Theta_\xi(z)=\langle z,\xi\rangle\xi,\qquad z\in H.
\]
For a finite family $X=(x_i)_i$ in $H$, we denote by
\[
F_X=\sum_i\Theta_{x_i}
\]
its scalar frame operator. 
A scalar orthonormal basis of $L^2(\mathcal{B},\psi)$ is a right basis for the scalar
expectation $\mathcal{B}\to\C1$ defined by $\psi$. Thus $c_{\mathcal{B}}=\Ind(\psi)$. Define
$c_{\mathcal{A}}=\Ind(\varphi)$ in the same way.

\begin{lemma}\label{lem:scalar}
For every finite family $X$ in $\mathcal{A}$,
\begin{equation}\label{eq:scalar}
 \R_X=\sum_\alpha\rho(b_\alpha)F_X\rho(b_\alpha)^*,\qquad
 \Lop_X=\sum_\alpha\lambda(b_\alpha)F_X\lambda(b_\alpha)^*.
\end{equation}
The canonical module traces on $\rho(\mathcal{B})'$ and $\lambda(\mathcal{B})'$, respectively, are
\begin{equation}\label{eq:weighted}
 \trr(T)=\Tr_H(\rho(c_{\mathcal{B}}^{-1})T),\qquad
 \trl(S)=\Tr_H(\lambda(c_{\mathcal{B}}^{-1})S).
\end{equation}
These traces satisfy \eqref{eq:moduletrace} and \eqref{eq:pairing}.
\end{lemma}
\begin{proof}
Since $E$ is the orthogonal projection onto $\mathcal{B}$ for the scalar
product of $H$, we have $E(y)=\sum_\alpha\varphi(b_\alpha^*y)b_\alpha$.
The coefficients in the two reconstruction formulas are therefore
\[
 \varphi(b_\alpha^*x_i^*y)=\langle y,x_i b_\alpha\rangle,\qquad
 \varphi(b_\alpha^*y x_i^*)=\langle y,b_\alpha x_i\rangle.
\]
Here traciality is used in the second identity. It follows that
\[
 \R_X=\sum_{i,\alpha}\Theta_{x_i b_\alpha},\qquad
 \Lop_X=\sum_{i,\alpha}\Theta_{b_\alpha x_i}.
\]
Since $\Theta_{T\xi}=T\Theta_\xi T^*$, this gives \eqref{eq:scalar}.

In particular, if $(a_i)$ is an orthonormal basis of $H$, the family
$X=(a_i c_{\mathcal{B}}^{-1/2})_i$ has $F_X=\rho(c_{\mathcal{B}}^{-1})$. As $\rho$ reverses
products, the first identity of \eqref{eq:scalar} yields
\[
  \R_X=\rho\Big(\sum_\alpha b_\alpha^*c_{\mathcal{B}}^{-1}b_\alpha\Big)=1
\]
by centrality of $c_{\mathcal{B}}$ and \eqref{eq:reg}. This proves existence of
a right basis without any assumption on the module traces.

To verify the normalization of the first trace in \eqref{eq:weighted},
write $D_r(T)=\Tr_H(\rho(c_{\mathcal{B}}^{-1})T)$ for $T\in\rho(\mathcal{B})'$.
This is a faithful trace since $\rho(c_{\mathcal{B}}^{-1})$ is positive,
invertible and central in $\rho(\mathcal{B})'$. For a single $x\in \mathcal{A}$ the first
rank-one expansion above gives
\begin{align*}
 D_r(xex^*)
 &=\sum_\alpha\langle x b_\alpha c_{\mathcal{B}}^{-1},x b_\alpha\rangle\\
 &=\varphi\Big(x^*x\sum_\alpha b_\alpha c_{\mathcal{B}}^{-1}b_\alpha^*\Big)
 =\varphi(x^*x).
\end{align*}
Polarization gives $D_r(xey^*)=\varphi(y^*x)$. By
\eqref{eq:moduletrace} and $\mathcal{A}_1=\operatorname{span}\mathcal{A}e\mathcal{A}$, this proves
$D_r=\trr$. Applying $\theta$ interchanges the two actions and
preserves $\Tr_H$. Hence $\trl(S)=\trr(\theta(S))$ gives the other
formula in \eqref{eq:weighted}. The pairing now follows from
Lemma~\ref{lem:pairing}.
\end{proof}

\begin{proposition}\label{prop:composition}
Let $\mathcal{B}\subseteq \mathcal{A}$ be finite dimensional and put $c_{\mathcal{A}}=\Ind(\varphi)$
and $c_{\mathcal{B}}=\Ind(\psi)$. For any right basis $X$ one has
\begin{equation}\label{eq:composition}
 c_{\mathcal{A}}=\Phi(c_{\mathcal{B}})=c_{\mathcal{B}} K_E,\qquad
 h=(c_{\mathcal{A}} I_E^{-1})c_{\mathcal{B}}^{-1},\qquad
 \Delta=\lambda(c_{\mathcal{B}}^{-1})\rho(c_{\mathcal{B}}).
\end{equation}
If $f\in \mathcal{B}'\cap \mathcal{A}_1$ is a projection and $(a_i)$ is a scalar orthonormal
basis of $fH$, the family $Y=(a_i c_{\mathcal{B}}^{-1/2})_i$ satisfies
\begin{equation}\label{eq:finitepair}
                         \R_Y=f,\qquad \Lop_Y=\Delta^{-1}f .
\end{equation}
\end{proposition}
\begin{proof}
Since $R(X)=1$, the expansion of $R(X)$ in the proof of
Lemma~\ref{lem:scalar} shows that the products $x_i b_\alpha$ form
a Parseval frame of the scalar Hilbert space $H$. The adjoints of these products
also form a Parseval frame, since $J$ is antiunitary. Either family
is a right basis for the scalar expectation $\varphi$. Computing its
index in the two ways gives
\[
 c_{\mathcal{A}}=\sum_{i,\alpha}x_i b_\alpha b_\alpha^* x_i^*=\Phi(c_{\mathcal{B}}),
 \qquad c_{\mathcal{A}}=\sum_\alpha b_\alpha^*Q_X b_\alpha .
\]
For $a\in \mathcal{B}'\cap \mathcal{A}$ the second formula gives
\begin{align*}
 \varphi(ac_{\mathcal{A}})
 &=\sum_\alpha\varphi(b_\alpha a b_\alpha^*Q_X)
   =\varphi(ac_{\mathcal{B}} Q_X)=\varphi(ac_{\mathcal{B}} K_E).
\end{align*}
In the last step we used $ac_{\mathcal{B}}\in \mathcal{B}'\cap \mathcal{A}$, since $c_{\mathcal{B}}\in Z(\mathcal{B})$.
Both $c_{\mathcal{A}}$ and $c_{\mathcal{B}}K_E$ lie in $\mathcal{B}'\cap \mathcal{A}$, so they coincide. Substituting
$K_E=c_{\mathcal{A}}c_{\mathcal{B}}^{-1}$ in \eqref{eq:delta} cancels the left and right
actions of $c_{\mathcal{A}}\in Z(\mathcal{A})$, giving the asserted formula for $\Delta$.

The scalar frame operator of $(a_i)$ on $H$ is $f$. Right multiplication
by $c_{\mathcal{B}}^{-1/2}$ commutes with $f$, so the frame operator of $Y$ is
\[
 F_Y=\rho(c_{\mathcal{B}}^{-1/2})f\rho(c_{\mathcal{B}}^{-1/2})=f\rho(c_{\mathcal{B}}^{-1}).
\]
Inserting this in \eqref{eq:scalar} and using \eqref{eq:reg} gives
\begin{align*}
 \R_Y&=f\rho(c_{\mathcal{B}}^{-1})\sum_\alpha\rho(b_\alpha^*b_\alpha)=f,\\
 \Lop_Y&=f\rho(c_{\mathcal{B}}^{-1})\sum_\alpha\lambda(b_\alpha b_\alpha^*)
         =f\rho(c_{\mathcal{B}}^{-1})\lambda(c_{\mathcal{B}})=\Delta^{-1}f .
\end{align*}
Here we have used $\rho(a)\rho(b)=\rho(ba)$ and
$\lambda(a)\lambda(b)=\lambda(ab)$ for $a,b\in \mathcal{B}$.
\end{proof}

For an expectation with nonscalar index we use the norm of the Watatani index in the
minimization problem. For factors this gives the scalar index.
\begin{lemma}\label{lem:minscalar}
Let $\mathcal{B}$ be a finite-dimensional $C^*$-algebra. For every
faithful state $\omega$ on $\mathcal{B}$, we have
\[
\|\Ind(\omega)\|\geq \dim_{\C}\mathcal{B},
\]
with equality if and only if $\omega$ is the normalized
regular representation trace of $\mathcal{B}$.
\end{lemma}

\begin{proof}
Write $\mathcal{B}=\bigoplus_j M_{m_j}(\C)$ and let
$D_{\mathcal{B}}=\dim_{\C}\mathcal{B}=\sum_j m_j^2$. There exist positive
invertible matrices $h_j\in M_{m_j}(\C)$ such that
\[
\omega(b)=\sum_j\Tr_{m_j}(h_jb_j),
\qquad b=(b_j)_j\in \mathcal{B},
\]
where the matrix traces are unnormalized and
$\sum_j\Tr_{m_j}(h_j)=1$.

Choose matrix units $(e_{uv}^{(j)})_{u,v=1}^{m_j}$ in
each summand so that
\[
h_j=\sum_{v=1}^{m_j}\lambda_{jv}e_{vv}^{(j)},
\qquad \lambda_{jv}>0.
\]
Then the family
\[
\left\{
\lambda_{jv}^{-1/2}e_{uv}^{(j)}
: 1\leq u,v\leq m_j,\ j
\right\}
\]
is an orthonormal basis of $L^2(\mathcal{B},\omega)$ and hence
a right basis for the scalar expectation associated with
$\omega$. Denoting by $z_j$ the identity of the $j$th
summand, we obtain
\[
\begin{aligned}
\Ind(\omega)
&=\sum_{j,u,v}\lambda_{jv}^{-1}
  e_{uv}^{(j)}e_{vu}^{(j)}\\
&=\sum_j\Tr_{m_j}(h_j^{-1})z_j.
\end{aligned}
\]
In particular,
\[
\|\Ind(\omega)\|
=\max_j\Tr_{m_j}(h_j^{-1}).
\]

By the Cauchy--Schwarz inequality for the Hilbert--Schmidt
inner product,
\[
m_j^2
=\Tr_{m_j}(h_j^{1/2}h_j^{-1/2})^2
\leq \Tr_{m_j}(h_j)\Tr_{m_j}(h_j^{-1}).
\]
Summing over $j$, we obtain
\[
\begin{aligned}
D_{\mathcal{B}}
&\leq\sum_j\Tr_{m_j}(h_j)\Tr_{m_j}(h_j^{-1})\\
&\leq\|\Ind(\omega)\|\sum_j\Tr_{m_j}(h_j)
=\|\Ind(\omega)\|.
\end{aligned}
\]

Suppose now that equality holds. Equality in the
Cauchy--Schwarz inequality forces each $h_j$ to be a
scalar multiple of the identity. Moreover, since
$\Tr_{m_j}(h_j)>0$ for every $j$, equality in the
second inequality gives
\[
\Tr_{m_j}(h_j^{-1})=D_{\mathcal{B}}
\qquad\text{for every }j.
\]
It follows that $h_j=(m_j/D_{\mathcal{B}})1_{m_j}$ and hence
\[
\omega(b)=\frac{1}{D_{\mathcal{B}}}\sum_j m_j\Tr_{m_j}(b_j)
=\tau_{\mathrm{reg}}(b),\qquad b\in \mathcal{B}.
\]
Conversely, if $\omega=\tau_{\mathrm{reg}}$, the above
formula for the index gives $\Ind(\omega)=D_{\mathcal{B}}1$,
completing the proof.
\end{proof}

\proofmark{Theorem}{thm:finite-intro}
\begin{proof}[Proof of Theorem~\ref{thm:finite-intro}]
We first show, without the connectedness hypothesis, that
\begin{equation}\label{eq:centralCB}
 E\text{ admits a two-sided basis}\quad\Longleftrightarrow\quad
                          c_{\mathcal{B}}\in Z(\mathcal{A}).
\end{equation}
Indeed, a two-sided basis $X$ satisfies $Q_X=I_E$ by left
reconstruction. Since $I_E\in Z(\mathcal{A})$, taking the expectation
onto $\mathcal{B}'\cap\mathcal{A}$ gives $K_E=I_E$. Hence, by
\eqref{eq:composition},
\[
c_{\mathcal{B}}=c_{\mathcal{A}}I_E^{-1}\in Z(\mathcal{A}).
\]
 Conversely,
if $c_{\mathcal{B}}\in Z(\mathcal{A})$, its left and right actions agree. Thus
$\Delta=1$ by \eqref{eq:composition}, and \eqref{eq:finitepair}
with $f=1$ gives a two-sided basis. Equivalently, $\Phi(c_{\mathcal{B}})=c_{\mathcal{B}} I_E$
in this case, giving $K_E=I_E$ by the same identity.

Now assume that the inclusion is connected. Since $c_{\mathcal{B}}\in Z(\mathcal{B})$,
the condition in \eqref{eq:centralCB} is equivalent to $c_{\mathcal{B}}$ being
scalar. Its value must then be $\psi(c_{\mathcal{B}})=D_{\mathcal{B}}$. To express this in
matrix coordinates, use the notation of the introduction and let $z_j$
be the identity of the $j$th block of $\mathcal{B}$. A rank-one projection in
that block has rank $a_{ij}$ in block $i$ of $\mathcal{A}$. Its trace is
therefore $s_j=\sum_i p_i a_{ij}$. The matrix units of block $j$
divided by $\sqrt{s_j}$ are orthonormal. Substitution in
\eqref{eq:casimir} gives
\begin{equation}\label{eq:cbblocks}
              c_{\mathcal{B}}=\sum_j\frac{m_j}{s_j}z_j,\qquad
              s_j=\sum_i p_i a_{ij}.
\end{equation}
Thus $c_{\mathcal{B}}$ is scalar exactly when the ratios in \textup{(2)} are
constant. The equality $c_{\mathcal{B}}=D_{\mathcal{B}}1$ says $s_j=m_j/D_{\mathcal{B}}$ for every $j$,
which is \textup{(3)}. Lemma~\ref{lem:minscalar} identifies
\textup{(3)} with \textup{(4)}.

Finally, when $c_{\mathcal{B}}=D_{\mathcal{B}}1$, the family in \eqref{eq:finitepair} for
$f=1$ is obtained by dividing any scalar orthonormal basis by
$\sqrt{D_{\mathcal{B}}}$. Taking $a_{iuv}=p_i^{-1/2}e_{uv}^{(i)}$ gives
\begin{equation}\label{eq:matrixbasis}
                    \left(\frac{e_{uv}^{(i)}}{\sqrt{p_iD_{\mathcal{B}}}}\right)_{i,u,v}.
\end{equation}
This calculation imposes no compatibility condition on the matrix units.
\end{proof}

The preceding argument also yields a characterization of
the possible common supports of two-sided Pimsner--Popa
systems without the assumption of connectedness.

\begin{corollary}\label{cor:disconnected}
Let $\mathcal{B}\subseteq \mathcal{A}$ be a unital inclusion of finite-dimensional
$C^*$-algebras, with the notation of Theorem~\ref{thm:finite-intro},
but without the connectedness assumption. Let $z_j$ denote the
identity of the $j$th simple summand of $\mathcal{B}$ and let
$q_1,\ldots,q_r$ be the minimal projections of $Z(\mathcal{B})\cap Z(\mathcal{A})$.
Then the following assertions hold.
\begin{enumerate}
\item A projection $f\in \mathcal{B}'\cap \mathcal{A}_1$ is the common support of
a two-sided Pimsner--Popa system if and only if
\[
\frac{m_j}{s_j}=\frac{m_k}{s_k}
\qquad\text{whenever}\qquad
f\big(z_jL^2(\mathcal{A},\varphi)z_k\big)\ne\{0\}.
\]
\item The expectation $E$ admits a two-sided Pimsner--Popa
basis if and only if, for each $1\leq \ell\leq r$, the
normalized restriction
\[
\psi_\ell(b)=\frac{\psi(b)}{\psi(q_\ell)},
\qquad b\in \mathcal{B}q_\ell,
\]
is the normalized regular representation trace of $\mathcal{B}q_\ell$.
\end{enumerate}
\end{corollary}

\begin{proof}
Put $H=L^2(\mathcal{A},\varphi)$. Since the projections $z_j$ are
mutually orthogonal and sum to the identity, we have the
orthogonal decomposition
\[
H=\bigoplus_{j,k}z_jHz_k.
\]
By \eqref{eq:composition} and \eqref{eq:cbblocks},
\[
\Delta=\lambda(c_{\mathcal{B}}^{-1})\rho(c_{\mathcal{B}}),
\qquad
c_{\mathcal{B}}=\sum_j\frac{m_j}{s_j}z_j.
\]
Consequently,
\[
\Delta\xi=\frac{m_k/s_k}{m_j/s_j}\,\xi,
\qquad \xi\in z_jHz_k.
\]
Since $f$ commutes with both the left and right actions of
$\mathcal{B}$, it leaves each summand $z_jHz_k$ invariant. By
Theorem~\ref{thm:main}, $f$ is the common support of a
two-sided Pimsner--Popa system if and only if $\Delta f=f$.
This proves \textup{(1)}.

Taking $f=1$ in \textup{(1)}, we see that $E$ admits a
two-sided basis if and only if
\[
\frac{m_j}{s_j}=\frac{m_k}{s_k}
\qquad\text{whenever}\qquad z_j\mathcal{A}z_k\ne\{0\}.
\]
Now $z_j\mathcal{A}z_k\ne\{0\}$ precisely when there exists an $i$
such that $a_{ij}a_{ik}>0$. Thus the above condition is
equivalent to the constancy of the ratios $m_j/s_j$ on
each connected component of the inclusion graph.

For $1\leq\ell\leq r$, put
\[
J_\ell=\{j:z_j\leq q_\ell\}.
\]
If $m_j/s_j=d_\ell$ for all $j\in J_\ell$, then
\[
\psi(q_\ell)
=\sum_{j\in J_\ell}m_js_j
=\frac{1}{d_\ell}\sum_{j\in J_\ell}m_j^2
=\frac{\dim_{\C}(\mathcal{B}q_\ell)}{d_\ell}.
\]
It follows that
\[
\psi_\ell
=\frac{1}{\dim_{\C}(\mathcal{B}q_\ell)}
  \sum_{j\in J_\ell}m_j\Tr_{m_j},
\]
which is precisely the normalized regular representation
trace of $\mathcal{B}q_\ell$. The converse follows by comparing the
coefficients of the matrix traces in the preceding identity.
This proves \textup{(2)}.
\end{proof}

\begin{remark}
The preceding corollary imposes no restriction on the
relative weights of the connected components. More precisely,
the numbers $\psi(q_\ell)$ may be chosen arbitrarily, subject
only to positivity and $\sum_{\ell=1}^r\psi(q_\ell)=1$.
\end{remark}

We now specialize to the case where $\varphi$ is the Markov
trace for the connected inclusion $\mathcal{B}\subseteq \mathcal{A}$. We retain
the notation of the introduction and regard $m=(m_j)_j$,
$n=(n_i)_i$, $p=(p_i)_i$ and $s=(s_j)_j$ as column vectors.
Thus
\[
n=\Lambda m,\qquad s=\Lambda^t p.
\]
Put $\beta=\|\Lambda\|^2$, where the norm is the operator
norm with respect to the Euclidean norms on the corresponding
vector spaces.

\proofmark{Theorem}{thm:spectral-intro}
\begin{proof}[Proof of Theorem~\ref{thm:spectral-intro}]
We first recall the relation between the trace vectors of
a Markov trace and the inclusion matrix. Let
$\mathcal{A}_1=\langle \mathcal{A},e_{\mathcal{B}}\rangle$ be the basic construction and
let $\varphi_1$ denote the Markov extension of $\varphi$
to $\mathcal{A}_1$. Recall that the inclusion matrix of
$\mathcal{A}\subseteq \mathcal{A}_1$ is $\Lambda^t$ and that
\[
\varphi_1(xe_{\mathcal{B}}y)=\beta^{-1}\varphi(yx),
\qquad x,y\in \mathcal{A}.
\]
In particular, the trace vector of $\varphi_1$ is
$\beta^{-1}s$. Indeed, under the canonical identification
of $\mathcal{B}$ with the full corner $e_{\mathcal{B}}\mathcal{A}_1e_{\mathcal{B}}$, a minimal
projection $q$ in the $j$th simple summand of $\mathcal{B}$
corresponds to the minimal projection $qe_{\mathcal{B}}$ in the
corresponding summand of $\mathcal{A}_1$, and
\[
\varphi_1(qe_{\mathcal{B}})=\beta^{-1}\varphi(q)
              =\beta^{-1}s_j.
\]
Restricting $\varphi_1$ to $\mathcal{A}$, we therefore obtain
\begin{equation}\label{eq:markov}
p=\beta^{-1}\Lambda s,
\qquad
\Lambda\Lambda^t p=\beta p.
\end{equation}
See also \cite[Chapters~2 and~3]{GHJ} for the matrix description
of the basic construction.

It follows that
\[
\Lambda^t\Lambda s
=\beta\Lambda^t p
=\beta s.
\]
Since the inclusion is connected, the nonnegative matrix
$\Lambda^t\Lambda$ is irreducible. Indeed, any two vertices
on the $\mathcal{B}$-side of the inclusion graph are joined by a
path of even length. Consequently, for every pair $j,k$,
there exists an integer $r\geq1$ such that
$(\Lambda^t\Lambda)^r_{jk}>0$. By the Perron--Frobenius
theorem, $s$ is, up to a positive scalar multiple, the
unique strictly positive eigenvector of $\Lambda^t\Lambda$
corresponding to its spectral radius $\beta$.

On the other hand, Theorem~\ref{thm:finite-intro} shows
that $E$ admits a two-sided Pimsner--Popa basis if and only
if $s=m/D_{\mathcal{B}}$. Since
\[
\langle s,m\rangle=\psi(1)=1
\qquad\text{and}\qquad
\langle m,m\rangle=D_{\mathcal{B}},
\]
this is equivalent to $m$ being proportional to $s$.
The Perron--Frobenius theorem therefore yields
\[
\begin{aligned}
E\text{ admits a two-sided Pimsner--Popa basis}
&\iff \Lambda^t\Lambda m=\beta m\\
&\iff \Lambda^t n=\beta m,
\end{aligned}
\]
where the last equivalence follows from $n=\Lambda m$.

The latter equality is precisely the spectral condition
obtained in our earlier work \cite{BB} as a necessary
condition for the existence of a unitary orthonormal
basis. Moreover, by the characterization of Giorgetti
and Longo \cite[Proposition~3.4]{GL}, it is equivalent
to the super-extremality of the inclusion.

Finally, observe that
\[
\frac{\dim_{\C}\mathcal{A}}{\dim_{\C}\mathcal{B}}
=\frac{\langle n,n\rangle}{\langle m,m\rangle}
=\frac{\langle\Lambda^t\Lambda m,m\rangle}
       {\langle m,m\rangle}
\leq\beta.
\]
Since $\beta 1-\Lambda^t\Lambda$ is positive semidefinite,
equality holds if and only if
\[
(\beta 1-\Lambda^t\Lambda)^{1/2}m=0,
\]
or equivalently, $\Lambda^t\Lambda m=\beta m$.
Thus, under the equivalent conditions of the theorem,
\[
\|\Lambda\|^2=\frac{\dim_{\C}\mathcal{A}}{\dim_{\C}\mathcal{B}}.
\]
In particular, $\|\Lambda\|^2$ is rational. Being an
eigenvalue of the integral matrix $\Lambda^t\Lambda$,
it is also an algebraic integer and hence an integer.
\end{proof}
An immediate consequence of Theorem~\ref{thm:spectral-intro}
is that the existence of a two-sided Pimsner--Popa basis
for the Markov expectation is preserved under iteration
of the basic construction.

\begin{corollary}\label{thm:markov}
Let $\mathcal{B}\subseteq \mathcal{A}$ be a connected inclusion of
finite-dimensional $C^*$-algebras equipped with its Markov
trace $\varphi$, and let
\[
\mathcal{B}=\mathcal{A}_{-1}\subseteq \mathcal{A}=\mathcal{A}_0\subseteq \mathcal{A}_1\subseteq \mathcal{A}_2
\subseteq\cdots
\]
be the associated Jones tower. If the Markov expectation
$E\colon \mathcal{A}\to \mathcal{B}$ admits a two-sided Pimsner--Popa basis,
then the following assertions hold.
\begin{enumerate}
\item The Markov trace on each $\mathcal{A}_k$, $k\geq -1$, is the
normalized regular representation trace of $\mathcal{A}_k$.
\item For every $k\geq0$, the Markov expectation
$E_k\colon \mathcal{A}_k\to \mathcal{A}_{k-1}$ admits a two-sided
Pimsner--Popa basis.
\end{enumerate}
\end{corollary}

\begin{proof}
By Theorem~\ref{thm:finite-intro}, the trace vector of
$\varphi|_{\mathcal{B}}$ is $s=m/\dim_{\C}\mathcal{B}$. Hence, by
\eqref{eq:markov} and Theorem~\ref{thm:spectral-intro},
\[
p=\frac{1}{\beta}\Lambda s
 =\frac{\Lambda m}{\beta\dim_{\C}\mathcal{B}}
 =\frac{n}{\dim_{\C}\mathcal{A}}.
\]
Thus $\varphi$ is the normalized regular representation
trace of $\mathcal{A}$. Applying Theorem~\ref{thm:finite-intro}
to the inclusion $\mathcal{A}\subseteq \mathcal{A}_1$, we conclude that
the Markov expectation $E_1\colon \mathcal{A}_1\to \mathcal{A}$ admits a
two-sided Pimsner--Popa basis.

Since the inclusion matrix of the basic construction is
the transpose of the original inclusion matrix,
connectedness is preserved at each stage of the Jones
tower. Repeating the preceding argument proves both
assertions by induction.
\end{proof}

Theorems~\ref{cor:jones} and~\ref{thm:finite-intro}
characterize the existence of a two-sided Pimsner--Popa
basis in terms of minimality of certain conditional
expectations. For subfactors, minimality of the
trace-preserving conditional expectation is necessary
and sufficient. The following example shows that, unlike the subfactor case,
minimality of the trace-preserving conditional expectation
alone does not ensure the existence of a two-sided
Pimsner--Popa basis, even for a connected inclusion.

\begin{example}\label{ex:compression}
Consider the block diagonal inclusion
\[
\mathcal{B}=\C\oplus M_2(\C)\subseteq \mathcal{A}=M_3(\C),
\]
where $\mathcal{A}$ is equipped with its normalized trace $\varphi$.
Put $p=e_{11}$ and $q=1-p$. Since $p,q\in Z(\mathcal{B})$,
bimodularity implies that
\[
E(x)=pxp+qxq,\qquad x\in \mathcal{A},
\]
is the unique conditional expectation onto $\mathcal{B}$ and is
therefore minimal. However,
\[
\varphi|_{\mathcal{B}}=\frac13\Tr_1+\frac13\Tr_2
\ne \frac15\Tr_1+\frac25\Tr_2=\tau_{\mathrm{reg}}.
\]
Consequently, by Theorem~\ref{thm:finite-intro}, $E$
admits no two-sided Pimsner--Popa basis.

Alternatively, the family $X=\{e_{i1},e_{i2}:1\leq i\leq3\}$
is readily seen to be a right basis for $E$, with
\[
I_E=2\,1,\qquad Q_X=3(e_{11}+e_{22}).
\]
Since $\mathcal{B}'\cap \mathcal{A}=\C p\oplus\C q$, we obtain
\[
K_E=E_{\mathcal{B}'\cap \mathcal{A}}(Q_X)=3p+\frac32q\ne I_E,
\]
which gives the same conclusion by Theorem~\ref{thm:index}.
\end{example}

\section{Extremality and the answer to Jones's question}\label{sec:factor}
Let $N\subseteq M$ be an inclusion of $\mathrm{II}_1$ factors of finite index
$d=[M:N]$. Write $e=e_N$ and $M_1=\langle M,e\rangle$. The normalized traces are
$\tau$ and $\tau_1$. For a right basis $X=(x_i)$ set $K=K_{E_N}$. Applying $dE_M$ to
$\sum_i x_i e x_i^*=1$ gives $I_{E_N}=d1$, since $E_M(xey)=d^{-1}xy$. Thus $h=K/d$.
On $N'\cap M$ the second normalized trace is $\sigma(a)=\tau_1(\theta(a))$, where
$\theta(a)=Ja^*J$ is right multiplication by $a$. Extremality means that $\sigma=\tau$
there. The following proposition is a reformulation of classical
results of Pimsner and Popa \cite{PP} and Hiai \cite{Hiai}
on extremality and minimal index. Our approach is somewhat
different, in that it expresses both the minimal expectation
and the minimal index directly in terms of an arbitrary right
Pimsner--Popa basis.

\pdfbookmark[2]{Extremality and the minimal index}{node.prop:min}
\begin{proposition}\label{prop:min}
The density of $\sigma$ with respect to $\tau$ is $h$. If $E_0$ denotes the minimal
expectation, then
\begin{equation}\label{eq:basis-minimal-expectation}
 E_0(x)=\frac{E_N(K^{1/4}xK^{1/4})}{\tau(K^{1/2})},
 \qquad [M:N]_0=\Ind(E_0)=\tau(K^{1/2})^2 .
\end{equation}
In particular the following conditions are equivalent.
\[
 N\subseteq M\ \text{is extremal},\qquad h=1,\qquad E_N=E_0,\qquad [M:N]_0=d.
\]
\end{proposition}
\begin{proof}
Let $a\in N'\cap M$. On $L^2(N)$, right multiplication by $a$
agrees with left multiplication by $a$. Thus $\theta(a)e=ae$.
Since $\theta(a)\in M'\cap M_1$, bimodularity implies that
$E_M(\theta(a))\in Z(M)=\C1$. Taking traces identifies this scalar
as $\sigma(a)$. Now use the right basis identity to write
\[
 \theta(a)=\theta(a)\sum_i x_i e x_i^*
           =\sum_i x_i\theta(a)e x_i^*
           =\sum_i x_i a e x_i^*.
\]
Applying $dE_M$ and then using \eqref{eq:dual} yields
\begin{equation}\label{eq:entropy-transfer}
 \Phi(a)=\sum_i x_i a x_i^*=d\sigma(a)1,\qquad
 \tau(Ka)=d\sigma(a).
\end{equation}
Hence $\tau(h)=1$ and $h$ is positive, invertible and central in $N'\cap M$, as both
traces are faithful on this finite-dimensional algebra.

For completeness we derive the minimal-index formula of Hiai \cite[Theorem~2]{Hiai} in
these coordinates. Every faithful normal expectation onto $N$ is uniquely of the form
\[
 F_b(x)=E_N(b^{1/2}xb^{1/2}),\qquad b\in N'\cap M,\quad b>0\ \text{invertible},\quad\tau(b)=1 .
\]
Indeed, given a faithful normal expectation $F$, let
$b\in L^1(M,\tau)_+$ be the density of the normal state $\tau\circ F$.
For $u\in\U(N)$ and $x\in M$ we have
\[
 \tau(u^*bu x)=\tau(F(uxu^*))=\tau(uF(x)u^*)=\tau(bx).
\]
Uniqueness of the density implies $u^*bu=b$, so all spectral projections
of $b$ lie in $N'\cap M$. This algebra is finite dimensional. Thus $b$
has finite spectrum and is bounded, and faithfulness excludes a
nonzero kernel. For $n\in N$ we obtain
\[
 \tau(nF(x))=\tau(F(nx))=\tau(bnx)
            =\tau(n b^{1/2}x b^{1/2})=\tau(nF_b(x)).
\]
The trace pairing on $N$ gives $F=F_b$. Conversely, for such a $b$
the map $F_b$ is normal, faithful, completely positive and $N$-bimodular.
It fixes $N$ since $E_N(b)=\tau(b)1$. Its composition with $\tau$ has
density $b$, which also proves uniqueness.

The family $(v_i)$ with $v_i=x_i b^{-1/2}$ is a right basis for $F_b$, since
\[
 \sum_i v_iF_b(v_i^*x)
  =\Big(\sum_i x_i E_N(x_i^*x b^{1/2})\Big)b^{-1/2}=x.
\]
For an expectation admitting a finite basis, the equality of its
subfactor index and its Watatani index follows by evaluating the
dual operator-valued weight at $1$
\cite[Proposition~2.1.28 and its proof]{Burns}.
It follows from \eqref{eq:entropy-transfer}
that
\[
 \Ind(F_b)1=\sum_i x_i b^{-1}x_i^*=\tau(K b^{-1})1 .
\]
In $L^2(N'\cap M,\tau)$ apply Cauchy--Schwarz to $K^{1/2}b^{-1/2}$ and $b^{1/2}$. This
gives
\[
 \tau(K^{1/2})^2\leq\tau(Kb^{-1})\tau(b)=\tau(Kb^{-1}).
\]
Equality holds precisely when $K^{1/2}b^{-1/2}$ is a scalar
multiple of $b^{1/2}$. Multiplication on the right by $b^{1/2}$
and the normalization $\tau(b)=1$ then give
$b=K^{1/2}/\tau(K^{1/2})$. Substitution in $F_b$ proves
\eqref{eq:basis-minimal-expectation}. Finally,
\[
 [M:N]_0=\tau(K^{1/2})^2\leq\tau(K)=d .
\]
Equality in this last Cauchy--Schwarz inequality holds exactly when
$K^{1/2}$ is scalar, or equivalently $K=d1$. This is precisely when
the minimizing density is $1$. By \eqref{eq:entropy-transfer} it is
also precisely when $\sigma=\tau$ on $N'\cap M$.
\end{proof}

Let $z_1,\ldots,z_r$ be the minimal central projections
of $N'\cap M$. Since $K$ is central in $N'\cap M$,
Proposition~\ref{prop:min} gives
\[
 K=d\sum_{j=1}^r\frac{\sigma(z_j)}{\tau(z_j)}z_j,
 \qquad
 [M:N]_0=d\left(\sum_{j=1}^r
 \sqrt{\tau(z_j)\sigma(z_j)}\right)^2.
\]
Thus $K$ measures the discrepancy between the two
canonical traces on $N'\cap M$.

We now turn to the second relative commutant.
Let $E_{N'\cap M_1}$ denote the $\tau_1$-preserving
conditional expectation onto $N'\cap M_1$.
Since $\trr=d\tau_1$, Lemma~\ref{lem:pairing} yields
\begin{equation}\label{eq:tracepair}
 d\tau_1(pR(Y))
 =\sum_i\|p\widehat{y_i}\|_2^2
 =d\tau_1(\bar pL(Y))
\end{equation}
for every finite family $Y=(y_i)$ in $M$ and every
projection $p\in N'\cap M_1$.

The following corollary recovers a classical
characterization of extremality
(see \cite[Proposition~2.3.12]{Burns}, for instance) and identifies
the corresponding Radon--Nikodym derivative explicitly
in terms of a right Pimsner--Popa basis.\begin{corollary}\label{lem:ext}
For $T\in N'\cap M_1$ one has
\begin{equation}\label{eq:dsub}
       \tau_1(\theta(T))=\tau_1\big(h\,\theta(h^{-1})T\big).
\end{equation}
In particular extremality is equivalent to invariance of $\tau_1$ under $\theta$ on
$N'\cap M_1$.
\end{corollary}
\begin{proof}
Formula~\eqref{eq:dsub} follows from Proposition~\ref{prop:density}
since $\trr=d\tau_1$. Its restriction to $N'\cap M$ shows that
invariance implies extremality.

We give a direct argument for the implication needed in Jones's question.
Suppose $\sigma=\tau$ and let $X$ be any right basis. For a projection
$p\in N'\cap M_1$, the operator $S=\sum_i x_i p x_i^*$ belongs to
$M'\cap M_1$ by Lemma~\ref{lem:transfer}. Hence $S=\theta(a)$ for
some $a\in N'\cap M$. Since $\theta(a)e=ae$, we have
\[
 d\tau_1(pL(X))=d\tau_1(eS)=\tau(a)=\sigma(a)=\tau_1(S).
\]
On the other hand $E_M(p)\in N'\cap M$ and $K=d1$ by
Proposition~\ref{prop:min}. Therefore
\[
 \tau_1(S)=\tau\Big(E_M(p)\sum_i x_i^*x_i\Big)
          =\tau(E_M(p)K)=d\tau_1(p).
\]
Thus $\tau_1(pL(X))=\tau_1(p)$ for every projection $p\in N'\cap M_1$,
which is precisely $E_{N'\cap M_1}(L(X))=1$. The trace pairing
\eqref{eq:tracepair} now gives $\tau_1(\bar p)=\tau_1(p)$.
Projections span $N'\cap M_1$, proving invariance.
\end{proof}

We now explain how the preceding trace identities can be
used to obtain approximate two-sided bases.

Let $f\in N'\cap M_1$ be a projection. Recall that
$\trr=d\tau_1$ and $\trl(p)=d\tau_1(\bar p)$ for every
projection $p\in N'\cap M_1$. Thus the two module traces
coincide on $f(N'\cap M_1)f$ precisely when
\begin{equation}\label{eq:balance}
 \tau_1(p)=\tau_1(\bar p)
 \qquad\text{for every projection }p\in N'\cap M_1
 \text{ with }p\leq f.
\end{equation}

Suppose that $X=(x_i)$ is a right Pimsner--Popa system
with support $f$. By \eqref{eq:fixed}, we have
\begin{equation}\label{eq:expectD}
 E_{N'\cap M_1}(L(X))=\Delta\bar f.
\end{equation}
In particular, the conditional expectation of $L(X)$
depends only on the support of the system. Under
\eqref{eq:balance}, we have $\Delta f=f$ and hence
$\Delta\bar f=\bar f$, since
$\theta(\Delta)=\Delta^{-1}$. Consequently,
\[
 E_{N'\cap M_1}(L(X))=\bar f.
\]
By Corollary~\ref{lem:ext}, this identity holds for
every projection $f\in N'\cap M_1$ whenever the
inclusion is extremal.

The following elementary observation is crucial.
Right multiplication of the elements of $X$ by a
unitary in $N$ leaves the first reconstruction operator
unchanged and conjugates the second. Indeed, for
$u\in\U(N)$, writing $Xu^*=(x_i u^*)_i$ and using
the fact that $e$ commutes with $N$, we obtain
\begin{equation}\label{eq:right-action}
 R(Xu^*)=R(X),\qquad L(Xu^*)=uL(X)u^*.
\end{equation}
More generally, consider a finite average
\[
 \mathcal{T}(T)=\sum_{j=1}^m\alpha_j u_jTu_j^*,
 \qquad u_j\in\U(N),\quad \alpha_j\geq0,\quad
 \sum_{j=1}^m\alpha_j=1.
\]
For the family
\[
 Y=\big(\sqrt{\alpha_j}\,x_i u_j^*\big)_{i,j},
\]
it follows from \eqref{eq:right-action} that
\begin{equation}\label{eq:average-pair}
 R(Y)=R(X),\qquad L(Y)=\mathcal{T}(L(X)).
\end{equation}

Thus every finite convex combination of the
$N$-unitary conjugates of $L(X)$ can be realized as
the second reconstruction operator of a right
Pimsner--Popa system with the same support.
Together with Popa's relative Dixmier theorem, this
observation leads to the following characterization
of extremality.

\Needspace{7\baselineskip}
\pdfbookmark[2]{Approximate two-sided bases}{node.cor:approx}
\begin{theorem}[Approximate two-sided bases]\label{cor:approx}
The inclusion $N\subseteq M$ is extremal if and only if for each
$\varepsilon>0$ there is a finite family $Y=(y_i)$ in $M$ such that
\begin{equation}\label{eq:approx}
         \sum_i y_i e y_i^*=1,\qquad
         \left\|\sum_i y_i^*e y_i-1\right\|<\varepsilon .
\end{equation}
When the inclusion is extremal, such families can be obtained from any
right basis by \eqref{eq:average-pair}.
\end{theorem}
\begin{proof}
Suppose the inclusion is extremal and let $X$ be a right basis.
Equation~\eqref{eq:expectD} gives $E_{N'\cap M_1}(L(X))=1$. Since
$[M_1:N]=d^2$, Popa's relative
Dixmier theorem \cite{Popa} implies that the norm-closed convex hull
of the $N$-unitary conjugates of $L(X)$ meets $N'\cap M_1$. For $b\in N'\cap M_1$
and $u\in\U(N)$,
\[
           \tau_1(buL(X)u^*)=\tau_1(bL(X)).
\]
Thus $E_{N'\cap M_1}$ is constant on this closed convex hull.
The intersection is therefore $\{1\}$. Choose a finite average with
$\|\mathcal{T}(L(X))-1\|<\varepsilon$ and use \eqref{eq:average-pair}.

Conversely, let $p$ be any projection in $N'\cap M_1$. By \eqref{eq:tracepair},
a family satisfying \eqref{eq:approx} gives
\[
 |\tau_1(p)-\tau_1(\bar p)|
 =|\tau_1(\bar p(L(Y)-1))|\leq\varepsilon\tau_1(\bar p).
\]
Letting $\varepsilon$ tend to zero and applying Corollary~\ref{lem:ext}
proves extremality.
\end{proof}

\begin{remark}\label{rem:averaging}
The averaging argument in the proof of
Theorem~\ref{cor:approx} applies more generally to
any self-adjoint element of $M_1$. More precisely,
given $T=T^*\in M_1$ and $\varepsilon>0$, there exists
a finite convex combination $\mathcal{T}$ of conjugations
by unitaries in $N$ such that
\[
 \big\|\mathcal{T}(T)-E_{N'\cap M_1}(T)\big\|
 <\varepsilon.
\]
We shall use this observation in the sequel.
\end{remark}

Theorem~\ref{cor:approx} shows that, for an extremal
inclusion, the left reconstruction operator of a
right Pimsner--Popa basis can be made arbitrarily
close to the identity. The passage from approximate
to exact two-sidedness requires a further ingredient:
the ability to modify one reconstruction operator
without altering the other. To formulate this
precisely, we introduce the following terminology.

\begin{definition}
A pair $(P,Q)\in (M_1)_+\times(M_1)_+$ is said to be
\emph{realizable} if there exists a finite family
$X=(x_i)$ in $M$ such that
\[
 P=R(X),\qquad Q=L(X).
\]
\end{definition}

Observe that the realizable pairs form a convex cone
invariant under interchange of the coordinates.
Indeed, if $X$ and $Y$ realize $(P,Q)$ and $(P',Q')$,
respectively, then, for $\alpha,\beta\geq 0$, the
concatenation of $\sqrt{\alpha}\,X$ and $\sqrt{\beta}\,Y$
realizes
\[
 \alpha(P,Q)+\beta(P',Q').
\]
Moreover, if $X=(x_i)$ realizes $(P,Q)$, then
$X^*=(x_i^*)$ realizes $(Q,P)$.

The passage from approximate to exact two-sidedness
rests on the possibility of perturbing one reconstruction
operator while keeping the other fixed. More precisely,
given a projection $f\in N'\cap M_1$, we shall show that
all sufficiently small self-adjoint perturbations of $f$
with vanishing conditional expectation onto $N'\cap M_1$
can be realized as right reconstruction operators with
a common left reconstruction operator. The independence
of the latter from the perturbation will be crucial in
the subsequent averaging argument.

For a projection $f\in N'\cap M_1$, write
\[
 M_f=\{x\in M:f\widehat{x}=\widehat{x}\}.
\]

\begin{lemma}\label{lem:local}
There exists a constant $\rho_0>0$, depending only on
the Jones index $[M:N]$, such that for every projection
$f\in N'\cap M_1$ there is a positive operator
$D_f\in\bar f M_1\bar f$ with the following property.
For every self-adjoint $H\in fM_1f$ satisfying
\[
 E_{N'\cap M_1}(H)=0
 \qquad\text{and}\qquad
 \|H\|\leq\rho_0,
\]
there exists a finite family $Z$ in $M_f$ such that
\[
 R(Z)=f+H
 \qquad\text{and}\qquad
 L(Z)=D_f.
\]
\end{lemma}

The point is that $D_f$ is independent of $H$. We can therefore average
$D_f$ first and use the resulting error to choose $H$.

To prove Lemma~\ref{lem:local} we shall decompose $H$ into a
bounded number of differences of positive operators and their unitary
conjugates. The averaging property used in the proof of
Theorem~\ref{cor:approx} does not by itself provide
control over the number of unitaries involved.
For the decomposition argument below, it is essential
that this number be independent of the element being
averaged and remain uniformly bounded upon passage
to corners. We therefore establish the following
quantitative version of the averaging property.

\Needspace{12\baselineskip}
\begin{lemma}[Uniform averaging]\label{lem:uniform-average}
Let $P$ be a $\mathrm{II}_1$ factor contained unitally in a finite von Neumann algebra
$L$ with faithful normal tracial state $\tau$. Let the conditional expectations
preserve $\tau$ and suppose that $z\leq\lambda E_P(z)$ for every $z\in L_+$. If
$T=T^*\in L$ and $E_{P'\cap L}(T)=0$, then for $0<\varepsilon\leq1$ there
exist $u_1,\ldots,u_m\in\U(P)$ with
\begin{equation}\label{eq:uniform-average}
 \left\|\frac1m\sum_{j=1}^m u_jTu_j^*\right\|
 \leq\varepsilon\|T\|,\qquad
 m=2k^3,\quad k=\left\lceil\frac{2\lambda}{\varepsilon^2}\right\rceil .
\end{equation}
\end{lemma}
\begin{proof}
We may assume that $\|T\|=1$. The argument consists of
two successive averaging procedures. The first reduces
the $L^2$-norm, while the second uses the index inequality
and comparison of projections in $P$ to obtain the required
operator norm estimate.

Let $\mathcal K$ denote the closed convex hull in
$L^2(L,\tau)$ of
\[
 \{uTu^*:u\in\U(P)\}.
\]
The unique element of least norm in $\mathcal K$ is
invariant under conjugation by every unitary in $P$.
Since the operator norm unit ball of $L$ is closed in
$L^2(L,\tau)$, this element belongs to $P'\cap L$.
On the other hand, $E_{P'\cap L}$ vanishes on every
unitary conjugate of $T$ by an element of $\U(P)$ and
hence, by $L^2$-continuity, on $\mathcal K$.
It follows that $0\in\mathcal K$.

We first construct an average with small $L^2$-norm.
Put $S_0=0$ and suppose that $T_1,\ldots,T_j$ have
been chosen from the unitary orbit of $T$ under $\U(P)$.
Writing $S_j=\sum_{i=1}^j T_i$, we have
\[
 \inf_{u\in\U(P)}
 \operatorname{Re}\langle S_j,uTu^*\rangle_2
 \leq 0,
\]
since $0\in\mathcal K$. We may therefore choose a
further conjugate $T_{j+1}$ such that
\[
 \operatorname{Re}\langle S_j,T_{j+1}\rangle_2
 \leq \frac12.
\]
As $\|T_{j+1}\|_2\leq 1$, it follows that
\begin{align*}
 \|S_{j+1}\|_2^2
 &=\|S_j\|_2^2+\|T_{j+1}\|_2^2
   +2\operatorname{Re}\langle S_j,T_{j+1}\rangle_2\\
 &\leq \|S_j\|_2^2+2.
\end{align*}
Thus $\|S_j\|_2^2\leq 2j$ for every $j\geq 1$.
In particular, the self-adjoint contraction
\[
 Y=\frac{1}{2k^2}S_{2k^2}
\]
satisfies $\|Y\|_2^2\leq k^{-2}$.

We next pass to the operator norm. Set $a=E_P(Y^2)$
and $p=1_{(1/k,1]}(a)$. Then $a$ is a positive
contraction in $P$ with $Y^2\leq\lambda a$ and
$\tau(a)=\|Y\|_2^2\leq k^{-2}$. By spectral calculus,
\[
 \frac1k p\leq a\leq\frac1k 1+p,
 \qquad \tau(p)\leq k\tau(a)\leq\frac1k.
\]
Since $P$ is a $\mathrm{II}_1$ factor, there exist
unitaries $v_1,\ldots,v_k\in\U(P)$ such that the
projections $v_jpv_j^*$ are mutually orthogonal.
Consequently,
\[
 \frac1k\sum_{j=1}^k v_jav_j^*
 \leq\frac1k 1+\frac1k\sum_{j=1}^k v_jpv_j^*
 \leq\frac2k 1.
\]
Put $Z=k^{-1}\sum_{j=1}^k v_jYv_j^*$. By the Kadison--Schwarz inequality for the averaging
map and the preceding estimates, we obtain
\[
 Z^2\leq \frac1k\sum_{j=1}^k v_jY^2v_j^*
 \leq \frac{\lambda}{k}\sum_{j=1}^k v_jav_j^*
 \leq \frac{2\lambda}{k}1
 \leq \varepsilon^2 1.
\]
where the last inequality follows from the choice of
$k$. Hence $\|Z\|\leq\varepsilon$.

Finally, writing $T_i=w_iTw_i^*$ with $w_i\in\U(P)$,
we have
\[
 Z=\frac{1}{2k^3}
   \sum_{j=1}^k\sum_{i=1}^{2k^2}
   (v_jw_i)T(v_jw_i)^*.
\]
This gives the desired average of $2k^3$ unitary
conjugates of $T$ with equal weights.
\end{proof}

For the inclusion $N\subseteq M_1$, we may take
$\lambda=d^2$ in the preceding lemma. Indeed, since
$[M_1:M]=[M:N]=d$, successive applications of the
Pimsner--Popa inequality give
\begin{equation}\label{eq:double-index}
 z\leq dE_M(z)\leq d^2 E_N(E_M(z))
 \qquad(z\in(M_1)_+).
\end{equation}

\medskip

We now use the successive compression argument of Huang
\cite[Section~3]{Huang}, keeping track of the number of differences
and the norms of their coefficients.

\Needspace{7\baselineskip}
\pdfbookmark[2]{Lemma \getrefnumber{lem:difference} and its proof}{node.lem:difference}
\begin{lemma}[Finite decomposition]\label{lem:difference}
There is an integer $\ell$, depending only on $d$, such that for
every projection $f\in N'\cap M_1$ and every $H=H^*\in fM_1f$ with
$E_{N'\cap M_1}(H)=0$ one has
\[
 H=\sum_{j=1}^{\ell}(A_j-u_jA_ju_j^*),\qquad
 u_j\in\U(N),\quad 0\leq A_j\leq4\|H\|f .
\]
\end{lemma}
\begin{proof}
We first check that the averaging estimate applies uniformly
to the corners used in the construction.
Let $p\in N$ be a projection of trace $2^{-j}$, with $j\geq0$. The expectation for
$pNp\subseteq pM_1p$ with normalized corner trace is the restriction of $E_N\circ E_M$
to the corner. Thus \eqref{eq:double-index} holds there with the same constant $d^2$.
Moreover
\begin{equation}\label{eq:corners}
                      (pNp)'\cap pM_1p=p(N'\cap M_1) .
\end{equation}
Choose matrix units $(e_{ab})_{a,b=1}^{2^j}$ in $N$ with $e_{11}=p$. For $z$ in the
left side, $\widetilde z=\sum_a e_{a1}z e_{1a}$ commutes with every $e_{a1}x e_{1b}$,
$x\in pNp$. These span $N$, so $\widetilde z\in N'\cap M_1$ and $p\widetilde z=z$. The other
inclusion is immediate. If $T=pTp$ and $E_{N'\cap M_1}(T)=0$, then
$\tau_1(z^*T)=\tau_1(\widetilde z^*T)=0$. This proves the vanishing of the corner
expectation as well.

In every such corner, the estimate \eqref{eq:uniform-average} with parameter
$1/2$ uses the same
number $m_0$ of unitaries. Set
\begin{equation}\label{eq:l}
 k_0=\lceil8d^2\rceil,\qquad m_0=2k_0^3,\qquad \ell=2m_0+8 .
\end{equation}

We first treat $f=1$. Write $\partial_u(A)=A-uAu^*$ for $u\in\U(N)$ and
$A=A^*\in M_1$. Each such difference has zero expectation onto $N'\cap M_1$. We shall
repeatedly use the identity
\begin{equation}\label{eq:pinch}
      Y-qYq-rYr=\partial_{q-r+1-p}(Y/2)
\end{equation}
for $Y=pYp$ and an orthogonal decomposition $p=q+r$ in $N$.

Choose mutually orthogonal projections $p_n\in N$ with $\tau(p_n)=2^{-n}$ for
$n\geq1$. They sum strongly to $1$. Choose $v\in\U(N)$ interchanging $p_1$ and
$1-p_1$, and put
\[
 H_1=p_1Hp_1+v(1-p_1)H(1-p_1)v^*.
\]
Equation~\eqref{eq:pinch} gives
\[
 H-H_1=\partial_{2p_1-1}(H/2)+\partial_v\big((1-p_1)H(1-p_1)\big).
\]
In particular $H_1=p_1H_1p_1$, $E_{N'\cap M_1}(H_1)=0$ and $\|H_1\|\leq2\|H\|$.

Suppose $H_n=p_n H_n p_n$ is self-adjoint and $E_{N'\cap M_1}(H_n)=0$. By
\eqref{eq:corners} and \eqref{eq:uniform-average} applied inside $p_nM_1p_n$, there are
unitaries $u_1,\ldots,u_{m_0}$ in $p_nNp_n$, extended by $1-p_n$, such that
\[
 Y_n=\frac1{m_0}\sum_j u_j H_n u_j^*,\qquad
 \|Y_n\|\leq\tfrac12\|H_n\|.
\]
Decompose $p_n=q+r$ into projections of equal trace. Each has the trace of $p_{n+1}$.
Choose $v,w\in\U(N)$ interchanging $q$ and $p_{n+1}$, and $r$ and $p_{n+1}$,
respectively, and acting identically off $p_n+p_{n+1}$. Set
\[
 H_{n+1}=v qY_n q v^*+w rY_n r w^* .
\]
Then $H_{n+1}$ is supported on $p_{n+1}$ and $\|H_{n+1}\|\leq2\|Y_n\|\leq\|H_n\|$. We
have the decomposition
\begin{align*}
 H_n-H_{n+1}
 &=\sum_{j=1}^{m_0}\partial_{u_j}(H_n/m_0)
      +\partial_{q-r+1-p_n}(Y_n/2)\\
 &\quad+\partial_v(qY_nq)+\partial_w(rY_nr).
\end{align*}
It follows in particular that $E_{N'\cap M_1}(H_{n+1})=0$.

There are $m_0+3$ terms at each step. Their coefficients are supported on
$p_n+p_{n+1}$ and have norm at most $2\|H\|$. The corresponding unitaries act
identically on the complement. The uniform bound on the number of terms
allows us to combine infinitely many steps into finitely many differences.

Indeed, write $s_n=p_n+p_{n+1}$ and denote the $j$th term at step $n$
by $\partial_{u_{n,j}}(B_{n,j})$. Fix a parity and let $I$ be the set
of positive integers of that parity. The $s_n$ for $n\in I$ are pairwise
orthogonal. For each $j$ put
\[
 s_I=\sum_{n\in I}s_n,\qquad B_{I,j}=\sum_{n\in I}B_{n,j},\qquad
 U_{I,j}=1-s_I+\sum_{n\in I}s_nu_{n,j}s_n .
\]
These sums converge strongly. In fact, the coefficients are uniformly
bounded and supported on orthogonal summands, and each $u_{n,j}$ commutes
with $s_n$. Thus $U_{I,j}$ is a unitary in $N$, $B_{I,j}$ is self-adjoint
with $\|B_{I,j}\|\leq2\|H\|$, and
\[
 \partial_{U_{I,j}}(B_{I,j})
 =\sum_{n\in I}\partial_{u_{n,j}}(B_{n,j}).
\]

Summing over the two parities and the $m_0+3$ positions gives
$2(m_0+3)$ differences. The sequence $H_n$ tends strongly to zero, as
$\|H_n\xi\|\leq2\|H\|\|p_n\xi\|$.
Telescoping therefore writes
\[
 H=(H-H_1)+\sum_{n\geq1}(H_n-H_{n+1})
\]
as $2+2(m_0+3)=\ell$ differences. Adding $2\|H\|1$ to every coefficient preserves each
difference and puts its coefficient between $0$ and $4\|H\|1$.

Finally, for $H=fHf$ compress the decomposition just obtained by $f$.
Since $f\in N'$, we have
$f\partial_u(A)f=\partial_u(fAf)$ for every $u\in\U(N)$.
The compressed coefficients satisfy $0\leq fA_jf\leq4\|H\|f$.
\end{proof}

We next show how to change the first reconstruction operator by a
single difference of the kind obtained in Lemma~\ref{lem:difference}.
The second reconstruction operator is invariant under the following
matrix action.

If $X$ is a column
of length $n$ and $U=(u_{ij})\in\U(M_n(N))$, then
\begin{equation}\label{eq:actions}
                       L(UX)=L(X).
\end{equation}
In fact the coefficient between $x_j^*$ and $x_k$ in the expanded sum
is $\sum_i u_{ij}^*e u_{ik}=\delta_{jk}e$. We use this identity to perturb $R(X)$.

Choose a right basis $W=(w_i)$ for $M/N$ of length $r=\lceil d\rceil$ by
\cite[Proposition~1.3]{PP}, taking adjoints if necessary. For $T\in M_1$ and $x\in M$
write $T[x]e=Txe$. This defines $T[x]\in M$ uniquely since $M_1e=Me$ and $xe=0$
implies $x=0$. We have
\begin{equation}\label{eq:pull}
 T[x]=d E_M(Txe),\qquad
 \|T[x]\|\leq\sqrt d\,\|T\|\|xe\|,\qquad R(T[W])=TT^* .
\end{equation}
Indeed $\|y\|^2\leq d\|E_N(y^*y)\|=d\|ye\|^2$ by the index inequality.
For the last identity, sum $T[w_i]eT[w_i]^*=Tw_i e w_i^*T^*$ over $i$. Here
$T[W]$ denotes entrywise
application. Each $\|w_i e\|\leq1$. For a bimodule projection $f$ the system
$f[W]$ has support $f$, as in
\cite[Proposition~2.8]{BG20}.

\proofmark{Lemma}{lem:local}
\begin{proof}[Proof of Lemma~\ref{lem:local}]
With $\ell$ as in Lemma~\ref{lem:difference}, set
\begin{equation}\label{eq:radius}
 b=rd,\qquad n=3r,\qquad c=b^{-3},\qquad
 \rho_0=\frac{c}{4\ell n^2}.
\end{equation}

For $f=0$ take $D_f=0$ and the empty family. Assume $f\ne0$.
We shall choose a right system that also generates $M_f$ on the
left. This will allow us to prescribe a block of entries by a matrix
over $N$, and then to vary the contribution of that block to $R$
while keeping $L$ fixed.

Let $V=(\bar f[W])^*$, with adjoints taken entrywise.
By \eqref{eq:pull}, $R(V^*)=\bar f$, so $L(V)=\bar f$.
As $\widehat{v_j^*}=\bar f\widehat{w_j}$, each $v_j$ belongs to
$M_f$. If $y\in M_f$, then $\widehat{y^*}\in\bar f L^2(M)$.
Applying $R(V^*)$ to $\widehat{y^*}$ gives
$y^*=\sum_j v_j^* E_N(v_j y^*)$. Taking adjoints, we obtain
\begin{equation}\label{eq:leftgenerators}
                y=\sum_j E_N(yv_j^*)v_j\qquad(y\in M_f).
\end{equation}
Each $\|v_j\|\leq\sqrt d$ by \eqref{eq:pull}. Also
$f v_j e=v_j e$, since $f$ commutes with the right action of $N$
and fixes $\widehat{v_j}$. Thus $R(V)$ is supported on $f$ and
$\|R(V)\|\leq rd=b$. In particular $f-b^{-1}R(V)$ is positive.
Define
\[
 X=\begin{pmatrix}
       b^{-1/2}V\\ (f-b^{-1}R(V))^{1/2}[W]\\ 0_r
    \end{pmatrix},\qquad D_f=L(X).
\]
The last block consists of $r$ zero entries reserved for the
unitary dilation below. By \eqref{eq:pull},
\[
 R(X)=b^{-1}R(V)+\big(f-b^{-1}R(V)\big)=f.
\]
All entries of $X$ lie in $M_f$, and each has norm at most $\sqrt d$,
since $0\leq f-b^{-1}R(V)\leq f$. Applying the preceding support
argument to the adjoint entries gives $0\leq D_f\leq 2b\bar f$.
In particular $D_f$ has been fixed before any perturbation is chosen.

For any $0\leq T\leq cf$ put $Y=T^{1/2}[W]$. Then $R(Y)=T$, $y_i\in M_f$, and
$\|y_i\|\leq\sqrt{d\|T\|}$. The matrix
\[
                B=\big[\sqrt b\,E_N(y_i v_j^*)\big]_{i,j=1}^r
\]
satisfies $B(b^{-1/2}V)=Y$ by \eqref{eq:leftgenerators}. Its norm satisfies
\[
 \|B\|\leq r\max_{i,j}\|B_{ij}\|
        \leq r\sqrt b\,d\sqrt{\|T\|}
        = b^{3/2}\sqrt{\|T\|}\leq1 .
\]
Consequently the unitary
\[
 U=\begin{pmatrix}
 B&0&(1-BB^*)^{1/2}\\
 0&1&0\\
 (1-B^*B)^{1/2}&0&-B^*
 \end{pmatrix}\in M_n(N)
\]
has the property that the first $r$ entries of $UX$ are $Y$. Unitarity follows by
multiplication using $B(1-B^*B)^{1/2}=(1-BB^*)^{1/2}B$, first for polynomials and then
by continuity.

A matrix unitary preserves $L$ and may change $R$. Let $S$ and $C$ be the scalar shift
and clock on $\C^n$, given by $S e_j=e_{j+1}$ and $C e_j=\exp(2\pi\mathrm i j/n)e_j$,
with subscripts modulo $n$. Put $V_{ab}=S^a C^b$ for $0\leq a,b<n$. For the matrix
$G=[x_i e x_j^*]$ one has
\begin{equation}\label{eq:weyl}
  \frac{1}{n^2}\sum_{a,b} V_{ab}G V_{ab}^*
        =\frac1n\,\operatorname{diag}(f,\ldots,f).
\end{equation}
Indeed the clock average annihilates the off-diagonal entries, and the shift average
replaces every diagonal entry by their mean. The right side commutes with $U$ because
$f\in N'$. Concatenate the $n^2$ columns $n^{-1}UV_{ab}X$. The resulting family has
$L=D_f$ by \eqref{eq:actions}. To compute $R$, write $\operatorname{Tr}_n$ for the sum
of the diagonal entries of an operator matrix. Equation~\eqref{eq:weyl} gives
\[
 \frac{1}{n^2}\sum_{a,b}\operatorname{Tr}_n(UV_{ab}G V_{ab}^*U^*)
   =\operatorname{Tr}_n\!\left(\frac1n\operatorname{diag}(f,\ldots,f)\right)=f.
\]
Here we used commutation with the averaged matrix, since the sum of diagonal entries
need not be cyclic for matrices over $M_1$.

The purpose of the preceding averaging is to retain a prescribed
subfamily while restoring the right reconstruction operator to $f$.
Indeed, in the column corresponding to $a=b=0$ we have $V_{00}=1$,
so that its first $r$ entries are precisely $Y/n$. Denote the family
of all remaining entries by $F$. Since $R(Y)=T$, we have
\[
 R(F)=f-n^{-2}T,\qquad L(F)=D_f-n^{-2}L(Y).
\]
We now replace $Y/n$ by $uY/n$, leaving $F$ unchanged. For
$u\in\U(N)$ the relation $u^*eu=e$ gives
\[
 R(uY)=uTu^*,\qquad L(uY)=L(Y).
\]
Thus the contribution of this subfamily to the left reconstruction
operator is unchanged, whereas its contribution to the right
reconstruction operator changes by $n^{-2}(uTu^*-T)$. We have
therefore realized the pair
\begin{equation}\label{eq:smallpair}
 \big(f+n^{-2}(uTu^*-T),\,D_f\big)
\end{equation}
by a family of $n^3$ elements of $M_f$. Here we have used the fact
that $M_f$ is invariant under left multiplication by $N$, since
$f\in N'$. The same $D_f=L(X)$ works for every $u\in\U(N)$ and
every $T$ with $0\leq T\leq cf$.

It remains to pass from these elementary perturbations to an arbitrary
$H$ as in the statement. Applying Lemma~\ref{lem:difference} to $-H$
gives
\[
 H=\sum_{j=1}^{\ell}(u_jA_ju_j^*-A_j),\qquad
 u_j\in\U(N),\quad 0\leq A_j\leq 4\|H\|f.
\]
We shall average $\ell$ pairs of the form \eqref{eq:smallpair}.
To compensate for the factor $n^{-2}$ in that formula and the
factor $\ell^{-1}$ in the average, put $T_j=\ell n^2A_j$. By
\eqref{eq:radius},
\[
 0\leq T_j\leq 4\ell n^2\|H\|f
 \leq 4\ell n^2\rho_0 f=cf.
\]
We may therefore use \eqref{eq:smallpair} with $T=T_j$ and $u=u_j$.
Let $Z_j$ be the resulting family. Concatenating the families
$\ell^{-1/2}Z_j$, $1\leq j\leq\ell$, gives a family $Z$ for which
\begin{align*}
 R(Z)
 &=f+\frac{1}{\ell n^2}\sum_{j=1}^{\ell}(u_jT_ju_j^*-T_j)\\
 &=f+\sum_{j=1}^{\ell}(u_jA_ju_j^*-A_j)=f+H,\\
 L(Z)&=\frac{1}{\ell}\sum_{j=1}^{\ell}D_f=D_f.
\end{align*}
The family $Z$ has $\ell n^3$ entries, all in $M_f$.
\end{proof}

We return to Jones's question. The essential point of
Lemma~\ref{lem:local} is that we may first average $D_f$, determine
the error in the left reconstruction, and only then prescribe the
opposite error in the right reconstruction.

\proofmark{Theorem}{cor:jones}
\begin{proof}[Proof of Theorem~\ref{cor:jones}]
Proposition~\ref{prop:min} gives the equivalence of \textup{(2)}
and \textup{(3)}. A two-sided basis satisfies \eqref{eq:approx}
for every $\varepsilon>0$, so \textup{(1)} implies \textup{(2)}
by Theorem~\ref{cor:approx}.

Suppose now that $N\subseteq M$ is extremal. Since the singleton
$(1)$ contributes $e$ to each reconstruction operator, it suffices
to find a finite family of self-adjoint elements of $\ker E_N$
with common support $f=1-e$. If $f=0$, the singleton itself is a
two-sided basis. Assume henceforth that $f\ne0$. Since $JeJ=e$ and
$e\widehat{x}=\widehat{E_N(x)}$, we have
\[
 \bar f=f,\qquad M_f=\ker E_N.
\]

Taking $H=0$ in Lemma~\ref{lem:local} gives a family realizing
$(f,D_f)$. By \eqref{eq:expectD} and extremality,
\[
 E_{N'\cap M_1}(D_f)=\Delta\bar f=f.
\]
The averaging argument following Theorem~\ref{cor:approx} therefore
gives unitaries $u_1,\ldots,u_m\in N$ and nonnegative scalars
$\alpha_1,\ldots,\alpha_m$ with $\sum_j\alpha_j=1$ such that
\[
 \mathcal{T}(D_f)=\sum_{j=1}^m\alpha_j u_jD_fu_j^*=f+T,
 \qquad \|T\|<\rho_0.
\]
Since $D_f\in fM_1f$ and each $u_j$ commutes with $f$, we have
$T=T^*\in fM_1f$. Moreover, for $a\in N'\cap M_1$ and $u\in\U(N)$,
traciality gives
\[
 \tau_1(auD_fu^*)=\tau_1(u^*auD_f)=\tau_1(aD_f).
\]
Thus $E_{N'\cap M_1}(\mathcal{T}(D_f))=E_{N'\cap M_1}(D_f)$,
and hence $E_{N'\cap M_1}(T)=0$.

We may now apply Lemma~\ref{lem:local} with $H=-T$. It gives a
finite family $Z=(z_i)$ in $M_f$ satisfying
\[
 R(Z)=f-T,\qquad L(Z)=D_f.
\]
Since the second operator is precisely the one averaged above, we
can use the same unitaries and coefficients. More explicitly, let
$Y=(y_k)$ be the concatenation of the families
$\sqrt{\alpha_j}Zu_j^*$, $1\leq j\leq m$. By \eqref{eq:right-action},
\begin{align*}
 R(Y)&=\sum_{j=1}^m\alpha_j R(Z)=f-T,\\
 L(Y)&=\sum_{j=1}^m\alpha_j u_jL(Z)u_j^*
      =\mathcal{T}(D_f)=f+T.
\end{align*}
In particular, $\tfrac12(R(Y)+L(Y))=f$.

To realize this mean by self-adjoint elements, write
\[
 a_k=\frac{y_k+y_k^*}{2},\qquad
 b_k=\frac{y_k-y_k^*}{2\mathrm i}.
\]
Since $\ker E_N$ is a self-adjoint $N$--$N$ bimodule, $y_k$, $a_k$
and $b_k$ all belong to $\ker E_N$. Expanding the two products gives
\[
 a_k e a_k+b_k e b_k
 =\tfrac12(y_k e y_k^*+y_k^* e y_k).
\]
Consequently,
\[
 e+\sum_k(a_k e a_k+b_k e b_k)
 =e+\tfrac12\big(R(Y)+L(Y)\big)=e+f=1.
\]
Thus $1$ together with the $a_k$ and $b_k$ forms a right basis.
Self-adjointness of every entry gives the left basis identity as well.
\end{proof}

The initial family $X$ in the proof of Lemma~\ref{lem:local}
has a further useful property. Its first block generates $M_f$ on
the left, while the identity $R(X)=f$ gives right reconstruction.
Together these yield a finite algebraic description of the corner
$fM_1f$.

\begin{corollary}\label{lem:generators}
For every projection $f\in N'\cap M_1$ there is a right
Pimsner--Popa system $X=(x_i)$ of support $f$ such that
\[
 M_f=\sum_i Nx_i=\sum_i x_iN,\qquad
 fM_1f=\sum_{i,j}Nx_i e x_j^*.
\]
All sums are algebraic.
\end{corollary}
\begin{proof}
The assertion is immediate for $f=0$. Otherwise, take the family
$X$ constructed in the proof of Lemma~\ref{lem:local} before the
unitary dilation. Its first block is $b^{-1/2}V$, so
\eqref{eq:leftgenerators} gives $M_f=\sum_i Nx_i$. On the other
hand, applying $R(X)=f$ to $\widehat y$ for $y\in M_f$ gives
\[
 y=\sum_i x_i E_N(x_i^*y).
\]
This proves the assertion about right generation, since $M_f$ is
invariant under right multiplication by $N$.

Let $T\in fM_1f$. Using $Tf=T$ and the notation of \eqref{eq:pull},
we obtain
\[
 T=TR(X)=\sum_j Tx_j e x_j^*
        =\sum_j T[x_j]e x_j^*.
\]
Applying $T[x_j]e=Tx_j e$ to $\widehat 1$ gives
$\widehat{T[x_j]}=T\widehat{x_j}$. Since $fT=T$, it follows that
$T[x_j]\in M_f$. We may therefore write
$T[x_j]=\sum_i a_{ij}x_i$ with $a_{ij}\in N$, whence
\[
 T=\sum_{i,j}a_{ij}x_i e x_j^*.
\]
Conversely, $fx_i e=x_i e$ and $e x_j^*f=e x_j^*$. As $f$ commutes
with $N$, we have $f(ax_i e x_j^*)f=ax_i e x_j^*$ for every $a\in N$.
This proves the reverse inclusion.
\end{proof}

In the proof of Theorem~\ref{cor:jones}, the projection $1-e$ was
fixed by conjugation and the two reconstruction errors cancelled
upon taking their arithmetic mean. For a general spectral subspace
of $\Delta$, one must also take account of the conjugate subspace.
The two spectral values are reciprocal, and this determines the
relative weight with which the two families are to be combined.
The following result will be used in Section~\ref{sec:optimal} to
show that the optimal reconstruction error is attained.

\begin{lemma}\label{lem:cancel}
Let $f\in N'\cap M_1$ be a nonzero projection such that
$\Delta^{-1}f=sf$ for some $s>0$. Then there is a finite family
$X$ in $M_f$ satisfying
\[
 R(X)=f,\qquad L(X)=s\bar f.
\]
\end{lemma}
\begin{proof}
Multiplication by $\Delta$ gives $\Delta f=s^{-1}f$. Applying
$\theta$ to $\Delta^{-1}f=sf$ and using
$\theta(\Delta^{-1})=\Delta$, we obtain $\bar f\Delta=s\bar f$.
Taking adjoints gives $\Delta\bar f=s\bar f$.

Apply Lemma~\ref{lem:local} to $f$ and $\bar f$, and denote the
corresponding fixed operators by $D_f$ and $D_{\bar f}$.
At zero perturbation we obtain the pairs $(f,D_f)$ and
$(\bar f,D_{\bar f})$. Hence \eqref{eq:expectD} gives
\begin{equation}\label{eq:pair-centers}
 E_{N'\cap M_1}(D_f)=s\bar f,\qquad
 E_{N'\cap M_1}(D_{\bar f})=s^{-1}f.
\end{equation}
Applying \eqref{eq:uniform-average} to the two centred differences
in \eqref{eq:pair-centers}, choose finite equal-weight averages
$\mathcal{T}$ and $\mathcal{S}$ of conjugations by unitaries in $N$
such that
\begin{equation}\label{eq:two-errors}
 \begin{aligned}
 \mathcal{T}(D_f)&=s\bar f+\delta, &\qquad \|\delta\|&\leq s\rho_0,\\
 \mathcal{S}(D_{\bar f})&=s^{-1}f+\eta, & \|\eta\|&\leq s^{-1}\rho_0.
 \end{aligned}
\end{equation}
As in the proof of Theorem~\ref{cor:jones}, both errors are
self-adjoint and have zero expectation onto $N'\cap M_1$.
Their supports determine where the corrections must be made.
Indeed, since the averaging unitaries commute with $f$ and $\bar f$,
\[
 \delta\in\bar fM_1\bar f,\qquad \eta\in fM_1f.
\]
Thus the error arising from $D_{\bar f}$ can be used to perturb
$f$, and the error arising from $D_f$ can be used to perturb
$\bar f$.

To see the required normalization, observe that interchanging the
coordinates of $(\bar f,s^{-1}f)$ and multiplying both by $s$ gives
$(f,s\bar f)$. Under the same operation the error $\eta$ in the
second coordinate becomes $s\eta$ in the first. We therefore
prescribe the perturbations $-s\eta$ at $f$ and $-s^{-1}\delta$
at $\bar f$. By \eqref{eq:two-errors}, both have norm at most
$\rho_0$. Lemma~\ref{lem:local} now gives families in $M_f$ and
$M_{\bar f}$ realizing, respectively,
\[
 (f-s\eta,D_f),\qquad
 (\bar f-s^{-1}\delta,D_{\bar f}).
\]
The second coordinates have remained fixed. Applying
\eqref{eq:average-pair} with the very averages $\mathcal{T}$ and
$\mathcal{S}$ chosen in \eqref{eq:two-errors}, we obtain families
$Y$ in $M_f$ and $Z$ in $M_{\bar f}$ satisfying
\begin{align*}
 (R(Y),L(Y))&=(f-s\eta,\ s\bar f+\delta),\\
 (R(Z),L(Z))&=(\bar f-s^{-1}\delta,\ s^{-1}f+\eta).
\end{align*}
Taking adjoints entrywise interchanges the two reconstruction
operators and carries $M_{\bar f}$ onto $M_f$. It follows that
\[
 \big(R(\sqrt{s}\,Z^*),L(\sqrt{s}\,Z^*)\big)
       =(f+s\eta,\ s\bar f-\delta).
\]
The errors in this pair are the negatives of those in the pair
associated with $Y$. Concatenating $2^{-1/2}Y$ and
$(s/2)^{1/2}Z^*$ therefore gives a family $X$ in $M_f$ with
\begin{align*}
 R(X)&=\tfrac12(f-s\eta)+\tfrac12(f+s\eta)=f,\\
 L(X)&=\tfrac12(s\bar f+\delta)+\tfrac12(s\bar f-\delta)=s\bar f.
\end{align*}
\end{proof}

\begin{remark}[Uniform bound on cardinality]\label{rem:bound}
The cardinality of the family constructed in
Lemma~\ref{lem:cancel} can be bounded solely in terms
of $d=[M:N]$. Indeed, the bounds
$0\leq D_f\leq2b\bar f$ and
$0\leq D_{\bar f}\leq2bf$, together with
\eqref{eq:pair-centers}, yield $s,s^{-1}\leq2b$.
Thus the averaging estimate \eqref{eq:uniform-average}
with parameter $\rho_0/(4b^2)$ suffices in
\eqref{eq:two-errors}, giving a family of at most
\[
 2\ell n^3\mu
 \quad\text{elements},\qquad
 \mu=2\left\lceil
 2d^2(4b^2/\rho_0)^2
 \right\rceil^3.
\]
For an arbitrary support projection, the same
construction is applied to each spectral component
of $\Delta^{-1}$. By \eqref{eq:double-index}, every
nonzero projection $p\in N'\cap M_1$ satisfies
$\tau_1(p)\geq d^{-2}$. Hence there are at most
$\lfloor d^2\rfloor$ nonzero spectral components.
It follows that the cardinality of the resulting
family is bounded by a polynomial in $d$.
\end{remark}

\section{The defect of two-sidedness}\label{sec:optimal}
We now quantify the obstruction to two-sided reconstruction when the
right reconstruction operator is prescribed. Here
$P\subseteq Q$ denotes either of the two
inclusions under consideration, and $E\colon Q\to P$ preserves the
given faithful normal tracial state $\varphi$ on $Q$.

For a projection $f\in P'\cap Q_1$, we define the left
reconstruction defect on $f$ by
\begin{equation}\label{eq:fdefect}
    \defect_E(f)
    =\inf\big\{\|\Lop_X-f\|:
    X\text{ is a finite family in }Q,\ \R_X=f\big\}.
\end{equation}
In particular,
\[
    \defect_E:=\defect_E(1)
    =\inf\big\{\|\Lop_X-1\|:
    X\text{ is a right Pimsner--Popa basis for }E\big\}.
\]
We allow the empty family when $f=0$. Recall that $\Delta$
is the Radon--Nikodym density of $\trl$ with respect to
$\trr$ on $P'\cap Q_1$.

\begin{theorem}\label{thm:optimal}
Let $f\in P'\cap Q_1$ be a projection. Then
\begin{equation}\label{eq:optimal-value}
    \defect_E(f)
    =\|(\Delta^{-1}-1)f\|
    =\|(\Delta-1)\bar f\|.
\end{equation}
Moreover, the infimum defining $\defect_E(f)$ is attained by a
finite family $X$ in $Q$ satisfying
\begin{equation}\label{eq:optimal-pair}
    \R_X=f,\qquad \Lop_X=\Delta^{-1}f.
\end{equation}
If $f\ne0$, then
\begin{equation}\label{eq:ratioerror}
    \defect_E(f)
    =\max_{\substack{0\ne p\leq f\\
        p\text{ a projection in }P'\cap Q_1}}
    \left|\frac{\trr(p)}{\trl(p)}-1\right|.
\end{equation}
\end{theorem}

\begin{proof}
The assertion is immediate for $f=0$, so we may assume that
$f\ne0$. Recall from \eqref{eq:lower} that every finite family
$X$ in $Q$ satisfying $\R_X=f$ necessarily satisfies
\[
    \|\Lop_X-f\|
    \geq \|(\Delta-1)\bar f\|
    =\|(\Delta^{-1}-1)f\|.
\]
Taking the infimum over all such families, we obtain
\begin{equation}\label{eq:optimal-lower}
    \defect_E(f)\geq\|(\Delta^{-1}-1)f\|.
\end{equation}
Thus, to establish \eqref{eq:optimal-pair} and
\eqref{eq:optimal-value}, it suffices to construct a finite
family $X$ in $Q$ for which
\[
             \R_X=f
             \qquad\text{and}\qquad
             \Lop_X=\Delta^{-1}f.
\]
We carry out the construction separately in the two settings.

\medskip
\noindent
\emph{The finite-dimensional case.}
Write $P=\mathcal{B}$ and $Q=\mathcal{A}$. Let $\varphi$ be the given
faithful tracial state on $\mathcal{A}$, put $\psi=\varphi|_{\mathcal{B}}$, and
write $c_{\mathcal{B}}=\Ind(\psi)$.

Choose an orthonormal basis $(a_i)_{i=1}^r$ of the Hilbert
space $fH$ with respect to the scalar inner product induced
by $\varphi$. Since $\mathcal{A}$ is finite dimensional, we identify
$H=L^2(\mathcal{A},\varphi)$ with $\mathcal{A}$. Consider the family
\[
             X=(a_i c_{\mathcal{B}}^{-1/2})_{i=1}^r.
\]
By Proposition~\ref{prop:composition}, in particular
\eqref{eq:composition} and \eqref{eq:finitepair}, we have
\[
    \R_X=f,\qquad
    \Lop_X=\lambda(c_{\mathcal{B}})\rho(c_{\mathcal{B}}^{-1})f
           =\Delta^{-1}f.
\]
This proves \eqref{eq:optimal-pair} in the finite-dimensional
case.

\medskip
\noindent
\emph{The subfactor case.}
Write $P=N$ and $Q=M$, so that $E=E_N$. Let $f\in N'\cap M_1$ be a
nonzero projection. The essential point is to decompose
$fH$ into subbimodules on each of which the two module
traces are proportional.

Since $\Delta^{-1}$ is a positive invertible element of
the centre of the finite-dimensional algebra $N'\cap M_1$,
it admits a spectral decomposition
\[
                  \Delta^{-1}=\sum_s s z_s,
\]
where the sum ranges over the distinct eigenvalues of
$\Delta^{-1}$ and the $z_s$ are mutually orthogonal
central projections with sum $1$. Put
\[
                         f_s=fz_s.
\]
By centrality of the $z_s$, the $f_s$ are mutually
orthogonal projections in $N'\cap M_1$ satisfying
\[
             f=\sum_s f_s,\qquad
             \Delta^{-1}f_s=sf_s.
\]
In particular, for every $T\in f_s(N'\cap M_1)f_s$,
\[
             \trr(T)=\trl(\Delta^{-1}T)
                    =s\trl(T).
\]

For each $s$ with $f_s\ne0$, Lemma~\ref{lem:cancel}
provides a finite family $X_s$ in $M$ such that
\[
              R(X_s)=f_s,\qquad
              L(X_s)=s\overline{f_s}.
\]
Recalling that $\Lop_{X_s}=JL(X_s)J$, we obtain
\[
              \R_{X_s}=f_s,\qquad
              \Lop_{X_s}=sf_s=\Delta^{-1}f_s.
\]
Let $X$ be the concatenation of these families.
Since both reconstruction operators are additive under
concatenation, it follows that
\[
\begin{aligned}
    \R_X
       &=\sum_s\R_{X_s}
         =\sum_s f_s=f,\\
    \Lop_X
       &=\sum_s\Lop_{X_s}
         =\sum_s sf_s
         =\Delta^{-1}f.
\end{aligned}
\]
This establishes \eqref{eq:optimal-pair} in the subfactor
case as well.

\medskip
In either case, the family so obtained satisfies
\[
    \|\Lop_X-f\|=\|(\Delta^{-1}-1)f\|.
\]
Together with \eqref{eq:optimal-lower}, this shows that the
infimum in \eqref{eq:fdefect} is attained and that
\[
    \defect_E(f)
      =\|(\Delta^{-1}-1)f\|
      =\|(\Delta-1)\bar f\|,
\]
where the last equality follows by conjugation with $J$.

\medskip
\noindent
\emph{The variational characterization.}
It remains to prove \eqref{eq:ratioerror}. In either setting,
write
\[
        \Delta^{-1}=\sum_s sz_s,\qquad f_s=fz_s,
\]
as above. Functional calculus gives
\begin{equation}\label{eq:defect-spectrum}
       \|(\Delta^{-1}-1)f\|
       =\max_{s:\,f_s\ne0}|s-1|.
\end{equation}

Let $p\in P'\cap Q_1$ be a nonzero projection with
$p\leq f$. Since the $z_s$ are central, the projections
$pz_s$ are mutually orthogonal and have sum $p$.
Consequently,
\[
\begin{aligned}
    \frac{\trr(p)}{\trl(p)}
       &=\frac{\trl(\Delta^{-1}p)}{\trl(p)}\\
       &=\sum_{s:\,f_s\ne0}
             s\,\frac{\trl(pz_s)}{\trl(p)}.
\end{aligned}
\]
The coefficients on the right are nonnegative and have
sum one. Hence the ratio $\trr(p)/\trl(p)$ is a convex
combination of the eigenvalues of $\Delta^{-1}$ occurring
on $fH$. It follows that
\[
\begin{aligned}
    \left|\frac{\trr(p)}{\trl(p)}-1\right|
       &\leq \sum_{s:\,f_s\ne0}
          |s-1|\,\frac{\trl(pz_s)}{\trl(p)}\\
       &\leq \max_{s:\,f_s\ne0}|s-1|
        =\defect_E(f).
\end{aligned}
\]

Conversely, choose $s_0$ such that $f_{s_0}\ne0$ and
\[
                 |s_0-1|=\defect_E(f).
\]
Taking $p=f_{s_0}$, we have
\[
          \trr(p)=\trl(\Delta^{-1}p)=s_0\trl(p),
\]
and therefore
\[
          \left|\frac{\trr(p)}{\trl(p)}-1\right|
          =|s_0-1|=\defect_E(f).
\]
Thus the maximum is attained, proving
\eqref{eq:ratioerror}. In fact, every nonzero
subprojection of $f_{s_0}$ in $P'\cap Q_1$ attains
the same maximum.
\end{proof}

In finite dimensions, Theorem~\ref{thm:optimal} yields an explicit
formula for the defect in terms of the inclusion matrix and the
restricted trace. We retain the notation of Section~\ref{sec:finite}.

\begin{corollary}\label{cor:fd-error}
Let $\mathcal{B}\subseteq \mathcal{A}$ be a unital inclusion of finite-dimensional
$C^*$-algebras with inclusion matrix $\Lambda=(a_{ij})$, and let
$E\colon \mathcal{A}\to \mathcal{B}$ preserve the faithful tracial state $\varphi$.
Write $c_{\mathcal{B}}=\sum_j c_jz_j$, where $c_j=m_j/s_j$ and the $z_j$
are the minimal central projections of $\mathcal{B}$. Then
\begin{equation}\label{eq:fd-error}
    \defect_E
    =\max_{(\Lambda^t\Lambda)_{jk}>0}
       \left|\frac{c_j}{c_k}-1\right|.
\end{equation}
More generally, for a nonzero projection $f\in \mathcal{B}'\cap \mathcal{A}_1$,
the formula for $\defect_E(f)$ is obtained by restricting
the maximum to those pairs $(j,k)$ for which $f(z_jHz_k)\ne0$.
\end{corollary}

\begin{proof}
Consider the orthogonal decomposition $H=\bigoplus_{j,k}z_jHz_k$.
By \eqref{eq:composition}, for $\xi\in z_jHz_k$ we have
\[
    \Delta^{-1}\xi=c_{\mathcal{B}}\xi c_{\mathcal{B}}^{-1}
    =c_{\mathcal{B}}z_j\xi z_kc_{\mathcal{B}}^{-1}=\frac{c_j}{c_k}\xi.
\]
Since $f$ commutes with both actions of $\mathcal{B}$, it preserves each
summand of this decomposition. Thus Theorem~\ref{thm:optimal}
gives
\[
    \defect_E(f)=\|(\Delta^{-1}-1)f\|
       =\max_{f(z_jHz_k)\ne0}
          \left|\frac{c_j}{c_k}-1\right|.
\]
For $f=1$, it remains to determine when $z_j\mathcal{A}z_k\ne0$.
In the $i$th simple summand of $\mathcal{A}$, the images of $z_j$ and
$z_k$ have ranks $m_ja_{ij}$ and $m_ka_{ik}$, respectively.
Consequently,
\[
    \dim_{\C}(z_j\mathcal{A}z_k)
    =\sum_i m_ja_{ij}m_ka_{ik}
    =m_jm_k(\Lambda^t\Lambda)_{jk},
\]
which proves \eqref{eq:fd-error}.
\end{proof}

Thus only pairs of simple summands of $\mathcal{B}$ occurring together
in a simple summand of $\mathcal{A}$ contribute to the defect.
In Example~\ref{ex:compression}, we have $c_{\mathcal{B}}=3p+6q$ by
\eqref{eq:cbblocks}. Since $q\mathcal{A}p\ne0$, the preceding corollary
gives $\defect_E=\max\{|3/6-1|,|6/3-1|\}=1$.

For a finite-index subfactor $N\subseteq M$, we write $d=[M:N]$ and denote by $\tau_1$ the normalized trace on $M_1$. The minimum on the full space depends only on the two
extreme eigenvalues of the trace density on the first relative commutant.

\begin{corollary}\label{cor:spread}
With $h=K_{E_N}/d$, we have
\begin{equation}\label{eq:spread}
 \defect_{E_N}=\|\Delta-1\|=\|h\|\,\|h^{-1}\|-1
              =\|K_{E_N}\|\,\|K_{E_N}^{-1}\|-1.
\end{equation}
\end{corollary}
\begin{proof}
Let $h=\sum_i t_iq_i$ be the spectral decomposition of $h$,
where the $t_i$ are distinct positive eigenvalues and the
$q_i$ are the corresponding nonzero spectral projections.
As in the finite-dimensional case, consider the orthogonal
decomposition
\[
    L^2(M)=\bigoplus_{i,j}q_iL^2(M)q_j.
\]
Since $\Delta=\lambda(h)\rho(h^{-1})$, its restriction to
$q_iL^2(M)q_j$ is multiplication by $t_i/t_j$.

Here the factoriality of $M$ ensures that every summand in
the above decomposition is nonzero. Indeed, any two nonzero
projections $q_i$ and $q_j$ in $M$ contain nonzero equivalent
subprojections. A partial isometry implementing this equivalence
belongs, with the appropriate choice of orientation, to
$q_iMq_j$. Consequently,
\[
    \sigma(\Delta)=\left\{\frac{t_i}{t_j}:i,j\right\}.
\]
In particular, the largest and smallest eigenvalues of $\Delta$
are $a$ and $a^{-1}$, respectively, where
\[
    a=\frac{\max_i t_i}{\min_i t_i}
      =\|h\|\,\|h^{-1}\|.
\]
Since $a\geq1$, Theorem~\ref{thm:optimal} gives
\[
    \defect_{E_N}=\|\Delta-1\|
       =\max\{a-1,1-a^{-1}\}=a-1.
\]
The remaining equality follows from $K_{E_N}=[M:N]h$.
\end{proof}

Although the minimum is attained by the construction in
Lemma~\ref{lem:cancel}, one can approach it starting from
\emph{any} prescribed right system. This extends
Theorem~\ref{cor:approx} to arbitrary support and arbitrary finite-index
subfactors.

\Needspace{10\baselineskip}
\begin{proposition}\label{prop:infimum}
Let $N\subseteq M$ be a finite-index subfactor and let $f\in N'\cap M_1$
be a projection. Fix a finite right system $X=(x_i)$ of support $f$.
For every $\varepsilon>0$ there are unitaries $u_1,\ldots,u_m\in N$ such that the
family
\[
                   Y=(m^{-1/2}x_i u_j^*)_{i,j}
\]
satisfies $R(Y)=f$ and $\|L(Y)-\Delta\bar f\|<\varepsilon$. In particular,
\[
 \defect_{E_N}(f)=\|(\Delta-1)\bar f\|=\|(\Delta^{-1}-1)f\|.
\]
\end{proposition}
\begin{proof}
The self-adjoint operator $T=L(X)-\Delta\bar f$ has zero expectation onto $N'\cap M_1$ by
\eqref{eq:expectD}. If $T=0$, take $m=1$ and $u_1=1$. Otherwise use
the averaging estimate \eqref{eq:uniform-average} with parameter
$\min\{1,\varepsilon/(2\|T\|)\}$. Since
$\Delta\bar f$ commutes with $N$, equation~\eqref{eq:average-pair} gives
\[
                 L(Y)-\Delta\bar f=\frac1m\sum_j u_jTu_j^* .
\]
Thus $\|L(Y)-\bar f\|<\|(\Delta-1)\bar f\|+\varepsilon$. The reverse bound holds for
every right system by \eqref{eq:lower}.
\end{proof}

For a subfactor, the value of the minimum on an irreducible
subbimodule has a simple interpretation in terms of its two dimensions.

\begin{corollary}\label{cor:dim}
Let $p\in N'\cap M_1$ be a minimal projection and put $K_1=pL^2(M)$. There exists a finite
family $X$ of bounded vectors such that
\[
       \R_X=p,\qquad \Lop_X=\frac{\dim((K_1)_N)}{\dim({}_N K_1)}\,p .
\]
In particular, an irreducible $N$--$N$ subbimodule $K_1$ of $L^2(M)$
admits a finite two-sided system of bounded vectors with common
support equal to the projection onto $K_1$ if and only if
$\dim((K_1)_N)=\dim({}_N K_1)$. For a reducible subbimodule this
equality must hold on every irreducible summand.
\end{corollary}
\begin{proof}
For a projection $p\in N'\cap M_1$, the right and left dimensions of its range are
$d\tau_1(p)$ and $d\tau_1(\bar p)$, respectively. For minimal $p$ the central element
$\Delta^{-1}$ acts on $pH$ as $\trr(p)/\trl(p)$ by \eqref{eq:delta}. The first
assertion follows from Theorem~\ref{thm:optimal}. Irreducible subbimodules correspond
to minimal projections. Every projection below the given support is a sum of minimal
projections in this finite-dimensional algebra. Apply Theorem~\ref{thm:main}. The
constructed vectors lie in $M$ and are bounded for both actions, since
$\|ax\|_2,\|xa\|_2\leq\|x\|\|a\|_2$ for $a\in N$. Conversely the trace pairing applies
to bounded vectors by the same finite basis coordinates. Indeed a right bounded vector
defines a bounded right $N$-module map $L^2(N)\to L^2(M)$ by $\widehat a\mapsto\xi a$.
Its coordinates under the isometry of Section~\ref{sec:systems} commute with the right
action on $L^2(N)$ and hence are left multiplications by elements of $N$. Applying the
adjoint isometry to these coordinates at $\widehat 1$ shows $\xi\in M$.
\end{proof}

For the dimension formulation of bimodule extremality and the necessity of the trace
condition see \cite[Corollary~4.4 and Remark~4.5]{Penneys}.

We return to the common setting $P\subseteq Q$.
We have so far imposed exact right reconstruction.
If we allow errors on both sides, their optimal common bound is
determined by the relative difference of the two dimensions.

\begin{corollary}\label{cor:both}
For any nonzero projection $f\in P'\cap Q_1$,
\begin{equation}\label{eq:both}
 \min_{X}\max\{\|\R_X-f\|,\|\Lop_X-f\|\}
 =
 \max_{\substack{0\ne p\leq f\\p\text{ a projection in }P'\cap Q_1}}
        \frac{|\trr(p)-\trl(p)|}{\trr(p)+\trl(p)} ,
\end{equation}
where $X$ ranges over all finite families in $Q$. For $f=1$ the common value is
$\defect_E/(2+\defect_E)$.
\end{corollary}
\begin{proof}
Suppose both errors are at most $\varepsilon$. For every projection $p\leq f$ in
$P'\cap Q_1$, the trace pairing \eqref{eq:pairing} gives
\[
 \big|\trr(p)-\trl(p)\big|
   =\big|\trr(p(f-\R_X))+\trl(p(\Lop_X-f))\big|
   \leq\varepsilon\big(\trr(p)+\trl(p)\big).
\]
For the reverse inequality, decompose $f=\sum_s f_s$ using the spectral projections of
$\Delta^{-1}$, so $\Delta^{-1}f_s=sf_s$. On each nonzero $f_s$
Theorem~\ref{thm:optimal} supplies a family with actual reconstruction operators $f_s$
and $sf_s$. Multiply its entries by $\sqrt{2/(1+s)}$ and concatenate over $s$. On
$f_sH$ the two errors are then the opposite scalars $(1-s)/(1+s)$ and $(s-1)/(1+s)$.
Their common absolute value is the quotient on the right of \eqref{eq:both} at
$p=f_s$, since $\trr(f_s)=s\trl(f_s)$. Both operators vanish off $fH$.

For $f=1$ the spectrum of $\Delta$ is invariant under inversion, since
$\theta(\Delta)=\Delta^{-1}$. If $a=\|\Delta\|$, the largest error is $(a-1)/(a+1)$
and \eqref{eq:optimal-value} gives $\defect_E=a-1$.
\end{proof}

For comparison, consider the least $\kappa\geq1$ such that
$\kappa^{-1}\trr\leq\trl\leq\kappa\trr$ on $(P'\cap Q_1)_+$. In the terminology of
\cite[Proposition~4.3]{Penneys} this is the optimal constant for approximate
extremality in the subfactor case. The density formula and the symmetry of its
spectrum give $\kappa=\|\Delta\|=1+\defect_E$. Thus finiteness of the comparison
constant is automatic here, whereas arbitrarily accurate reconstruction on both sides
forces $\kappa=1$.

\section{Two-sided bases, index and relative entropy}
\label{sec:completion}

In this section we explore some consequences of the
existence of two-sided Pimsner--Popa bases and their
relationship with index and relative entropy. We begin
with a simultaneous completion result for two-sided
Pimsner--Popa systems and show that, whenever a two-sided
basis exists, one may choose such a basis consisting of
self-adjoint elements and containing the identity.
We then examine the restrictions imposed by the Jones
index on the cardinality and orthonormality of a
two-sided basis and obtain a lower bound for Popa's
invariant $d_{\mathrm{ob}}$.

The relationship between extremality, minimal index and
relative entropy for finite-index subfactors is classical
and has been extensively studied by Pimsner and Popa
\cite{PP}, Hiai \cite{Hiai} and Popa \cite{PopaActa}.
Our purpose here is to revisit these results from the
point of view of Pimsner--Popa bases. We shall see that
the Jones index, the minimal index and the relative
entropy can all be recovered from the single positive
invertible element $K_{E_N}$ associated with an arbitrary
right basis. This observation provides a unified treatment
of the three invariants and leads to a particularly
simple proof of the inequalities relating them and of
the corresponding equality cases.

Together with the results of Sections~\ref{sec:factor}
and~\ref{sec:optimal}, this approach also yields a
characterization of the existence of two-sided bases
in terms of relative entropy and a quantitative estimate
for the difference between the logarithm of the Jones
index and the relative entropy in terms of the defect
of two-sidedness.

For the first two corollaries we retain the common
framework of Section~\ref{sec:systems}. Thus
$P\subseteq Q$ denotes either a unital inclusion
$\mathcal{B}\subseteq\mathcal{A}$ of finite-dimensional
$C^*$-algebras or a finite-index inclusion
$N\subseteq M$ of $\mathrm{II}_1$ factors, and
$E\colon Q\to P$ denotes the trace-preserving conditional
expectation.

The following corollary extends the one-sided completion
result of Bakshi and Gupta \cite[Theorem~2.10]{BG20}.

\begin{corollary}\label{cor:complete}
Suppose that $E\colon Q\to P$ admits a two-sided Pimsner--Popa
basis. Then the following assertions hold.
\begin{enumerate}
\item Every two-sided system with common support $f\in P'\cap Q_1$
extends to a two-sided Pimsner--Popa basis. The added vectors may
be chosen subordinate to any prescribed finite orthogonal
decomposition of $(1-f)H$ into $P$--$P$ subbimodules.
\item For every finite orthogonal decomposition of $H$ into
$P$--$P$ subbimodules, there exists a two-sided Pimsner--Popa
basis subordinate to that decomposition.
\end{enumerate}
\end{corollary}
\begin{proof}
By Theorem~\ref{thm:main} with $f=1$, the two module traces agree
on every projection of $P'\cap Q_1$. Let $X$ be the given system
and write $1-f=\sum_j g_j$, where the $g_j$ are the projections
onto the prescribed summands of $(1-f)H$. Each $g_j$ belongs to
$P'\cap Q_1$. Applying the same theorem to $g_j$ gives a system
$Y_j$ of common support $g_j$ with entries in $Q_{g_j}$.
For the concatenation $Y$ of these systems we have
\[
 \R_{(X,Y)}=\Lop_{(X,Y)}=f+\sum_j g_j=1.
\]
This proves \textup{(1)}. Taking $X$ to be the empty family and
$f=0$ gives \textup{(2)}. In particular, taking the $g_j$ minimal
in $P'\cap Q_1$ gives a basis subordinate to a decomposition into
irreducible bimodules.
\end{proof}

\begin{corollary}\label{cor:sa}
If $E$ admits a two-sided Pimsner--Popa basis, then it admits
one consisting of the identity and finitely many self-adjoint
elements of $\ker E$.
\end{corollary} 
\begin{proof}
Assume a two-sided basis exists. The projection $f=1-e_P$ belongs to $P'\cap Q_1$ and is
fixed by $J$. Apply Theorem~\ref{thm:main} to $f$ to obtain a family $(x_i)$ with
$R(X)=L(X)=1-e_P$. Its entries belong to $\ker E$. Set $a_i=(x_i+x_i^*)/2$,
$b_i=(x_i-x_i^*)/(2\mathrm i)$. These are self-adjoint and belong to $\ker E$. Direct
expansion gives
\[
 a_i e_P a_i+b_i e_P b_i
 =\tfrac12(x_i e_P x_i^*+x_i^*e_P x_i).
\]
Thus the frame operator of the family $(a_i,b_i)_i$ equals $1-e_P$ on both sides.
Adjoining $1$ completes the basis. The converse is immediate.
\end{proof}

For the remainder of this section, let $N\subseteq M$ be an
inclusion of $\mathrm{II}_1$ factors of finite index $d=[M:N]$,
and let $E_N\colon M\to N$ be the trace-preserving conditional
expectation. We denote by $\tau$ and $\tau_1$ the normalized
traces on $M$ and its basic construction $M_1$, respectively.

We next consider the minimum cardinality of a two-sided basis.
For a finite family $X=(x_i)_{i=1}^r$ in $M$, write
\[
   G_r(X)=\big[E_N(x_i^*x_j)\big]_{i,j=1}^r,
   \qquad
   G_l(X)=\big[E_N(x_ix_j^*)\big]_{i,j=1}^r
\]
for its right and left Gram matrices.  Thus $G_l(X)=G_r(X^*)$.
We call a two-sided basis \emph{orthonormal on both sides} if
$G_r(X)=G_l(X)=I_r$.

At nonintegral index the original convention of Pimsner and Popa
allows one additional vector.  Write $d=n+\alpha$, where $n=\lfloor d\rfloor$ and
$0\leq\alpha<1$.  Pimsner and Popa
\cite[Proposition~1.3 and Remarks~1.4]{PP} construct a right basis
whose Gram matrix is
\begin{equation}\label{eq:remainder}
   G_r(X)=\operatorname{diag}(\underbrace{1,\ldots,1}_{n},p),
   \qquad p=p^*=p^2\in N,\qquad \tau(p)=\alpha.
\end{equation}
We refer to \eqref{eq:remainder} as the \emph{Pimsner--Popa
normalization} on the right.  The corresponding normalization on the
left is obtained by passing to $X^*$.  When $\alpha=0$, we omit the
last vector, which is zero by faithfulness of $E_N$.

The two reconstruction identities play different roles.  Right
reconstruction makes $G_r(X)$ a projection, while left reconstruction
determines the sum of its diagonal entries as an element of $N$.

\begin{proposition}\label{prop:length}
Let $X=(x_i)_{i=1}^r$ be a two-sided Pimsner--Popa basis for $M$
over $N$.  Both Gram matrices are projections in $M_r(N)$ and
\begin{equation}\label{eq:gram-diagonal}
   \sum_{i=1}^r E_N(x_i^*x_i)
       =d1_N=\sum_{i=1}^r E_N(x_ix_i^*).
\end{equation}
In particular, $r\geq d$, with equality if and only if $X$ is
orthonormal on both sides.
\end{proposition}

\begin{proof}
By right reconstruction and $N$-bimodularity of $E_N$,
\[
 \begin{aligned}
   \big(G_r(X)^2\big)_{ij}
   &=\sum_{k=1}^r E_N(x_i^*x_k)E_N(x_k^*x_j)\\
   &=E_N\!\left(x_i^*\sum_{k=1}^r x_k E_N(x_k^*x_j)\right)
     =E_N(x_i^*x_j).
 \end{aligned}
\]
Thus $G_r(X)$ is a self-adjoint idempotent.  Since $X^*$ is also
a right basis, the same argument applies to $G_l(X)$.

The two reconstruction identities give, in the basic construction,
\[
   \sum_{i=1}^r x_i^*e_Nx_i=1=\sum_{i=1}^r x_ie_Nx_i^*.
\]
Applying the trace-preserving expectation $E_M\colon M_1\to M$
and using $E_M(xe_Ny)=d^{-1}xy$, we obtain
\[
   \sum_{i=1}^r x_i^*x_i=d1_M=\sum_{i=1}^r x_ix_i^*.
\]
Applying $E_N$ gives \eqref{eq:gram-diagonal}.

For either Gram projection $G$, it follows that
\[
   (\Tr_r\otimes\tau)(I_r-G)=r-d,
\]
where $\Tr_r$ is the unnormalized matrix trace.  Positivity gives
$r\geq d$, and faithfulness gives $G_r(X)=G_l(X)=I_r$ precisely
when $r=d$.
\end{proof}

Pimsner and Popa observed that, at nonintegral index, the first $n$
vectors in \eqref{eq:remainder} cannot all be unitaries
\cite[Remarks~1.4, $2^\circ$]{PP}.  If the same family is also a
left basis, the remainder must vanish even without any unitarity
assumption.

\begin{corollary}\label{prop:remainder}
If a two-sided Pimsner--Popa basis satisfies the Pimsner--Popa
normalization on either side, then $[M:N]$ is an integer.  After
omitting a possible zero vector, the basis is orthonormal on both
sides.
\end{corollary}

\begin{proof}
Passing to $X^*$ if necessary, we may assume that
\eqref{eq:remainder} holds.  Comparing the sum of the diagonal
entries with \eqref{eq:gram-diagonal} gives
\[
   n1_N+p=d1_N,\qquad\text{whence}\qquad p=\alpha1_N.
\]
Since $p$ is a projection and $0\leq\alpha<1$, we have $\alpha=0$.
The remaining $n=d$ vectors form a two-sided basis, so the last
assertion follows from Proposition~\ref{prop:length}.
\end{proof}

The argument uses the fact that at most one diagonal entry in
\eqref{eq:remainder} differs from $1_N$.  For an arbitrary diagonal
Gram projection $\operatorname{diag}(p_1,\ldots,p_r)$,
\eqref{eq:gram-diagonal} gives only $\sum_i p_i=d1_N$.

\begin{example}[The $A_4$ subfactor]\label{ex:a4}
The Temperley--Lieb--Jones subfactor with principal graph $A_4$
\cite{Jones,GHJ} has index
\begin{equation}\label{eq:golden}
   d=4\cos^2(\pi/5)=\frac{3+\sqrt5}{2}.
\end{equation}
The distinguished vertex is incident to a single edge of
multiplicity one.  Thus $N'\cap M=\C1$, and the inclusion is
extremal.  By Theorem~\ref{cor:jones} it admits a self-adjoint
two-sided basis containing $1$.  Since $d$ is irrational,
Corollary~\ref{prop:remainder} rules out the Pimsner--Popa
normalization on even one side of any two-sided basis.
\end{example}

This example gives a negative answer to the orthonormal version
of Jones's question as formulated by Bakshi and Guin
\cite[Question~D, p.~862]{BGuin}.
It suggests the following refinement.

\medskip
\noindent\textsc{Conjecture.}\enspace
\emph{A finite-index inclusion $N\subseteq M$ of $\mathrm{II}_1$
factors admits a Pimsner--Popa basis orthonormal on both sides if
and only if it is extremal and $[M:N]$ is an integer.}
\medskip

Necessity follows from Theorem~\ref{cor:jones} and
Proposition~\ref{prop:length}.  At integer index $d$,
Proposition~\ref{prop:length} shows that $M$ admits a basis
orthonormal on both sides if and only if it admits a two-sided
basis of exactly $d$ elements.  Thus, for an extremal inclusion
of integer index $d$, it remains to determine whether the minimum
cardinality of a two-sided basis is $d$.  The upper bound obtained by averaging
in Remark~\ref{rem:bound} leaves this question open.

\medskip
\noindent\textit{The reversed sum.}
For any right basis $X=(x_i)$ the index identity gives
$\sum_i x_ix_i^*=d1_M$, where $d=[M:N]$. The sum in the reverse
order, $Q_X=\sum_i x_i^*x_i$, has trace $d$, but its norm may
depend on $X$. Before imposing any orthonormality condition, we
determine the minimum of this norm.

\Needspace{8\baselineskip}
\pdfbookmark[2]{The minimum of the reversed sum}{node.reverse}
\begin{reverseproposition}
Let $N\subseteq M$ be a finite-index inclusion of $\mathrm{II}_1$
factors. Then
\[
    \min_X\left\|\sum_i x_i^*x_i\right\|=\|K_{E_N}\|,
\]
where $X=(x_i)$ ranges over all finite right Pimsner--Popa bases
for $M$ over $N$. Moreover, one may choose $X$ so that
$\sum_i x_i^*x_i=K_{E_N}$.
\end{reverseproposition}
\begin{proof}
For every right basis $X$, Lemma~\ref{lem:transfer} gives
$E_{N'\cap M}(Q_X)=K_{E_N}$, whence $\|Q_X\|\geq\|K_{E_N}\|$.
To attain this bound, apply Theorem~\ref{thm:optimal} with $f=1$.
The resulting right basis satisfies $JL(X)J=\Delta^{-1}$. Since
$J\Delta^{-1}J=\Delta$, we have
\[
       L(X)=\Delta=h\,\theta(h^{-1}),\qquad h=K_{E_N}/d.
\]
As $\theta(h^{-1})\in M'\cap M_1$, its expectation onto $M$ is
scalar. By Proposition~\ref{prop:min}, this scalar is
\[
   \tau_1(\theta(h^{-1}))=\sigma(h^{-1})=\tau(hh^{-1})=1.
\]
Applying the dual expectation to $L(X)$ now gives
\[
   Q_X=dE_M(L(X))=dhE_M(\theta(h^{-1}))=K_{E_N}.\qedhere
\]
\end{proof}

For an extremal inclusion the unrestricted minimum is therefore
$d$, irrespective of whether $d$ is an integer.

\medskip
\noindent\textit{Popa's invariant.}
In his study of paving for subfactors, Popa
\cite[Definition~2.6]{PopaPaving} introduced the invariant
\[
   d_{\mathrm{ob}}(N\subseteq M)=\inf_X\|Q_X\|,
\]
where the infimum is taken over orthonormal bases, with reference
to \cite[Section~1]{PP}. Throughout this discussion we take these
to be right bases with the normalization \eqref{eq:remainder},
allowing a single remainder projection.

Popa's lower bound $d$ follows from $\tau(Q_X)=d$
\cite[Proposition~2.7]{PopaPaving}. The preceding proposition gives
the lower bound $\|K_{E_N}\|$. The expectation onto $N$ detects
the remainder projection and gives a further bound.

\Needspace{8\baselineskip}
\pdfbookmark[2]{A lower bound for Popa's invariant}{node.paving}
\begin{pavingcorollary}
Let $N\subseteq M$ be a finite-index inclusion of $\mathrm{II}_1$
factors and put $d=[M:N]$. Under the normalization
\eqref{eq:remainder}, one has
\[
   d_{\mathrm{ob}}(N\subseteq M)
       \geq \max\bigl\{\lceil d\rceil,\,\|K_{E_N}\|\bigr\}.
\]
Equality $d_{\mathrm{ob}}(N\subseteq M)=d$ is possible only if
$d$ is an integer and the inclusion is extremal. A basis
orthonormal on both sides attains the infimum with value $d$.
\end{pavingcorollary}

\begin{proof}
By the preceding proposition it suffices to prove the ceiling
bound. For every $X$ satisfying \eqref{eq:remainder} we have
\[
   \|Q_X\|\geq\|E_N(Q_X)\|
       =\|n1_N+p\|=\lceil d\rceil.
\]
Indeed, $p=0$ when $d=n$, whereas for $n<d<n+1$ the nonzero
projection $p$ gives $\|n1_N+p\|=n+1$. Taking the infimum gives
the stated estimate.

Suppose $d_{\mathrm{ob}}(N\subseteq M)=d$. Then $\lceil d\rceil=d$
and $K_{E_N}\leq d1_M$. Since $\tau(K_{E_N})=d$ by
\eqref{eq:entropy-transfer}, faithfulness of $\tau$ forces
$K_{E_N}=d1_M$. The inclusion is therefore extremal by
Proposition~\ref{prop:min}. Finally, if $X$ is orthonormal on
both sides, it is admissible in the infimum and left reconstruction
gives $Q_X=d1_M$.
\end{proof}

Bakshi and Guin \cite[Question~F, p.~864]{BGuin} asked whether
$d_{\mathrm{ob}}$ can exceed the Jones index for an extremal
subfactor. Under the normalization \eqref{eq:remainder}, the answer
is affirmative for every extremal subfactor of nonintegral index.
In particular,
for the $A_4$ subfactor of Example~\ref{ex:a4},
\[
   d_{\mathrm{ob}}(N\subseteq M)\geq 3
      >\frac{3+\sqrt5}{2}=[M:N].
\]

The observation preceding Question~F in \cite[p.~864]{BGuin}
should be read in light of the orthonormality convention in
\cite[Notation~(2), p.~862]{BGuin}. A two-sided basis in the
sense of \eqref{eq:recon} always satisfies $Q_X=d1_M$. To deduce
$d_{\mathrm{ob}}(N\subseteq M)=d$ from this identity, one must
also know that $X$ is admissible in the infimum. At nonintegral
index, Corollary~\ref{prop:remainder} rules this out for every
two-sided basis, including those supplied by Theorem~\ref{cor:jones}.

We now turn to the relationship between two-sided bases,
index and relative entropy. We shall derive the entropy
formula of Pimsner and Popa \cite[Theorem~4.4]{PP} directly
from the definition of relative entropy, using the index
identities established in Section~\ref{sec:systems}.
The argument requires only a right Pimsner--Popa basis
and therefore applies equally to nonextremal subfactors.

We begin by recalling the notion of relative entropy
introduced by Connes and St{\o}rmer \cite{CS} for
finite-dimensional subalgebras and subsequently extended
by Pimsner and Popa \cite[Section~3]{PP} to arbitrary
von Neumann subalgebras of a finite von Neumann algebra.

Let $P$ and $Q$ be von Neumann subalgebras of a finite
von Neumann algebra $M$ equipped with a faithful normal
tracial state $\tau$. Denote by $E_P$ and $E_Q$ the
corresponding trace-preserving conditional expectations.
Let $S(M)$ denote the collection of all finite partitions
of unity by positive elements of $M$, that is,
\[
    S(M)=\left\{(x_i)_{i=1}^r:
       r\in\mathbb N,\ x_i\in M_+,\ \sum_{i=1}^r x_i=1
    \right\}.
\]
Put $\eta(t)=-t\log t$ for $t>0$ and $\eta(0)=0$.
Throughout, logarithms are taken to the natural base.

\begin{definition}[Connes--St{\o}rmer, Pimsner--Popa]
\label{def:relative-entropy}
The \emph{relative entropy of $P$ with respect to $Q$}
is defined by
\[
    H(P\mid Q)
    =\sup_{(x_i)\in S(M)}
       \sum_i\Big\{
          \tau\big(\eta(E_Q(x_i))\big)
          -\tau\big(\eta(E_P(x_i))\big)
       \Big\}.
\]
\end{definition}

Returning to our finite-index inclusion $N\subseteq M$,
we put $E=E_N$, $K=K_{E_N}$ and $h=K/d$, as in
Section~\ref{sec:factor}. Since $E_M=\id_M$, the preceding
definition reduces to
\begin{equation}\label{eq:entropy-definition}
    H(M\mid N)
    =\sup_{(x_i)\in S(M)}
       \sum_i\Big\{
          \tau\big(\eta(E(x_i))\big)
          -\tau\big(\eta(x_i)\big)
       \Big\}.
\end{equation}
For convenience, we write
\[
    D_E(y)
    =\tau\big(\eta(E(y))\big)-\tau\big(\eta(y)\big)
    =\tau(y\log y)-\tau(E(y)\log E(y)),
    \qquad y\in M_+,
\]
with the convention $0\log0=0$. Thus
\[
    H(M\mid N)=\sup_{(x_i)\in S(M)}\sum_i D_E(x_i).
\]

We record three elementary properties of $D_E$ which
will be used in the sequel. Operator concavity of $\eta$
and Jensen's inequality give
$\eta(E(y))\geq E(\eta(y))$. Since $E$ preserves $\tau$,
it follows that $D_E(y)\geq0$. Moreover, the identity
$\eta(ts)=t\eta(s)-ts\log t$ for $t>0$ and $s\geq0$,
together with trace preservation, yields
\[
    D_E(ty)=tD_E(y),\qquad t\geq0.
\]
Finally, $N$-bimodularity of $E$ and unitary invariance
of $\tau$ imply that
\[
    D_E(uyu^*)=D_E(y),\qquad u\in\mathcal U(N).
\]

We recall the following special case of an estimate of
Pimsner and Popa, which will be used to establish the
lower bound for the relative entropy.

\begin{lemma}[{\cite[Lemma~4.2]{PP}}]\label{lem:entropy-averaging}
Let $q\in M$ be a projection such that
$E_{N'\cap M}(q)=s1$ for some $s>0$. Then
\[
    H(M\mid N)\geq \frac{1}{s}\,
    \tau\big(\eta(E_N(q))\big)
    =\frac{1}{s}D_E(q).
\]
\end{lemma}

\Needspace{7\baselineskip}
\pdfbookmark[2]{Index and entropy}{node.thm:basis-entropy}
\begin{corollary}\label{thm:basis-entropy}
For any finite right basis $(x_i)$ of $M$ over $N$, the element $K=E_{N'\cap M}(\sum_i
x_i^*x_i)$ determines all three invariants by
\begin{equation}\label{eq:three-invariants}
 [M:N]=\tau(K),\qquad
 [M:N]_0=\tau(K^{1/2})^2,\qquad
 H(M\mid N)=\tau(\log K).
\end{equation}
\end{corollary}
\begin{proof}The equality $\tau(K)=d$ follows from \eqref{eq:entropy-transfer}
at $a=1$. Proposition~\ref{prop:min} gives the second identity. To prove
the entropy formula we first establish an operator inequality.

For $y\in M_+$ put $b_i=E(x_i^*y^{1/2})$. Right reconstruction
gives $\sum_i x_i b_i=y^{1/2}$ and $\sum_i b_i^*b_i=E(y)$.
Form the row $U=(x_i h^{-1/2})_i$ and the column
$V=(h^{1/2}b_i)_i^{\,t}$. Then
\[
 UV=y^{1/2},\qquad UU^*=d1,\qquad V^*V=hE(y),
\]
by \eqref{eq:entropy-transfer} with $a=h^{-1}$ and the fact that
$h$ commutes with $N$. Consequently
\begin{equation}\label{eq:entropy-weighted}
       y=V^*U^*UV\leq d V^*V=K E(y).
\end{equation}
For invertible $y$, operator monotonicity of the logarithm gives
$\log y\leq\log K+\log E(y)$, since $K$ and $E(y)$ commute.
Pairing with $y$ under $\tau$ and using
$\tau(y\log E(y))=\tau(E(y)\log E(y))$ yields
\[
                   D_E(y)\leq\tau(y\log K).
\]
Apply this to $y+\varepsilon1$ and let $\varepsilon$ decrease to
zero to obtain the same inequality for all $y\geq0$. Summing over
a positive partition of unity gives $H(M\mid N)\leq\tau(\log K)$.

For the reverse inequality we construct a projection $p\in M$ satisfying
\begin{equation}\label{eq:entropy-p}
 E(p)=d^{-1}1,\qquad p e_N p=d^{-1}p,\qquad
 pz=d\,pE(pz)\quad(z\in M).
\end{equation}
Choose a projection $r\in M$ of trace $d^{-1}$. In the factor
$M_1$ there is a partial isometry $v$ with $v^*v=e_N$ and $vv^*=r$.
Since $M_1e_N=Me_N$, write $v=w e_N$ with $w\in M$.
The initial projection gives
$e_N=v^*v=e_Nw^*we_N=E(w^*w)e_N$, whence $E(w^*w)=1$.
Applying $E_M$ to $we_Nw^*=r$ gives $ww^*=dr$. In particular
$rw=w$, so $p=d^{-1}w^*w$ satisfies
\[
 p^2=d^{-2}w^*(ww^*)w=d^{-1}w^*w=p,\qquad E(p)=d^{-1}1.
\]
Since $e_N p e_N=d^{-1}e_N$, the positive operator $d p e_N p$
is a projection dominated by $p$. The Markov identity gives
\[
        \tau_1(d p e_N p)=d\tau_1(p e_N)=\tau(p)=\tau_1(p).
\]
Faithfulness implies $d p e_N p=p$. Applying this equality to
$\widehat z$ gives $pz=d\,pE(pz)$, as asserted.

For $a\in N'\cap M$, compress \eqref{eq:entropy-transfer} by $p$ to get
\begin{align*}
 d\sigma(a)p
  &=\sum_i p x_i a x_i^*p\\
  &=d^2 p a\left(\sum_i E(px_i)E(x_i^*p)\right)p
    =d^2p a E(p^2)p=d p a p .
\end{align*}
The penultimate equality uses right reconstruction of $p$. Hence
\begin{equation}\label{eq:entropy-pap}
       pap=\tau(ha)p,\qquad E_{N'\cap M}(p)=d^{-1}h .
\end{equation}
Indeed, taking traces in the first identity gives
$\tau(ap)=d^{-1}\tau(ah)$ for every $a\in N'\cap M$, which
characterizes the indicated conditional expectation.
We need a projection whose expectation onto $N'\cap M$ is scalar.
Set
\[
                         q=h^{-1/2}p h^{-1/2}.
\]
By \eqref{eq:entropy-pap}, $ph^{-1}p=p$, so $q$ is a projection.
Bimodularity gives $E_{N'\cap M}(q)=d^{-1}1$.

It remains to check that the bound \eqref{eq:entropy-weighted}
is an equality on the range of $q$. For $a\in N'\cap M$ and $z\in M$
one has $E(az)=E(za)$ by pairing with elements of $N$. Thus
\[
                 b:=dE(q)=dE(ph^{-1})\in N .
\]
In particular $b\geq\|h\|^{-1}1$, since
$E(p(h^{-1}-\|h\|^{-1}1))\geq0$ by the same identity applied to
the square root of $h^{-1}-\|h\|^{-1}1$.
By \eqref{eq:entropy-p}, $ph^{-1}=pb$, whence $bp=h^{-1}p$.
As $b$ commutes with $h$, we obtain
\[
        K E(q)q=hbq=h^{1/2}bp h^{-1/2}=q .
\]
Functional calculus gives $(\log K+\log E(q))q=0$. Since $q$ is a
projection and $\log K\in N'\cap M$, we conclude that
\[
 D_E(q)=-\tau(q\log E(q))
       =\tau(q\log K)=d^{-1}\tau(\log K).
\]
Lemma~\ref{lem:entropy-averaging} gives
$H(M\mid N)\geq dD_E(q)=\tau(\log K)$, as required.
\end{proof}
\bigskip

\begin{corollary}\label{cor:basis-extremality-entropy}
For a finite-index inclusion $N\subseteq M$ of $\mathrm{II}_1$ factors,
\[
  \log\frac{[M:N]}{1+\defect_{E_N}}\ \leq\ H(M\mid N)\ \leq\ \log[M:N]_0\ \leq\ \log[M:N].
\]
Equality in any one of these inequalities is equivalent to each of the following
conditions.
\begin{enumerate}
\item $N\subseteq M$ is extremal.
\item $M$ admits a two-sided Pimsner--Popa basis over $N$ for $E_N$.
\item Some right basis $(x_i)$ for $E_N$ satisfies
      $\sum_i x_i^*x_i=[M:N]1$.
\item $\defect_{E_N}=0$.
\item $E_N=E_0$.
\item $H(M\mid N)=\log[M:N]$.
\end{enumerate}
\end{corollary}
\begin{proof}
By Corollary~\ref{thm:basis-entropy}, the last two inequalities reduce to
\[
 2\tau(\log K^{1/2})\leq 2\log\tau(K^{1/2})\leq\log\tau(K).
\]
Strict concavity of $\log$ and the equality case of Cauchy--Schwarz
show that equality in either holds precisely when $K=d1$.
The equivalences follow from Proposition~\ref{prop:min} and
Theorems~\ref{cor:jones} and~\ref{thm:index}. More generally, $\tau(h)=1$
implies $\|h\|\geq1$ and
\begin{equation}\label{eq:ent-defect}
 0\leq\log d-H(M\mid N)=-\tau(\log h)
   \leq\log\|h^{-1}\|\leq\log(1+\defect_{E_N}),
\end{equation}
where the last inequality uses \eqref{eq:spread}. Equality $\log d-H(M\mid
N)=\log(1+\defect_{E_N})$ forces $\|h\|=1$. Since $\tau(h)=1$, faithfulness gives
$h=1$, which conversely gives equality throughout.
\end{proof}

We conclude this section with a nonextremal subfactor for
which the Jones index, the minimal index and the relative
entropy can be computed explicitly from a single right
basis. The same basis also realizes the optimal left
reconstruction defect.

\begin{example}[A nonextremal subfactor]\label{ex:nonextreme}
Let $R$ be the hyperfinite $\mathrm{II}_1$ factor and put
$M=M_3(R)$, equipped with its normalized trace $\tau$.
Let $(e_{ij})_{i,j=1}^3$ be the canonical matrix units
and set $p=e_{11}$ and $q=1-p$. Choose isomorphisms
$\alpha\colon R\to pMp$ and $\gamma\colon R\to qMq$,
and consider the subfactor
\[
             N=\{\alpha(x)+\gamma(x):x\in R\}.
\]
Then $N'\cap M=\C p\oplus\C q$. Indeed, the diagonal
corners of the relative commutant are scalar, while a
nonzero off-diagonal intertwiner would, by polar
decomposition, yield an equivalence between $p$ and $q$,
contrary to $\tau(p)\ne\tau(q)$.

For $s\in\{p,q\}$, the map $N\to sMs$, $x\mapsto xs$,
is an isomorphism. Since $E_N(s)=\tau(s)1$ and the
off-diagonal corners are orthogonal to $N$, it follows
that
\begin{equation}\label{eq:corner-expectation}
    E_N(sy)s=E_N(ys)s=\tau(s)sys,
    \qquad y\in M.
\end{equation}
Put $s_1=p$, $s_2=s_3=q$ and write
$j_a=3\tau(s_a)$, so that $(j_1,j_2,j_3)=(1,2,2)$.
Consider the family $X=(x_{ia})_{i,a=1}^3$ given by
\[
                  x_{ia}=\frac{\sqrt3}{j_a}e_{ia}.
\]
Using \eqref{eq:corner-expectation}, we obtain, for $y\in M$,
\[
    x_{ia}E_N(x_{ia}^*y)
       =\frac{1}{j_a}e_{ii}ys_a,\qquad
    E_N(yx_{ia}^*)x_{ia}
       =\frac{j_i}{j_a^2}s_i y e_{aa}.
\]
Since $\sum_a j_a^{-1}s_a=1$, summing the first identity
over $i$ and $a$ shows that $X$ is a right Pimsner--Popa
basis for $M$ over $N$.

A direct computation now gives
\[
    \sum_{i,a}x_{ia}x_{ia}^*=\frac92\,1,\qquad
    \sum_{i,a}x_{ia}^*x_{ia}
       =9p+\frac94q\in N'\cap M.
\]
Consequently,
\[
    d=[M:N]=\frac92,\qquad
    K=9p+\frac94q,\qquad h=2p+\frac12q.
\]
In particular, the inclusion is nonextremal. Applying
Corollary~\ref{thm:basis-entropy}, we obtain
\[
    [M:N]_0=\tau(K^{1/2})^2=4,\qquad
    H(M\mid N)=\tau(\log K)=\log9-\frac43\log2.
\]
Thus both inequalities in
$H(M\mid N)\leq\log[M:N]_0\leq\log[M:N]$
are strict.

On the other hand, summing the second reconstruction
identity gives
\[
    \Lop_X(y)
       =pyp+\frac14pyq+4qyp+qyq
       =h^{-1}yh
       =\Delta^{-1}(y).
\]
Hence $X$ realizes the minimum in
Theorem~\ref{thm:optimal}, and
\[
    \defect_{E_N}
       =\|h\|\,\|h^{-1}\|-1=3.
\]
The optimal simultaneous reconstruction error in
\eqref{eq:both} is therefore $3/5$.

Finally, by Corollary~\ref{cor:largest}, the largest
intermediate von Neumann algebra admitting a two-sided
Pimsner--Popa basis over $N$ is
\[
                 \{h\}'\cap M=pMp\oplus qMq.
\]
A two-sided basis for this intermediate algebra over $N$
is given by $(\sqrt3\,p,\sqrt{3/2}\,q)$, as follows
immediately from \eqref{eq:corner-expectation}.
\end{example}

The other term in the lower bound for Popa's invariant is sharp
in Example~\ref{ex:nonextreme}. Here $\lceil d\rceil=5$, whereas
$\|K_{E_N}\|=9$. To see that $d_{\mathrm{ob}}(N\subseteq M)=9$,
consider the family
\[
   Y=\bigl(\sqrt3\,e_{11},\sqrt3\,e_{21},\sqrt3\,e_{31},
            \sqrt{3/2}\,q,\sqrt{3/2}\,e_{12}\bigr).
\]
For $y\in M$, equation~\eqref{eq:corner-expectation} gives
\[
   3\sum_{i=1}^3 e_{i1}E_N(e_{1i}y)=yp,\qquad
   \tfrac32 qE_N(qy)=qyq,\qquad
   \tfrac32 e_{12}E_N(e_{21}y)=pyq.
\]
The three terms on the right sum to $y$, so $Y$ is a right basis.
Since $E_N$ vanishes on the off-diagonal corners, its Gram matrix is
\[
   G_r(Y)=\operatorname{diag}(1,1,1,1,r),\qquad
   r=\tfrac32 E_N(e_{22}).
\]
Under the isomorphism $N\to qMq$, $x\mapsto xq$, the element $r$
maps to $e_{22}$. Thus $r$ is a projection, and
$\tau(r)=\tfrac32\tau(e_{22})=\tfrac12$. This verifies
\eqref{eq:remainder} for $d=9/2$. Finally,
\[
   Q_Y=9p+\tfrac32(q+e_{22}),\qquad
   \|Q_Y\|=9=\|K_{E_N}\|.
\]
Thus $Y$ attains the infimum even if one allows all right
Pimsner--Popa bases.

\section{Further applications of the finite-dimensional criterion}
\label{sec:examples}

We return to the notation of Section~\ref{sec:finite}. We first
examine the relation between the spectral condition and
orthonormality. We then express the criterion in terms of the
Jones projection and determine when a subfactor obtained from a
commuting square admits a two-sided basis in the initial algebra.

\subsection{Orthonormal bases}

Initially $E\colon \mathcal{A}\to \mathcal{B}$ may be any faithful conditional expectation. A
right basis $(v_k)_{k=1}^r$ is called \emph{orthonormal} here if
\begin{equation}\label{eq:on}
                  E(v_k^*v_\ell)=\delta_{k\ell}1_{\mathcal{B}}.
\end{equation}
Thus every diagonal entry is the identity. Section~\ref{sec:completion} discusses the
convention allowing one additional vector with a proper projection on the diagonal.

\begin{proposition}\label{prop:ortho}
For a unital inclusion of finite-dimensional $C^*$-algebras and an integer $r\geq 1$,
the following are equivalent.
\begin{enumerate}
\item There is a right orthonormal basis of $r$ elements for $E$.
\item The right module $\mathcal{A}_{\mathcal{B}}$ is free of rank $r$.
\item $\Lambda^t n=rm$, or equivalently $\Lambda^t\Lambda m=rm$.
\end{enumerate}
In particular, existence is independent of the faithful conditional expectation. For a
disconnected inclusion the same rank is required on every connected component.
\end{proposition}
\begin{proof}
The map $\mathcal{B}^r\to \mathcal{A}$ given by $(c_k)\mapsto\sum_k v_kc_k$ is surjective by
reconstruction and injective by applying $E(v_\ell^*\,\cdot\,)$ for each $\ell$.

To compare the underlying modules, let $z_j$ denote the identity of the $j$th summand
of $\mathcal{B}$. In $M_{n_i}(\C)$ the range of $z_j$ consists of $a_{ij}$ copies of $\C^{m_j}$.
Stacking the corresponding column blocks of width $m_j$ gives the right
$M_{m_j}(\C)$-module identifications
\[
 \mathcal{A} z_j \cong M_{r_j,m_j}(\C),\qquad
 r_j=\sum_i n_i a_{ij},\qquad
 \mathcal{B}^r z_j\cong M_{rm_j,m_j}(\C).
\]
The number of copies of the simple row module is the number of rows. Equality of
multiplicities for every $j$ is precisely $\Lambda^t n=rm$.

Finally, choose an algebraic right-module basis $(w_k)_{k=1}^r$. Its Gram matrix
$G=[E(w_k^*w_\ell)]\in M_r(\mathcal{B})$ is positive by complete positivity. If $Gc=0$ for a
column $c\in \mathcal{B}^r$, then
\[
 0=c^*Gc=E\bigg(\Big(\sum_k w_kc_k\Big)^*\Big(\sum_k w_kc_k\Big)\bigg).
\]
Faithfulness and module independence imply $c=0$. If $G$ were singular, a nonzero
column of its kernel projection would contradict this conclusion. Thus $G$ is
invertible. The row $(v_1,\ldots,v_r)=(w_1,\ldots,w_r)G^{-1/2}$ remains a module basis
and has Gram matrix $G^{-1/2}GG^{-1/2}=I_r$. Applying $E(v_k^*\,\cdot\,)$ to a module
expansion recovers the $k$th coefficient.
\end{proof}

\begin{corollary}\label{cor:onmarkov}
Suppose the inclusion is connected. A right orthonormal basis for one, equivalently
every, faithful expectation exists precisely when $\Lambda^t\Lambda m=\beta m$. Its
cardinality is then
\[
         r=\beta=\frac{\dim_{\C}\mathcal{A}}{\dim_{\C}\mathcal{B}}.
\]
For the Markov expectation this is equivalent to the existence of a two-sided basis.
\end{corollary}
\begin{proof}
If $\Lambda^t\Lambda m=rm$, strict positivity of $m$ and Perron--Frobenius give
$r=\beta$. Conversely, the spectral condition gives integrality and the displayed
dimension formula by Theorem~\ref{thm:spectral-intro}. Apply Proposition~\ref{prop:ortho}
and Theorem~\ref{thm:spectral-intro}.
\end{proof}

\begin{corollary}\label{cor:tower}
Let $\mathcal{B}\subseteq \mathcal{A}$ be connected. If the spectral condition holds and $\Lambda^t$ is
injective, the Markov trace is the only faithful tracial state on $\mathcal{A}$ whose
expectation admits a two-sided basis. If the Markov expectation admits a unitary
orthonormal basis, every successive inclusion of the Markov tower admits a two-sided
basis.
\end{corollary}
\begin{proof}
By Theorem~\ref{thm:finite-intro} the required equation is
$\Lambda^t p=m/D_{\mathcal{B}}$. The spectral hypothesis makes the Markov vector a
solution by Theorem~\ref{thm:spectral-intro}, and injectivity makes this
solution unique. For the second assertion, a unitary orthonormal basis
is in particular a right orthonormal basis. Corollary~\ref{cor:onmarkov}
therefore gives a two-sided basis for the Markov expectation, and
Corollary~\ref{thm:markov} propagates this property up the tower.
\end{proof}

Corollary~\ref{cor:onmarkov} concerns the existence of the two kinds of
bases. The Gram normalization in Proposition~\ref{prop:ortho} gives
no left reconstruction identity for the resulting family. For a general tracial
state, freeness is determined by the
multiplicity vector $\Lambda^t n$, whereas two-sided reconstruction
depends on the restricted trace vector $\Lambda^t p$.

\begin{remark}\label{rem:index}
Suppose that the inclusion is connected. By
Theorem~\ref{thm:finite-intro}, the trace vectors for which a two-sided
basis exists are precisely the strictly positive solutions of
$\Lambda^t p=m/D_{\mathcal{B}}$. The normalization follows from $n^tp=m^t\Lambda^t p=1$. Under
the spectral condition these solutions are the strictly positive vectors in
$n/\dim_{\C}\mathcal{A}+\ker\Lambda^t$. Whenever $\Lambda^t p=m/D_{\mathcal{B}}$, summing $ww^*$ over the
family \eqref{eq:matrixbasis} gives the index element
\[
              \Ind(E)=\bigoplus_i\frac{n_i}{p_iD_{\mathcal{B}}}1_{M_{n_i}}.
\]
Indeed each diagonal matrix unit occurs $n_i$ times in the $i$th unscaled sum. Also
$\Lambda\Lambda^t p=\Lambda m/D_{\mathcal{B}}=n/D_{\mathcal{B}}$. Hence the index element is scalar precisely
when $p$ is proportional to $n$, equivalently when the trace is Markov.
\end{remark}

\subsection{The Jones projection}

We return to the Markov trace. Write $\mathcal{A}_1=\langle \mathcal{A},e_{\mathcal{B}}\rangle$ and let $\varphi_1$
denote its Markov extension. All expectations on $\mathcal{A}_1$ in the next theorem preserve
$\varphi_1$. The following form of the spectral test will be used for standard
commuting squares.

\Needspace{7\baselineskip}
\pdfbookmark[2]{The Jones projection test}{node.thm:projection}
\begin{theorem}[The Jones projection test]\label{thm:projection}
For a connected Markov inclusion $\mathcal{B}\subseteq \mathcal{A}$ of modulus $\beta$, the following
conditions are equivalent.
\begin{enumerate}
\item $\mathcal{A}$ has a two-sided Pimsner--Popa basis over $\mathcal{B}$.
\item $E_{\mathcal{A}'\cap \mathcal{A}_1}(e_{\mathcal{B}})=\beta^{-1}1$.
\item $E_{Z(\mathcal{A}_1)}(e_{\mathcal{B}})=\beta^{-1}1$.
\item $\Lambda^t n=\beta m$.
\item $\mathcal{A}$ has a right Pimsner--Popa basis over $\mathcal{B}$ closed under adjoints, counting
multiplicities.
\end{enumerate}
\end{theorem}
\begin{proof}[Proof of Theorem~\ref{thm:projection}]
Let $(u_i)$ be a two-sided basis. The two reconstruction identities give
\[
              \sum_i u_i e_{\mathcal{B}} u_i^*=1=\sum_i u_i^*e_{\mathcal{B}} u_i .
\]
The Markov identity implies $E_{\mathcal{A}}(xe_{\mathcal{B}}y)=\beta^{-1}xy$, as one sees by pairing with
elements of $\mathcal{A}$. Applying $E_{\mathcal{A}}$ to the first sum gives $\sum_i u_i u_i^*=\beta1$. For
$z\in \mathcal{A}'\cap \mathcal{A}_1$, traciality and the second sum now give
\begin{align*}
 \varphi_1(e_{\mathcal{B}}z)
 &=\beta^{-1}\sum_i\varphi_1(e_{\mathcal{B}} z u_i u_i^*)\\
 &=\beta^{-1}\sum_i\varphi_1(u_i^* e_{\mathcal{B}} u_i z)
 =\beta^{-1}\varphi_1(z).
\end{align*}
This proves (2). The inclusion $Z(\mathcal{A}_1)\subseteq \mathcal{A}'\cap \mathcal{A}_1$ gives (3).

Put $r=\Lambda^t n$. By the row-module decomposition in the proof of
Proposition~\ref{prop:ortho}, the $j$th simple right $\mathcal{B}$-module occurs $r_j$ times in
$\mathcal{A}_{\mathcal{B}}$ and $m_j$ times in $\mathcal{B}_{\mathcal{B}}$. Consequently
\[
          \mathcal{A}_1=\End_{-\mathcal{B}}(L^2(\mathcal{A}))\cong\bigoplus_j M_{r_j}(\C),
\]
and the projection onto $L^2(\mathcal{B})$ has rank $m_j$ in block $j$. Expectation onto the
center takes the normalized matrix trace in each block, independently of the central
weights. Thus
\begin{equation}\label{eq:centralrank}
          E_{Z(\mathcal{A}_1)}(e_{\mathcal{B}})=\bigoplus_j\frac{m_j}{r_j}1_{M_{r_j}}.
\end{equation}
This proves (3)$\Rightarrow$(4). Under (4), Theorem~\ref{thm:spectral-intro}
and Corollary~\ref{thm:markov} give
$p_i=n_i/\dim_{\C}\mathcal{A}$ and $\dim_{\C}\mathcal{A}=\beta D_{\mathcal{B}}$. The basis in \eqref{eq:matrixbasis}
becomes
\[
                 \left(\sqrt{\frac{\beta}{n_i}}\,e^{(i)}_{uv}\right)_{i,u,v}.
\]
Taking adjoints permutes its entries, proving (5). Finally, right reconstruction for
the adjoint family is equivalent to left reconstruction for the original family.
\end{proof}

\subsection{Two-sided bases in commuting-square subfactors}
\label{sec:localization}

Theorem~\ref{cor:jones} settles the existence question for an
extremal subfactor. For a subfactor obtained by iterating a
commuting square, one can ask a more restrictive question.
Can all the basis elements be chosen in the initial algebra?
We show that the initial vertical inclusion determines both
the answer and the minimum reconstruction error under this
restriction.

Let the first square in the diagram
\[
\begin{matrix}
 \mathcal{A}_{10}&\subseteq&\mathcal{A}_{11}&\subseteq&
 \mathcal{A}_{12}&\subseteq&\cdots\\
 \cup&&\cup&&\cup\\
 \mathcal{A}_{00}&\subseteq&\mathcal{A}_{01}&\subseteq&
 \mathcal{A}_{02}&\subseteq&\cdots
\end{matrix}
\]
be a nondegenerate commuting square of finite-dimensional
$C^*$-algebras with connected edges and compatible Markov traces.
The remaining squares are obtained by iterating the basic
construction horizontally and are again nondegenerate commuting
squares (see \cite{GHJ}). Suppose that the weak closures
\[
 R_0=\left(\bigcup_{k\geq0}\mathcal{A}_{0k}\right)'',
 \qquad R=\left(\bigcup_{k\geq0}\mathcal{A}_{1k}\right)''
\]
in the tracial representation are $\mathrm{II}_1$ factors.
For the inclusion $\mathcal{A}_{00}\subseteq\mathcal{A}_{10}$,
let $\Lambda$ be the inclusion matrix and $m$ the vector of
matrix sizes of $\mathcal{A}_{00}$. As in
Corollary~\ref{cor:fd-error}, write
$c_{\mathcal{A}_{00}}=\sum_j c_jz_j$, where the $z_j$ are the
minimal central projections of $\mathcal{A}_{00}$.

\begin{theorem}[Two-sided bases in the initial algebra]\label{prop:commuting}
The following conditions are equivalent.
\begin{enumerate}
\item $R$ admits a two-sided Pimsner--Popa basis over $R_0$
      contained in $\mathcal{A}_{10}$.
\item For every $\varepsilon>0$ there is a right basis $X$ for
      $R$ over $R_0$ contained in $\mathcal{A}_{10}$ such that
      $\|\Lop_X-1\|<\varepsilon$.
\item $\Lambda^t\Lambda m=\|\Lambda\|^2m$.
\item $\mathcal{A}_{00}\subseteq\mathcal{A}_{10}$ is super-extremal.
\end{enumerate}
More precisely,
\begin{equation}\label{eq:localized-error}
 \min_{\substack{X\text{ a right basis for }R\text{ over }R_0\\
                  X\subseteq\mathcal{A}_{10}}}
     \|\Lop_X-1\|
   =\max_{(\Lambda^t\Lambda)_{jk}>0}
       \left|\frac{c_j}{c_k}-1\right|.
\end{equation}
\end{theorem}

\begin{proof}
We show that for a family in $\mathcal{A}_{10}$ both reconstruction
errors are the same for the initial and limiting inclusions.
For $x\in\mathcal{A}_{10}$ the commuting-square identities give
$E_{\mathcal{A}_{0k}}(x)=E_{\mathcal{A}_{00}}(x)$ for every $k$.
The projections onto $L^2(\mathcal{A}_{0k})$ increase strongly to
$e_{R_0}$, so
\[
 E_{R_0}(x)=E_{\mathcal{A}_{00}}(x)
 \qquad (x\in\mathcal{A}_{10}).
\]
Nondegeneracy gives
$\mathcal{A}_{1,k+1}=\operatorname{span}
(\mathcal{A}_{1k}\mathcal{A}_{0,k+1})$.
Induction therefore yields
$\mathcal{A}_{1k}=\operatorname{span}
(\mathcal{A}_{10}\mathcal{A}_{0k})$.
In particular, $\operatorname{span}(\mathcal{A}_{10}R_0)$
is dense in $L^2(R)$.

The subspace $L^2(\mathcal{A}_{10})$ reduces the left action of
$\mathcal{A}_{10}$ and, by the expectation identity above, also
reduces $e_{R_0}$. The restriction of $e_{R_0}$ to this subspace
is the Jones projection $e_{\mathcal{A}_{00}}$ for the initial
vertical inclusion. Restriction thus defines a $*$-homomorphism
\[
 \{\mathcal{A}_{10},e_{R_0}\}''
 \longrightarrow \langle\mathcal{A}_{10},e_{\mathcal{A}_{00}}\rangle.
\]
It is faithful. Indeed, every operator in its domain commutes
with the right action of $R_0$. If it vanishes on
$L^2(\mathcal{A}_{10})$, it vanishes on the dense linear span
of $\mathcal{A}_{10}R_0$.

Since restriction is isometric, every finite family $(x_i)$ in
$\mathcal{A}_{10}$ satisfies
\[
 \left\|\sum_i x_i e_{R_0}x_i^*-1\right\|
 =\left\|\sum_i x_i e_{\mathcal{A}_{00}}x_i^*-1\right\|.
\]
Applying this identity to $(x_i^*)$ and conjugating by the
respective modular conjugations gives equality of the left
reconstruction errors as well. Thus the admissible families
in \eqref{eq:localized-error} are precisely the right bases
for $\mathcal{A}_{10}$ over $\mathcal{A}_{00}$, with the same
left reconstruction error in either inclusion.

Theorem~\ref{thm:spectral-intro} now gives the equivalence of
\textup{(1)}, \textup{(3)} and \textup{(4)}.
By Theorem~\ref{thm:optimal}, the minimum is attained and equals
$\defect_{E_{\mathcal{A}_{00}}|_{\mathcal{A}_{10}}}$.
Corollary~\ref{cor:fd-error} gives \eqref{eq:localized-error}.
Attainment shows that \textup{(2)} implies \textup{(1)}, and
the converse is immediate.
\end{proof}

In particular, even when $R_0\subseteq R$ is extremal, failure
of the spectral condition on the initial edge forces a strictly
positive lower bound on the left reconstruction error of every
right basis contained in $\mathcal{A}_{10}$.

\section{Two-sidedness and the large relative commutant condition}\label{sec:nico}

Our aim is to characterize Nicoar\u a's large second relative
commutant condition for the standard square of a depth-two
subfactor in terms of two-sided bases. The distinction between
the two inclusions involved is essential. While $M$ always
admits a two-sided basis over $N$ at depth two, the existence
of such a basis for $N'\cap M_1$ over $N'\cap M$ depends on
the trace inherited from the tower.

Let $N\subseteq M$ be a subfactor of finite index $d$, with Jones tower
\[
    N\subseteq M\subseteq M_1\subseteq M_2\subseteq M_3.
\]
Write $e_1=e_N$ and $e_2=e_M$, and let $\tau_j$ denote the normalized
trace on $M_j$. We use the depth-two condition in the form that
\[
    N'\cap M\ \subseteq\ N'\cap M_1\ \subseteq\ N'\cap M_2
\]
is a unital basic construction with Jones projection $e_2$.
In particular, the trace inherited from $M_1$ is Markov of modulus $d$
for the inclusion $N'\cap M\subseteq N'\cap M_1$. Indeed,
$E_M(N'\cap M_1)\subseteq N'\cap M$ by bimodularity, and the ambient
Markov identity restricts to
\[
    \tau_2(xe_2y)=d^{-1}\tau_1(yx)
    \qquad (x,y\in N'\cap M_1).
\]
This inclusion is connected. If $z\in Z(N'\cap M)\cap Z(N'\cap M_1)$,
then $z$ commutes with $e_1\in N'\cap M_1$. Applying $ze_1=e_1z$
to $\widehat 1$ gives $z=E_N(z)\in N\cap N'=\C1$.

The first two columns in the following diagram form the standard commuting square. The
last column is obtained by the horizontal basic construction.
\[
 \begin{array}{ccccc}
 N'\cap M_1&\subseteq&N'\cap M_2&\subseteq&N'\cap M_3\\[-1pt]
 \cup&&\cup&&\cup\\[-1pt]
 M'\cap M_1&\subseteq&M'\cap M_2&\subseteq&M'\cap M_3 .
 \end{array}
\]
Nicoar\u a's large second relative commutant condition (LRC) for
this square consists of the two equalities
\begin{gather*}
    E_{M'\cap M_3}\bigl((N'\cap M_1)'\cap (N'\cap M_3)\bigr)
      =(N'\cap M_1)'\cap (M'\cap M_3),\\
    E_{N'\cap M_2}\Bigl(
        \bigl((N'\cap M_1)'\cap (M'\cap M_3)\bigr)'\cap (N'\cap M_3)
    \Bigr)=N'\cap M_1.
\end{gather*}
For the standard square, Nicoar\u a \cite[Proposition~5.1]{Nic}
proved that LRC is equivalent to the scalarity of
\[
    E_{(N'\cap M_1)'\cap (N'\cap M_2)}(e_2).
\]
He also proved that an adjoint-closed orthonormal basis for
$N'\cap M_1$ over $N'\cap M$ suffices \cite[Proposition~5.4]{Nic}.

\Needspace{14\baselineskip}
\begin{corollary}\label{thm:lrc}
Suppose that $N\subseteq M$ has depth two. Let $\Lambda$ be the
inclusion matrix of $N'\cap M\subseteq N'\cap M_1$, with rows
indexed by the simple summands of $N'\cap M_1$, and let $m$ be
the vector of matrix sizes of $N'\cap M$. The following conditions
are equivalent.
\begin{enumerate}
\item The standard square satisfies LRC.
\item $N'\cap M_1$ admits a two-sided Pimsner--Popa basis over $N'\cap M$ for
the inherited trace.
\item $E_{Z(N'\cap M_2)}(e_2)=d^{-1}1$.
\item $\Lambda^t\Lambda m=dm$.
\end{enumerate}
Under these conditions the index is an integer, given by
\[
    d=\frac{\dim_\C(N'\cap M_1)}{\dim_\C(N'\cap M)}.
\]
\end{corollary}
\begin{proof}
The scalar in Nicoar\u a's criterion must be $\tau_2(e_2)=d^{-1}$.
Apply Theorem~\ref{thm:projection} to $N'\cap M\subseteq N'\cap M_1$
with basic construction $N'\cap M_2$ and $\beta=d$. The remaining
assertions follow from Theorem~\ref{thm:spectral-intro}.
\end{proof}

\begin{corollary}\label{cor:nicfinite}
For fixed $\dim_\C(N'\cap M_2)$, there are only finitely many
isomorphism classes of standard commuting squares arising from
depth-two subfactors for which $N'\cap M_1$ admits a two-sided
basis over $N'\cap M$.
\end{corollary}
\begin{proof}
By Corollary~\ref{thm:lrc}, the standard square satisfies LRC.
Its upper right algebra is $N'\cap M_2$, so the assertion follows
from \cite[Theorem~2.4 and Corollary~5.2]{Nic}.
\end{proof}

At depth two Theorem~\ref{cor:jones} already gives a two-sided
basis for $M$ over $N$. We now ask whether its entries can all be chosen in
$N_{-2}'\cap M$ for a two-step tunnel.

\begin{corollary}[Localization at depth two]\label{prop:depth}
Let $N\subseteq M$ be a finite-index depth-two subfactor. Suppose that the connected
finite-dimensional inclusion $N'\cap M\subseteq N'\cap M_1$ satisfies the spectral
condition of Theorem~\ref{thm:spectral-intro}. Then $M/N$ has a two-sided Pimsner--Popa
basis contained in $N_{-2}'\cap M$, where $N_{-2}\subseteq N_{-1}\subseteq N\subseteq
M$ is a two-step tunnel.
\end{corollary}
\begin{proof}
The standard two-step shift \cite[Theorem~2.13]{Bisch} identifies the tower
\[
    N_{-2}'\cap N_{-1}\ \subseteq\ N_{-2}'\cap N\ \subseteq\ N_{-2}'\cap M
\]
with $N'\cap M\subseteq N'\cap M_1\subseteq N'\cap M_2$.
See the tunnel argument in \cite[Proposition~3.12 and its proof]{BG22}. The shifted inclusion $N_{-2}\subseteq N_{-1}$
has depth two. Its relative commutants, starting with
$N_{-2}'\cap N_{-1}$, form a tower of basic constructions with the
ambient Jones projections \cite[Section~4.6]{GHJ}. In particular,
\[
    N_{-2}'\cap N\ \subseteq\ N_{-2}'\cap M\ \subseteq\ N_{-2}'\cap M_1
\]
is a basic construction with Jones projection $e_N$.

Let $\Lambda$ be the inclusion matrix of
$N_{-2}'\cap N_{-1}\subseteq N_{-2}'\cap N$, with block-size vectors
$m$ and $n=\Lambda m$. The next inclusion has matrix $\Lambda^t$.
Multiplying $\Lambda^t\Lambda m=\|\Lambda\|^2m$ on the left by
$\Lambda$ gives
\[
    \Lambda\Lambda^t n=\|\Lambda\|^2n,
\]
the spectral condition for $N_{-2}'\cap N\subseteq N_{-2}'\cap M$.

By trace preservation and $N_{-2}$-bimodularity, $E_N$ restricts to
the conditional expectation from $N_{-2}'\cap M$ onto $N_{-2}'\cap N$.
The ambient Markov identity on $N_{-2}'\cap M_1$ shows that the
inherited trace is Markov for this inclusion.
Theorem~\ref{thm:spectral-intro} therefore gives a two-sided basis
$(x_i)$ for $N_{-2}'\cap M$ over $N_{-2}'\cap N$. The identities
\[
    \sum_i x_i e_N x_i^*=1=\sum_i x_i^* e_N x_i
\]
hold in $N_{-2}'\cap M_1$, hence in $M_1$. Thus $(x_i)$ is a
two-sided basis for $M$ over $N$.
\end{proof}

\begin{remark}
In fact, localization in $N_{-2}'\cap M$ is equivalent to the spectral
condition for $N_{-2}'\cap N\subseteq N_{-2}'\cap M$. For necessity,
restrict the ambient identities to $N_{-2}'\cap M$ and use
\[
    E_N|_{N_{-2}'\cap M}
    =E_{N_{-2}'\cap N}|_{N_{-2}'\cap M}.
\]
Sufficiency was proved above. The proof uses only the forward
implication for the spectral condition. The reverse implication
fails for general finite-dimensional inclusions.
For instance, if $\Lambda=(1\;\;1)$, the equation for the transpose is automatic,
while the equation for $\Lambda$ requires $m_1=m_2$.
\end{remark}

Corollary~\ref{thm:lrc} shows that LRC forces the index to be
an integer. We first show that the converse fails even when
the ambient subfactor admits a unitary basis orthonormal on
both sides. We then return to the $A_4$ subfactor to see how
the integrality obstruction persists along its Jones tower.

\begin{example}[A diagonal subfactor of index nine]\label{ex:diag}
Let $R$ be a $\mathrm{II}_1$ factor and let $\alpha$ be an outer
automorphism of $R$ of order two. Consider the diagonal inclusion
of \cite[Example~4.12]{BGGP} given by
\[
 N=\iota(R)\subseteq M=M_3(R),\qquad
 \iota(x)=\operatorname{diag}(x,x,\alpha(x)).
\]
This subfactor has depth two and index nine. It admits a unitary
basis orthonormal on both sides, whereas $N'\cap M_1$ admits no
two-sided basis over $N'\cap M$ for the inherited trace.
More precisely,
\[
 \defect_{E_N}=0,\qquad
 \defect_{E_{N'\cap M}|_{N'\cap M_1}}=1.
\]
\end{example}

\begin{proof}
Put $\alpha_1=\alpha_2=\id$ and $\alpha_3=\alpha$. Pairing
with $\iota(R)$ under the normalized trace of $M$ gives
\[
 E_N(X)=\iota\left(\frac13\sum_{j=1}^3
                         \alpha_j^{-1}(X_{jj})\right).
\]
For $v_{ij}=\sqrt3\,e_{ij}\otimes1$ it follows that
\[
 E_N(v_{ij}^*X)=\frac{1}{\sqrt3}\,
                   \iota\big(\alpha_j^{-1}(X_{ij})\big).
\]
Thus $v_{ij}E_N(v_{ij}^*X)$ agrees with $X$ in the $(i,j)$
entry and vanishes elsewhere. Taking $X=v_{k\ell}$ also gives
$E_N(v_{ij}^*v_{k\ell})=\delta_{ik}\delta_{j\ell}1$.
Since $v_{ij}^*=v_{ji}$, these nine elements form an
adjoint-closed orthonormal basis on both sides. In particular,
$[M:N]=9$ and $\defect_{E_N}=0$.

To obtain unitaries, replace the orthonormal basis
$(\sqrt3\,e_{ij})$ of $M_3(\C)$ for the normalized trace by
the Weyl basis $(S^aC^b)_{0\leq a,b<3}$ of \eqref{eq:weyl}.
The change of basis is a scalar unitary matrix and hence
preserves both reconstruction identities and orthonormality
on each side. Thus $(S^aC^b\otimes1)_{a,b}$ has the required
properties.

We next compute the inclusion of relative commutants. The key
observation is that $\id$ and $\alpha$ have no nonzero
intertwiner in $R$. Indeed, the initial and final moduli of
such an intertwiner are scalar by factoriality, so a nonzero
intertwiner would implement $\alpha$ by a unitary in $R$.
Consequently, in a diagonal representation with these two
automorphisms, the commutant in the corresponding matrix
algebra over $R$ has two full matrix blocks whose sizes are
the respective multiplicities.

In particular, $N'\cap M\cong M_2(\C)\oplus\C$.
The basis $(v_{ij})$ identifies $M_1$ with $M_9(N)$, and
\begin{equation}\label{eq:labels}
 \iota(x)v_{ij}=v_{ij}\iota\big(\alpha_j^{-1}\alpha_i(x)\big).
\end{equation}
The automorphism on the right is the identity for five pairs
$(i,j)$ and is $\alpha$ for the other four. Hence
$N'\cap M_1\cong M_5(\C)\oplus M_4(\C)$.
For fixed $j$, left multiplication by $N'\cap M$ acts on
the row index $i$. The first two columns preserve the two
automorphisms attached to the rows, while the third interchanges
them. Thus the inclusion matrix and the block-size vectors are
\begin{equation}\label{eq:diagonalmatrix}
 \Lambda=\begin{pmatrix}2&1\\1&2\end{pmatrix},\qquad
 m=\binom{2}{1},\qquad n=\Lambda m=\binom{5}{4}.
\end{equation}

To verify depth two, we carry the same computation one step
further. The family $w_{ij}=3v_{ij}e_1$ is a right orthonormal
basis of $M_1$ over $M$. Indeed, $e_1xe_1=E_N(x)e_1$ and
$E_M(ae_1b)=ab/9$ give
\[
 E_M(w_{ij}^*w_{k\ell})=\delta_{ik}\delta_{j\ell}1,\qquad
 \sum_{i,j}w_{ij}E_M(w_{ij}^*xe_1y)
 =\sum_{i,j}v_{ij}E_N(v_{ij}^*x)e_1y=xe_1y.
\]
The span of $Me_1M$ is dense in $L^2(M_1)$. We may therefore
identify $M_2$ with $M_9(M)$. Since $e_1$ commutes with $N$,
\eqref{eq:labels} holds also for $w_{ij}$. Expanding each
$M$-entry over $R$ gives the automorphisms
$\alpha_k\alpha_j^{-1}\alpha_i$, with multiplicities
$2\cdot5+4=14$ and $5+2\cdot4=13$. Hence
\[
 N'\cap M_2\cong M_{14}(\C)\oplus M_{13}(\C).
\]

The restriction of $e_2$ to $L^2(N'\cap M_1)$ is the Jones
projection onto $L^2(N'\cap M)$, since $E_M$ maps $N'\cap M_1$
onto $N'\cap M$ and preserves the trace. Thus restriction maps
the span of $(N'\cap M_1)e_2(N'\cap M_1)$ onto the basic
construction of $N'\cap M\subseteq N'\cap M_1$.
By \eqref{eq:diagonalmatrix} its block sizes are the entries
of $\Lambda^t n=(14,13)^t$. The image therefore has dimension
$14^2+13^2=\dim_\C(N'\cap M_2)$. As the span is contained in
$N'\cap M_2$, it equals $N'\cap M_2$ and restriction is faithful.
This proves depth two.

The block sizes violate the spectral condition, since
\[
 \Lambda^t\Lambda m=\binom{14}{13}\ne\binom{18}{9}=9m.
\]
Equivalently, \eqref{eq:centralrank} gives
$E_{Z(N'\cap M_2)}(e_2)=
 \tfrac17 1_{M_{14}}\oplus\tfrac1{13}1_{M_{13}}\ne\tfrac19 1$.
By Corollary~\ref{thm:lrc}, the standard square fails LRC.
Finally, the inherited trace assigns weight $1/3$ to each
minimal projection of $M_2(\C)\oplus\C$. The two coefficients
in Corollary~\ref{cor:fd-error} are therefore $6$ and $3$.
Both summands occur in a common block of $N'\cap M_1$, so
the defect for the relative commutants is
$\max\{|6/3-1|,|3/6-1|\}=1$.
\end{proof}

In Example~\ref{ex:diag} the index alone does not detect the
failure of LRC. For the $A_4$ subfactor, the index suffices
at every stage at which the inclusion has depth two.

\begin{corollary}[The $A_4$ tower]\label{cor:a4tower}
Let $N\subseteq M=M_0\subseteq M_1\subseteq\cdots$ be the
Jones tower of the $A_4$ subfactor of Example~\ref{ex:a4}.
For every $k\geq1$, the inclusion $N\subseteq M_k$ has depth
two and its standard commuting square fails LRC. In particular,
\[
 N'\cap M_k\ \subseteq\ N'\cap\langle M_k,e_N^{(k)}\rangle
\]
admits no two-sided Pimsner--Popa basis for the inherited
trace, where $e_N^{(k)}$ is the orthogonal projection of
$L^2(M_k)$ onto $L^2(N)$.
\end{corollary}

\begin{proof}
The principal graph $A_4$ has depth three. Hence
\cite[Proposition~9.1.1]{NV} gives depth two for
$N\subseteq M_k$ whenever $k\geq1$.
By multiplicativity of the index and \eqref{eq:golden},
\[
 [M_k:N]=d^{k+1},\qquad d=\frac{3+\sqrt5}{2}.
\]
The two conjugates of $d$ are $d$ and $d^{-1}$. Since $d>1$,
the conjugate $d^{-(k+1)}$ of $d^{k+1}$ is distinct from
$d^{k+1}$. Thus $[M_k:N]$ is irrational for every $k\geq1$.
Both conclusions now follow from Corollary~\ref{thm:lrc}
applied to $N\subseteq M_k$.
\end{proof}

\Needspace{10\baselineskip}
\section*{Acknowledgements.}
Bakshi  gratefully acknowledges support from the Anusandhan
National Research Foundation (ANRF), Government of India, through the
Prime Minister Early Career Research Grant
\mbox{ANRF/ECRG/2024/002328/PMS}.  Bhat gratefully acknowledges funding from ANRF (India) through J. C. Bose Fellowship No. JBR /2021/000024.

\medskip
\section*{Use of artificial intelligence.}
Most of the results in this paper were obtained independently
of any use of artificial intelligence. In the course of
investigating Jones's question, the authors used ChatGPT
(OpenAI) to explore certain ideas and intermediate arguments
that contributed to the proof of Theorem~\ref{cor:jones}.
ChatGPT was also used to improve the exposition and the
English language of the manuscript. All mathematical arguments
have been independently checked by the authors, who take full
responsibility for the contents of this paper. The first author thanks OpenAI for
access to ChatGPT through the \emph{ChatGPT for Academic Researchers}
programme.

\end{document}